\documentclass[11pt,leqno]{amsart}
\usepackage[T1]{fontenc}
\usepackage[utf8]{inputenc}
\usepackage{lmodern}
\usepackage[letterpaper,margin=1.1in]{geometry}
\usepackage{amsmath,amssymb,mathtools}
\usepackage[mathscr]{euscript}
\usepackage{array,booktabs,longtable}
\usepackage{tikz-cd}
\usetikzlibrary{arrows.meta,calc,decorations.markings,decorations.pathreplacing}
\definecolor{hcblue}{RGB}{20,64,162}
\tikzset{
  hc line/.style={draw=black,line width=.45pt,line cap=round,line join=round},
  hc arrow/.style={postaction={decorate},decoration={markings,
    mark=at position .56 with {\arrow{Latex[length=1.7mm,width=1.15mm]}}}},
  hc bar/.style={hc line,hc arrow},
  hc A/.style={hc bar,draw=hcblue},
  hc A tree/.style={hc line,draw=hcblue},
  hc dot/.style={circle,draw=none,fill=black,inner sep=.45pt,outer sep=0pt},
  hc mark/.style={circle,draw=none,fill=hcblue,inner sep=1.6pt,outer sep=0pt},
  hc small/.style={font=\scriptsize,inner sep=1pt},
  hc label/.style={font=\normalsize,inner sep=1pt}
}

\usepackage{enumitem}
\usepackage{needspace}
\usepackage{microtype}
\usepackage[colorlinks=true,linkcolor=blue,citecolor=blue,urlcolor=blue,hypertexnames=false]{hyperref}
\usepackage{bookmark}
\numberwithin{equation}{section}
\newtheorem{theorem}{Theorem}[section]
\newtheorem{proposition}[theorem]{Proposition}
\newtheorem{lemma}[theorem]{Lemma}
\newtheorem{corollary}[theorem]{Corollary}
\theoremstyle{definition}
\newtheorem{definition}[theorem]{Definition}
\newtheorem{construction}[theorem]{Construction}
\newtheorem{example}[theorem]{Example}
\theoremstyle{remark}
\newtheorem{remark}[theorem]{Remark}
\theoremstyle{plain}
\newtheorem{introtheorem}[theorem]{Theorem}
\DeclareFontEncoding{LS1}{}{}
\DeclareFontSubstitution{LS1}{stix}{m}{n}
\DeclareSymbolFont{tupleaccent}{LS1}{stix}{m}{it}
\DeclareMathAccent{\cev}{\mathord}{tupleaccent}{"91}
\newcommand{\C}{\operatorname{C}}
\newcommand{\CC}{\operatorname{CC}}
\newcommand{\HH}{\operatorname{HH}}
\DeclareMathOperator{\Perf}{Perf}
\DeclareMathOperator{\Hom}{Hom}
\DeclareMathOperator{\RHom}{\mathbb{R}Hom}

\DeclareMathOperator{\id}{id}
\DeclareMathOperator{\ev}{ev}
\DeclareMathOperator{\tr}{tr}
\DeclareMathOperator{\str}{str}
\DeclareMathOperator{\cone}{cone}
\DeclareMathOperator{\coker}{coker}
\DeclareMathOperator{\End}{End}

\newcommand{\op}{\mathrm{op}}
\newcommand{\e}{\mathrm{e}}

\newcommand{\kk}{\Bbbk}

\title[Tate--Hochschild complexes and Calabi--Yau structures]{Tate--Hochschild complexes and Calabi--Yau structures}
\author{Yuan Gao}
\address{School of Mathematics, Nanjing University, Nanjing, Jiangsu, 210093, China}
\email{yuangao@nju.edu.cn}
\author{Zhen Gao}
\address{Institut f\"ur Mathematik, Universit\"at Augsburg, Teilbibliothek Naturwissenschaften, 86159 Universit\"atsviertel, Germany}
\email{zhen.gao@math.uni-augsburg.de}
\author{Zhengfang Wang}
\address{School of Mathematics, Nanjing University, Nanjing, Jiangsu, 210093, China}
\email{zhengfangw@nju.edu.cn}
\date{}
\hypersetup{pdftitle={Tate--Hochschild complexes and Calabi--Yau structures},pdfauthor={Yuan Gao, Zhen Gao, Zhengfang Wang}}

\begin{document}
\begin{abstract}

Given a proper dg or $A_\infty$-category with a weak right Calabi--Yau structure, we construct a Calabi--Yau norm map from Hochschild chains to shifted Hochschild cochains.
After shifting the norm map, we take its mapping cone to define the Tate--Hochschild complex.
We prove that dg Morita equivalences compatible with the Calabi--Yau structures intertwine the norm maps up to chain homotopy, so the corresponding Tate--Hochschild complexes are quasi-isomorphic.
For a finite-dimensional cyclic $A_\infty$-algebra, we define an explicit contraction map using two algebra operations and the inverse tensor of the cyclic pairing.
We prove that this map represents the Calabi--Yau norm map.
As an application, we prove that a nonzero proper category of negative Calabi--Yau dimension that is Morita equivalent to a connective dg or $A_\infty$-category cannot be smooth.
\end{abstract}
\maketitle
\tableofcontents

\section{Introduction}\label{sec:introduction}

Hochschild homology and cohomology are Morita invariant, so they allow us to study algebras and dg categories by passing to Morita-equivalent dg or $A_\infty$-categories \cite[Sections~5.3--5.4]{Kel06}.
In the proper setting, a Calabi--Yau structure supplies a duality between morphism complexes that is compatible with composition \cite{BD19}.
We ask how this duality relates Hochschild chains to cochains and what the resulting map tells us about the category.

For a finite-dimensional symmetric Frobenius algebra, the Tate--Hochschild complex expresses this relationship.
The Frobenius trace determines a map connecting chains to cochains, so that Hochschild homology and cohomology appear in different degrees of a single complex.
This construction belongs to the theory of complete resolutions and Tate cohomology \cite{Buc21,BJ13,ES08}.
Rivera--Wang extend this construction to dg symmetric Frobenius algebras and give explicit models for the resulting complex \cite{RW19,RW22}.
They also construct a related cone from Hochschild chains with coefficients in the inverse dualizing bimodule \cite[Section~4.3, Definition~4.6]{RW22}.

Calabi--Yau structures in geometry motivate the passage to proper dg and $A_\infty$-categories.
Cyclic structures enter Costello's construction of topological conformal field theories \cite{Cos07}, and Ganatra constructs Calabi--Yau structures on Fukaya categories using cyclic open--closed maps \cite{Gan23}.
In these settings one changes generators or replaces an algebra by a quasi-isomorphic model, and higher compositions need not vanish.
To extend the Frobenius construction to the right Calabi--Yau setting, we therefore need a connecting map that incorporates the higher compositions and respects changes of presentation.

For every proper dg or $A_\infty$-category equipped with a weak right Calabi--Yau structure, we construct a map from Hochschild chains to shifted cochains and call it the \emph{Calabi--Yau norm map}.
We use the Mukai pairing on Hochschild chains to construct the norm map; for a finite-dimensional cyclic $A_\infty$-algebra, we define a contraction map from two algebra operations and the inverse tensor of the cyclic pairing.
We identify the contraction map with a representative of the Calabi--Yau norm map and prove that the associated Tate--Hochschild complex is invariant under compatible Morita equivalences.
The cone also yields an obstruction to homological smoothness in negative Calabi--Yau dimension when the category is Morita equivalent to one with morphism cohomology concentrated in nonpositive degrees; see Theorem~\ref{thm:intro-connective-obstruction} below.

\subsection*{The Calabi--Yau norm map}

We begin by constructing the connecting map from categorical data.
For a finite-dimensional symmetric Frobenius algebra $A$ concentrated in degree zero, with Frobenius trace (counit) $\varepsilon\colon A \to \Bbbk$, choose dual bases $\{e_i\}$ and $\{f_i\}$ satisfying $\varepsilon(f_i e_j)=\delta_{ij}$.
The classical connecting map is induced by the Higman trace map (also called the Casimir operator) $\gamma(a)=\sum_i e_i a f_i$ \cite[Section~3.1]{Lor11}. It is characterized by
\[
\varepsilon\bigl(\gamma(a)b\bigr)=\tr_A(L_aR_b),
\qquad L_a(x)=ax,\quad R_b(x)=xb.
\]
Here $\tr_A$ denotes the ordinary trace on endomorphisms of the underlying $\Bbbk$-vector space of $A$.
The right-hand side is the Mukai pairing evaluated on the length-zero chains $a$ and $b$.
The Frobenius pairing $(x,b)\mapsto\varepsilon(xb)$ thus identifies the functional $b\mapsto\tr_A(L_aR_b)$ with $\gamma(a)$.

The Mukai pairing extends this description to the right Calabi--Yau setting.
Shklyarov constructs the pairing for dg algebras \cite{Shk13}, and Sheridan gives its $A_\infty$ formulation and explicit trace formula \cite[Section~5.3]{She20}; see also \cite{CW10} for the categorical interpretation of the Mukai pairing.
The adjoint of the pairing, sending the first argument to the functional in the second variable, takes values in the linear dual of the Hochschild chain complex, which the Calabi--Yau structure identifies with shifted cochains via tensor--Hom adjunction.

Throughout, $\Bbbk$ is a field and $\mathscr{C}$ is a small proper dg or strictly unital $A_\infty$-category.
Properness means that each morphism complex is perfect over $\Bbbk$.
We write $\C_\bullet(\mathscr{C})$ and $\C^\bullet(\mathscr{C})$ for Hochschild chains and cochains, using the cohomological shifts of Section~\ref{sec:complexes-modules}.
The chains of total homological degree $j$ form $\C_j(\mathscr{C})=\C_\bullet(\mathscr{C})^{-j}$.
A cochain $f\in\C^n(\mathscr{C})$ has total cohomological degree $n$, and its arity-$s$ component $f_s$ takes $s$ inputs.
For a cochain complex $X$, the suspension $s\colon X\to X[1]$ sends $x\in X^n$ to the same vector in $X[1]^{n-1}$.
Its integer powers $s^d\colon X\to X[d]$ have degree $-d$, with negative powers given by desuspension.
A weak right $d$-Calabi--Yau structure is an isomorphism $\theta\colon \mathscr{C}_\Delta[d]\simeq\mathscr{C}^\vee$ in the derived category of $\mathscr{C}$-bimodules, where $\mathscr{C}_\Delta$ is the diagonal and $\mathscr{C}^\vee$ its bimodule dual.
A functional on the cyclic chain complex supplies such a structure if its restriction to Hochschild chains induces a nondegenerate bimodule pairing \cite[Definition~3.2]{BD19}.

Tensor--Hom adjunction gives
\[
\C_\bullet(\mathscr{C})^{\vee}
\xrightarrow[\simeq]{\Psi_{\mathscr{C}}}
\C^\bullet(\mathscr{C},\mathscr{C}^\vee)
\xrightarrow[\simeq]{(\theta^{-1})_*}\C^\bullet(\mathscr{C})[d].
\]
Here $\Psi_{\mathscr{C}}$ is the tensor--Hom isomorphism and $(\theta^{-1})_*$ postcomposes cochains valued in $\mathscr{C}^\vee$ with a representative of the inverse $\theta^{-1}$ in the derived category of bimodules. We use the dg models and resolutions described in Section~\ref{sec:complexes-modules}.
Let $P_{\mathscr{C}}\colon \C_\bullet(\mathscr{C})\otimes \C_\bullet(\mathscr{C})\to\Bbbk$ be the Mukai pairing, with adjoint $P_{\mathscr{C}}^{\sharp}(\alpha)(\beta)=P_{\mathscr{C}}(\alpha,\beta)$.
We obtain the connecting map by composing this adjoint with the two preceding maps.

\begin{introtheorem}\label{thm:intro-intrinsic-norm}
For a proper category with weak right $d$-Calabi--Yau structure $\theta$, the composite
\[
N_{\mathscr{C},\theta}=(\theta^{-1})_*\Psi_{\mathscr{C}}P_{\mathscr{C}}^{\sharp}\colon
\C_\bullet(\mathscr{C})\longrightarrow \C^\bullet(\mathscr{C})[d]
\]
defines a morphism in the derived category $\mathsf{D}(\Bbbk)$ depending only on $\theta$.
Quasi-isomorphisms between resolutions identify this morphism when we change the bimodule resolutions or the chosen representatives.
\end{introtheorem}

Evaluation and adjunction are natural under changes of resolution, and the Calabi--Yau structure is fixed in the derived category.
Consequently the composite is preserved under these changes.
For explicit computations, the Morita invariance proved in Theorem~\ref{thm:intro-morita-invariance} below allows us to pass to $\RHom(G,G)$ with its transported Calabi--Yau structure whenever $G$ split-generates $\Perf(\mathscr{C})$.
Properness implies that this algebra has finite-dimensional cohomology, and homological perturbation yields a minimal $A_\infty$-model that is finite-dimensional as a total graded vector space and may have nonzero higher operations \cite[Lecture~7]{Sei13}.
When the transported Calabi--Yau structure is induced by a cyclic pairing on a finite-dimensional $A_\infty$-model, contracting two operations with the inverse tensor of the cyclic pairing gives the contraction formula in Section~\ref{sec:cyclic-norm}.

\begin{introtheorem}\label{thm:intro-cyclic-formula}
Let $A$ be a finite-dimensional cyclic $A_\infty$-algebra of dimension $d$ with cyclic pairing $\omega$ and induced bimodule isomorphism $\theta_\omega$ as in~\eqref{eq:cyclic-form-adjoint}.
The contraction map associated to $\omega$ 
\[
\gamma_\omega\colon\C_\bullet(A)\to\C^\bullet(A)[d] 
\]
defined by~\eqref{eq:cyclic-norm} represents the Calabi--Yau norm map $N_{A,\theta_\omega}$ in $\mathsf{D}(\Bbbk)$.
\end{introtheorem}

To prove the theorem, we apply adjunction and the bimodule isomorphism induced by the cyclic pairing to Sheridan's trace formula.
Cyclic rotation and contraction of a dual basis then identify the resulting expression with the explicit contraction formula.
It follows that $\gamma_\omega$ represents the Calabi--Yau norm map $N_{A,\theta_\omega}$.

\begin{remark}\label{rem:frobenius-recovery}
Let $A$ be a finite-dimensional unital dg symmetric Frobenius algebra of degree $d$, with its induced cyclic structure.
Choose a homogeneous basis $\{e_\lambda\}$ and its left dual $\{f_\lambda\}$ for the cyclic pairing $\omega$, so that $\omega(f_\lambda,e_\rho)=\delta_{\lambda\rho}$ as in Section~\ref{sec:cyclic-form-adjoint}. In this basis, Rivera--Wang's Casimir convention~\cite[Lemma~2.2(1)]{RW22} gives
\[
\Delta(1)=\sum_\lambda(-1)^{(d+1)|e_\lambda|}e_\lambda\otimes f_\lambda.
\]
Both vertices in~\eqref{eq:cyclic-norm} have arity at least two, so all components with $r+s>0$ vanish.
Substituting the dg operations~\eqref{eq:seidel-dg} gives
\begin{equation}\label{eq:frobenius-joining-map}
\bigl(\gamma_\omega(a)\bigr)_0
=(-1)^ds^d\gamma(a),
\qquad
\gamma(a)=\sum_\lambda(-1)^{(d+1)|e_\lambda|+|f_\lambda||a|}e_\lambda a f_\lambda,
\end{equation}
where $\gamma$ is the connecting map of~\cite[equation~(17)]{RW22}.
\par
\begin{figure}[!htbp]
\centering
\begin{tabular}{@{}c@{\hspace{1.5em}}c@{}}
\begin{tikzpicture}[baseline=(current bounding box.center),x=.9cm,y=.78cm,
  hc dot/.append style={inner sep=1pt},
  fs wire/.style={hc A},
  fs label/.style={font=\small,inner sep=1pt}]
  \coordinate (fs-cas) at (-1.75,2.70);
  \coordinate (fs-swap) at (.40,1.10);
  \coordinate (fs-prod) at (-1.35,-.60);
  \coordinate (fs-final) at (.40,-2.20);
  \draw[fs wire] (fs-cas)
    .. controls (-3.20,2.00) and (-3.05,.40) .. (fs-prod);
  \draw[fs wire] (fs-cas) -- (fs-swap);
  \draw[fs wire] (2.45,2.70) -- (fs-swap);
  \node[hc mark] at (2.45,2.70) {};
  \node[fs label,above,text=hcblue] at (2.45,2.88) {$a$};
  \draw[fs wire] (fs-swap) -- (fs-prod);
  \draw[fs wire] (fs-swap)
    .. controls (2.30,.50) and (2.10,-1.20) .. (fs-final);
  \draw[fs wire] (fs-prod) -- (fs-final);
  \draw[fs wire] (fs-final) -- (.40,-3.10);
  \node[fs label,below,text=hcblue] at (.40,-3.22) {$\gamma(a)\in A^{|a|+d}$};

  \foreach \v in {fs-cas,fs-swap,fs-prod,fs-final}
    \node[hc dot] at (\v) {};
  \node[fs label,above] at (-1.75,2.88) {$\Delta(1)$};
  \node[fs label,anchor=west] at (.75,1.16) {$\tau$};
  \node[fs label,anchor=east] at (-1.58,-.65) {$m$};
  \node[fs label,anchor=east] at (.12,-2.30) {$m$};
  \node[fs label,anchor=east,text=hcblue] at (-2.98,1.20) {$e_\lambda$};
  \node[fs label,text=hcblue] at (-.49,2.15) {$f_\lambda$};
  \node[fs label,text=hcblue] at (-.25,.03) {$a$};
  \node[fs label,anchor=west,text=hcblue] at (2.05,-.40) {$f_\lambda$};
  \node[fs label,anchor=west,text=hcblue] at (-.10,-1.18) {$e_\lambda a$};
\end{tikzpicture} &
\(
\begin{gathered}
\Delta(1)=\sum_\lambda(-1)^{(d+1)|e_\lambda|}e_\lambda\otimes f_\lambda,\\[3pt]
m(x,y)=xy,\\[3pt]
\tau(f_\lambda\otimes a)=(-1)^{|f_\lambda||a|}a\otimes f_\lambda.
\end{gathered}
\)
\end{tabular}
\caption{The connecting map for a symmetric Frobenius algebra~\eqref{eq:frobenius-joining-map}. Read downwards, with inputs ordered left to right at each multiplication vertex.}
\label{fig:frobenius-splice}
\end{figure}
To pass to Rivera--Wang's order of tensor factors on Hochschild chains, use
\[
a_0[a_r|\cdots|a_1]\longmapsto
(-1)^{|a_0|\maltese_1^r(a)}
a_r\otimes\cdots\otimes a_1\otimes a_0,
\]
where the first $r$ entries on the right are suspended and $\maltese_1^r(a)=\sum_{h=1}^r(|a_h|-1)$ is their total degree after suspension. The cochain differential is unchanged.
Under this identification and the assumptions of~\cite[Definition~4.1]{RW22}, the map (with $y$ in the cochain summand and $x$ in the shifted chain summand)
\[
(y,x)\longmapsto(y,(-1)^d x)
\]
identifies the cone of $\gamma_\omega[-d]$ on normalized Hochschild chains and cochains with the Rivera--Wang Tate--Hochschild complex.
The normalization quasi-isomorphisms preserve the connecting map, which is supported in length and arity zero, so the cone on the unnormalized complexes is quasi-isomorphic to the same complex.
When $A$ is concentrated in degree zero, the connecting map is $\gamma(a)=\sum_i e_i a f_i$ with the dual bases fixed above, and its cone is quasi-isomorphic to the classical Tate--Hochschild complex~\cite{BJ13}.
\end{remark}

\subsection*{The Tate--Hochschild complex}

The cone of the Calabi--Yau norm map combines chains and cochains in a single complex.
Its Morita invariance requires compatibility of the connecting map with the isomorphisms induced by Morita equivalence on Hochschild chains and cochains.

Under their assumptions on dg symmetric Frobenius algebras, Rivera--Wang show that the Tate--Hochschild complex computes singular Hochschild cohomology and construct cyclic $A_\infty$- and $L_\infty$-structures on the complex and a BV algebra structure on its cohomology \cite[Proposition~3.11 and Theorem~6.3]{RW19}.
For associative algebras, Wang constructs higher operations on singular Hochschild cochains \cite{Wan21a} and proves invariance results for the Gerstenhaber structure under singular equivalences of Morita type with level \cite{Wan21b}.
Keller identifies singular Hochschild cohomology with the Hochschild cohomology of the dg singularity category under a smoothness assumption on the bounded dg derived category \cite{Kel18,Kel19}.

Shift $N_{\mathscr{C},\theta}$ by $[-d]$ to obtain $N_{\mathscr{C},\theta}[-d]\colon \C_\bullet(\mathscr{C})[-d]\to \C^\bullet(\mathscr{C})$; define
\[
\widehat{\C}{}^\bullet(\mathscr{C})=\cone(N_{\mathscr{C},\theta}[-d]),
\qquad
\widehat{\HH}{}^n(\mathscr{C})=H^n\widehat{\C}{}^\bullet(\mathscr{C}).
\]
We call these the \emph{Tate--Hochschild complex} and \emph{Tate--Hochschild cohomology} of $(\mathscr{C},\theta)$, respectively.
We indicate the Calabi--Yau structure by a subscript when comparing two choices.
The complex fits into the exact triangle
\begin{equation}\label{eq:intro-tate-hochschild-triangle}
\C_\bullet(\mathscr{C})[-d]\xrightarrow{N_{\mathscr{C},\theta}[-d]}\C^\bullet(\mathscr{C})
\longrightarrow\widehat{\C}{}^\bullet(\mathscr{C})
\longrightarrow \C_\bullet(\mathscr{C})[1-d].
\end{equation}
A dg Morita equivalence is compatible with the specified weak right Calabi--Yau structures if it transports one to the other, as in~\eqref{eq:calabi-yau-compatibility}.
With this compatibility condition, the exact triangle defining the Tate--Hochschild complex is Morita invariant.

\begin{introtheorem}\label{thm:intro-morita-invariance}
Let $F$ be a dg Morita equivalence between proper dg or strictly unital $A_\infty$-categories $\mathscr{C}$ and $\mathscr{D}$, compatible with their weak right $d$-Calabi--Yau structures $\theta_{\mathscr{C}}$ and $\theta_{\mathscr{D}}$.
There is a quasi-isomorphism of Tate--Hochschild complexes
\[
\Phi_F\colon \widehat{\C}{}^\bullet_{\theta_{\mathscr{C}}}(\mathscr{C})
\xrightarrow{\simeq}
\widehat{\C}{}^\bullet_{\theta_{\mathscr{D}}}(\mathscr{D})
\]
identifying their exact triangles~\eqref{eq:intro-tate-hochschild-triangle} in $\mathsf{D}(\Bbbk)$.
\end{introtheorem}

To prove Theorem~\ref{thm:morita-invariance}, we combine Morita invariance of the Mukai pairing with naturality of adjunction and compatibility with the Calabi--Yau structures.
Remark~\ref{rem:morita-cone-composition} gives the composition formula for the comparison maps $\Phi_F$.
We may therefore compute the exact triangle~\eqref{eq:intro-tate-hochschild-triangle} by passing to perfect modules and then to the derived endomorphism dg algebra of a chosen split-generator.
The explicit contraction formula applies to a finite-dimensional minimal $A_\infty$-model of this algebra when a cyclic pairing induces the transported Calabi--Yau structure.

The factorization of $N_{\mathscr{C},\theta}$ also gives
\[
\widehat{\C}{}^\bullet(\mathscr{C})
\simeq\cone(P_{\mathscr{C}}^{\sharp})[-d].
\]
For fixed $d$, the quasi-isomorphism type thus depends only on the proper category; the Calabi--Yau structure identifies the shifted dual of Hochschild chains with ordinary Hochschild cochains.

Rivera--Takeda--Wang associate a cone bimodule to a pre-Calabi--Yau structure.
Their algebraic loop coproduct uses the additional choice of a relative trivialization of a representative of the Chern character of the diagonal bimodule \cite[Sections~3.2 and~5.1]{RTW24}.

For general cyclic $A_\infty$-algebras, we leave two questions for future work: comparison of the Tate--Hochschild complex constructed here with singular Hochschild cochains, and construction of higher operations on this complex.

\subsection*{A smoothness obstruction}

The Tate--Hochschild complex records the failure of the Calabi--Yau norm map to be a quasi-isomorphism.
For smooth proper categories, Hochschild homology is finite-dimensional and the Mukai pairing on homology is perfect \cite[Proposition~5.24]{She20}, so $N_{\mathscr{C},\theta}$ is a quasi-isomorphism and the Tate--Hochschild complex is acyclic.
A nonzero Tate--Hochschild class therefore obstructs smoothness.
The identity of the diagonal bimodule gives such a class when the Calabi--Yau dimension is negative and the category is Morita equivalent to a connective category.

A dg or strictly unital $A_\infty$-category is \emph{connective} if its morphism complexes have cohomology concentrated in nonpositive degrees.
We call $\mathscr{C}$ \emph{nonzero} if $H^0\Perf(\mathscr{C})\ne0$.

\begin{introtheorem}\label{thm:intro-connective-obstruction}
Let $\mathscr{C}$ be a nonzero proper category with a weak right $d$-Calabi--Yau structure $\theta$.
If $d<0$ and $\mathscr{C}$ is Morita equivalent to a connective dg or strictly unital $A_\infty$-category, then the class of the identity of the diagonal bimodule has nonzero image in $\widehat{\HH}{}^0(\mathscr{C})$.
Consequently $\mathscr{C}$ is not smooth.
\end{introtheorem}

A connective category in the Morita equivalence class gives a model for the Hochschild chain complex concentrated in nonnegative homological degrees.
The long exact cohomology sequence of~\eqref{eq:intro-tate-hochschild-triangle} then identifies ordinary and Tate--Hochschild cohomology in degrees greater than $d$.
If $d<0$, the nonzero identity class thus has nonzero image in Tate--Hochschild cohomology in degree zero, proving the obstruction.

In particular, a nonzero smooth proper category of negative Calabi--Yau dimension has no split-generator whose derived endomorphism algebra has cohomology concentrated in nonpositive degrees (Corollary~\ref{cor:connective-generator-obstruction}).

\subsection*{Structure of the paper}

In Section~\ref{sec:proper-calabi-yau}, we fix our conventions for Hochschild complexes and Calabi--Yau structures.
In Section~\ref{sec:intrinsic-norm}, we construct the Calabi--Yau norm map and prove that it is independent of the auxiliary choices in $\mathsf{D}(\Bbbk)$.
For finite-dimensional cyclic $A_\infty$-algebras, we define the contraction map and compute its components of total input length one in Section~\ref{sec:cyclic-norm}.
In Section~\ref{sec:norm-comparison}, we compare this map with the trace formula for the Calabi--Yau norm map and prove that it commutes with the differentials.
In Section~\ref{sec:tate-hochschild}, we study the resulting Tate--Hochschild complex, explain its behavior under changes of the Calabi--Yau structure, and derive the smoothness obstruction.
In Section~\ref{sec:morita-invariance}, we prove that compatible Morita equivalences identify the Calabi--Yau norm maps and the exact triangles~\eqref{eq:intro-tate-hochschild-triangle}, and apply this result to endomorphism dg algebras of split-generators and their finite-dimensional $A_\infty$-models equipped with compatible cyclic pairings.

\subsection*{Acknowledgments}

This work is supported by the National Key R\&D Program of China (2024YFA1013803) and the National Natural Science Foundation of China  (No. 12371043).

The authors used ChatGPT to assist with revising and polishing the manuscript and improving the exposition and with checking the consistency of sign conventions and calculations.
The original mathematical ideas, constructions, and arguments presented in the paper were developed by the authors.
The authors carefully reviewed all the suggestions from ChatGPT and take full responsibility for the originality, accuracy, and integrity of the mathematical content of this paper.

\section{Preliminaries}\label{sec:proper-calabi-yau}

We fix our conventions for $A_\infty$-categories, bimodules, and Hochschild complexes, including the signs for shifts, duals, and opposite categories.
We then recall properness and smoothness and define the weak right Calabi--Yau structures used in the norm map.

\subsection{Conventions for \texorpdfstring{$A_\infty$}{A-infinity}-categories}\label{sec:complexes-modules}

Throughout, $\Bbbk$ is a field and all gradings are cohomological.
We work with small, strictly unital $A_\infty$-categories and regard $A_\infty$-algebras as the one-object case.
We use Seidel's conventions, with operations $\mu^n$ of degree $2-n$ for $n\geq 1$ and reduced degree $\|a\|=|a|-1$ \cite[Part I, Sections~1--2]{Sei08}.

For a family $(x_h)$ of homogeneous elements and indices $i\leq j$, write
\begin{equation}\label{eq:reduced-degree-sums}
\cev{x}_i^j=(x_j,\ldots,x_i),
\qquad
\maltese_i^j(x)=\sum_{h=i}^{j}\|x_h\|.
\end{equation}
For $j<i$, the string is empty and the sum is zero. In an argument list, $\cev{x}_i^j$ stands for the successive arguments $x_j,\ldots,x_i$.
The degree sums are integers; they are reduced modulo two only in sign exponents.
For composable $a_i\colon X_{i-1}\to X_i$, the inputs are ordered as $\mu^n(a_n,\ldots,a_1)$, and
\begin{equation}\label{eq:seidel-identities}
\sum_{m=1}^{n}\sum_{i=0}^{n-m}
(-1)^{\maltese_{1}^{i}(a)}
\mu^{n-m+1}\bigl(a_n,\ldots,a_{i+m+1},
\mu^m(a_{i+m},\ldots,a_{i+1}),a_i,\ldots,a_1\bigr)=0.
\end{equation}
Thus the sign counts reduced degrees to the right of the inner operation.
A strict unit $e_X$ has degree zero and, for $a\colon X_0\to X_1$, satisfies
\[
\mu^1(e_X)=0,\qquad
\mu^2(a,e_{X_0})=a,\qquad
\mu^2(e_{X_1},a)=(-1)^{|a|}a;
\]
higher operations containing a unit vanish.

For bimodules we use the convention of \cite[Conventions~2.1]{Sei17}: algebra inputs have reduced degrees, while the distinguished bimodule input has its unsuspended degree.
Thus $\mu_M^{r\mid1\mid s}$ has unsuspended degree $1-r-s$.
We work with strictly unital bimodules.
The diagonal bimodule has values $\mathscr{C}_\Delta(X,Y)=\mathscr{C}(Y,X)$ and operations
\begin{equation}\label{eq:diagonal-bimodule-operations}
\mu_{\mathscr{C}_\Delta}^{r\mid1\mid s}(\cev{x}_1^r;z;\cev{y}_1^s)
=(-1)^{\maltese_1^s(y)+1}
\mu_{\mathscr{C}}^{r+s+1}(\cev{x}_1^r,z,\cev{y}_1^s),
\end{equation}
as in \cite[Definition~2.21]{Gan13}.
For dg categories we have $\mu^n=0$ for $n\ge3$ and, for a dg bimodule, $\mu_M^{r\mid1\mid s}=0$ for $r+s\ge2$.

\begin{remark}[The dg sign convention]\label{rem:dg-sign-conventions}
For a dg category $\mathscr{C}$ with morphism differential $d_{\mathscr{C}}$ and composition $a_2a_1$, Seidel's operations $\mu^n$ are
\begin{equation}\label{eq:seidel-dg}
\mu^1(a)=(-1)^{|a|}d_{\mathscr{C}}a,\qquad
\mu^2(a_2,a_1)=(-1)^{|a_1|}a_2a_1,\qquad
\mu^n=0\quad(n\ge3),
\end{equation}
as in \cite[Lecture~7, equation~(7.7)]{Sei13}.
These formulas reduce the $A_\infty$ identities and strict-unit equations to the ordinary dg axioms.
For a dg bimodule with differential $d_M$ and actions $az,zb$, the corresponding operations are
\begin{equation}\label{eq:dg-bimodule-signs}
\mu_M^{0\mid1\mid0}(z)=(-1)^{|z|+1}d_Mz,\quad
\mu_M^{1\mid1\mid0}(a;z)=(-1)^{|z|+1}az,\quad
\mu_M^{0\mid1\mid1}(z;b)=zb.
\end{equation}
For general $A_\infty$-algebras and bimodules, the same unary formulas define their differentials on the underlying cochain complexes.
Sections~\ref{sec:two-vertex-contraction} and~\ref{sec:bar-differentials} specify the bar and bimodule differentials with these conventions for cochain complexes.
\end{remark}

We write $\mathsf{D}(\Bbbk)$ for the derived category of $\Bbbk$-vector spaces.
The differential on a homogeneous map $f\colon V\to W$ is $\partial f=d_Wf-(-1)^{|f|}fd_V$.
Since $\Bbbk$ is a field, quasi-isomorphisms of complexes are homotopy equivalences.
Every morphism in $\mathsf{D}(\Bbbk)$ is represented by a chain map, and two such maps represent the same morphism precisely when they are chain homotopic.
The notation $\mathsf{D}^{\leq n}(\Bbbk)$ or $\mathsf{D}^{\geq n}(\Bbbk)$ records cohomology vanishing above or below $n$.

After the sign conversion in Remark~\ref{rem:dg-sign-conventions}, strictly unital right $A_\infty$-modules over $\mathscr{C}$ form a dg category, with all components of module morphisms included in the morphism complexes \cite[Lecture~7, pp.~66--70]{Sei13}. The Yoneda $A_\infty$-functor $X\mapsto\mathscr{C}(-,X)$ is cohomologically full and faithful, so the full dg subcategory on the representable modules gives a dg model of $\mathscr{C}$.

Using this dg model, we form the enveloping category and compute derived tensor products and Hom.
If $\mathscr{C}$ is already dg, we may use $\mathscr{C}$ itself.
For an $A_\infty$-category, the bimodule notation below refers to the corresponding objects under the induced equivalence of derived categories of bimodules.
The bar formulas use the original $A_\infty$ operations and the conventions of Section~\ref{sec:bar-differentials}.

We compute derived tensor products and Hom using homotopically projective resolutions \cite[Proposition~3.1]{Kel06}.
A dg module $P$ is \emph{homotopically projective} if $\Hom(P,M)$ is acyclic whenever $M$ is objectwise acyclic.
Between such resolutions, morphisms in the derived category are represented by closed degree-zero module maps modulo homotopy, and quasi-isomorphisms admit module homotopy inverses.

We take $\Perf(\mathscr{C})$ to be a small dg category of homotopically projective perfect right modules containing the representables. Its homotopy category $H^0\Perf(\mathscr{C})$ identifies with the thick subcategory generated by the representables in the derived category of right $\mathscr{C}$-modules. Identities between operations on resolutions are understood in the corresponding derived categories unless we specify a strict equality.

Our conventions for cochain complexes and dg bimodules are:
\begin{center}
\renewcommand{\arraystretch}{1.15}
\begin{tabular}{cl}
shift & $X[k]^n=X^{n+k}$, $d_{X[k]}=(-1)^k d_X$ \\
linear dual & $V^\vee=\RHom_\Bbbk(V,\Bbbk)$, $d(\lambda)=-(-1)^{|\lambda|}\lambda d_V$ \\
enveloping category & $\mathscr{C}^{\e}=\mathscr{C}\otimes\mathscr{C}^{\mathrm{op}}$ \\
diagonal bimodule & $\mathscr{C}_\Delta(X,Y)=\mathscr{C}(Y,X)$ \\
dual of the diagonal bimodule & $\mathscr{C}^\vee(X,Y)=\RHom_\Bbbk(\mathscr{C}(X,Y),\Bbbk)$.
\end{tabular}
\end{center}
For complexes of $\Bbbk$-vector spaces, ordinary Hom computes derived Hom.
The Koszul rules are $x\otimes y\mapsto(-1)^{|x||y|}y\otimes x$ and $(f\otimes g)(x\otimes y)=(-1)^{|g||x|}f(x)\otimes g(y)$.
We write $s^k\colon  X\to X[k]$ for the identity on the underlying graded vector space with the grading shifted, of degree $-k$. In the dg model, bimodules are left $\mathscr{C}^{\e}$-modules, and the diagonal action is $(a\otimes b^{\op})z=(-1)^{|b||z|}azb$.
For a bimodule $M$, its opposite $M^{\op}$ is the right $\mathscr{C}^{\e}$-module with $M^{\op}(X,Y)=M(Y,X)$.
On homogeneous morphisms, the graded interchange of the two factors gives
\[
M^{\op}\bigl((a\otimes b^{\op})^{\op}\bigr)
=(-1)^{|a||b|}M(b\otimes a^{\op}).
\]
The bimodule dual $M^\vee$ is the objectwise linear dual of the right module $M^{\op}$, so $M^\vee(X,Y)=\Hom_\Bbbk(M(Y,X),\Bbbk)$.
Evaluation is $\lambda\otimes v\mapsto\lambda(v)$.
For a finite-dimensional graded complex $V$ with homogeneous basis $(e_i)$ and dual basis $(e^i)$, coevaluation is $1\mapsto\sum_i e_i\otimes e^i$; in the reversed order it is $1\mapsto\sum_i(-1)^{|e_i|}e^i\otimes e_i$.
Shifts and duals of modules use these rules.

\begin{definition}\label{def:categorical-conventions}
A small dg or strictly unital $A_\infty$-category $\mathscr{C}$ is \emph{proper} if each morphism complex $\mathscr{C}(X,Y)$ is perfect over $\Bbbk$, and \emph{homologically smooth} (or simply \emph{smooth}) if the diagonal $\mathscr{C}_\Delta$ is perfect over $\mathscr{C}^{\e}$.

A \emph{dg Morita equivalence} $\mathscr{C}\simeq_{\mathrm{Mor}}\mathscr{D}$ is represented by a dg bimodule that induces an equivalence on perfect modules. The dg categories $\Perf(\mathscr{C})$ and $\Perf(\mathscr{D})$ are then connected by a zigzag of quasi-equivalences \cite[Theorem~3.11 and Section~4.6]{Kel06}.

We call $\mathscr{C}$ \emph{nonzero} in the Morita sense if $H^0\Perf(\mathscr{C})\ne 0$. A small dg or strictly unital $A_\infty$-category $\mathscr{B}$ is connective if $H^i\mathscr{B}(X,Y)=0$ for all objects $X,Y$ and all $i>0$.
\end{definition}

If $\mathscr{C}$ is proper, so is $\Perf(\mathscr{C})$ \cite[Lecture~7, p.~68]{Sei13}.

\subsection{Hochschild complexes and Calabi--Yau structures}\label{sec:hochschild-calabi-yau}

Using the dg model and bimodule conventions above, set
\begin{equation}\label{eq:hochschild-complexes}
\begin{gathered}
\C_\bullet(\mathscr{C})=\mathscr{C}_\Delta^{\op}\otimes^{\mathbb L}_{\mathscr{C}^{\e}}\mathscr{C}_\Delta,\qquad
\C^\bullet(\mathscr{C},M)=\RHom_{\mathscr{C}^{\e}}(\mathscr{C}_\Delta,M),\\
\C^\bullet(\mathscr{C})=\C^\bullet(\mathscr{C},\mathscr{C}_\Delta).
\end{gathered}
\end{equation}
In the tensor product we view the diagonal bimodule as the right $\mathscr{C}^{\e}$-module $\mathscr{C}_\Delta^{\op}$, using the interchange of factors specified above.

We use the unnormalized cyclic bar model for $\C_\bullet(\mathscr{C})$. Write a Hochschild chain as $a_0[a_r|\cdots|a_1]$, where $a_0\colon X_r\to X_0$ and $a_i\colon X_{i-1}\to X_i$ for $1\le i\le r$. The underlying graded space is
\[\bigoplus_{r\ge0}\ \bigoplus_{X_0,\ldots,X_r}
\left(\mathscr{C}(X_r,X_0)[1]\otimes\mathscr{C}(X_{r-1},X_r)[1]\otimes\cdots\otimes\mathscr{C}(X_0,X_1)[1]\right)[-1].
\]
The outer shift leaves $a_0$ unsuspended, so the word has cohomological degree $|a_0|+\maltese_1^r(a)$ \cite[Lecture~8, equation~(8.17)]{Sei13} and \cite[equations~(3-6) and~(3-10)]{Gan23}. A homogeneous word of bar length $r$ thus lies in $\C_j(\mathscr{C})$ with $j=r-\sum_{i=0}^r|a_i|$. The bar inputs appear in descending order. Operations involving $a_0$ follow the cyclic order of the chain.

The cochain model with coefficients in $M$ is a product of Hom complexes indexed by arity and composable sequences of morphisms. For an algebra, its underlying graded space is
\[
\prod_{s\ge0}\Hom_\Bbbk((A[1])^{\otimes s},M[1])[-1].
\]
Applying Hom to the direct sum over bar lengths in the bar resolution produces the product over arities.
For $\phi\in\C^n(A,M)$, the component $\phi_s\colon (A[1])^{\otimes s}\to M$ has degree $n$, or equivalently degree $n-s$ on unsuspended inputs.
See \cite[Sections 5.3--5.4]{Kel06} for the dg totalizations and Section~\ref{sec:bar-differentials} below for the full \(A_\infty\) differentials.

\begin{definition}\label{def:weak-right-calabi-yau}
A \emph{weak right $d$-Calabi--Yau structure} is an isomorphism $\theta\colon  \mathscr{C}_\Delta[d]\xrightarrow{\simeq}\mathscr{C}^\vee$ in the derived category $\mathsf{D}(\mathscr{C}^{\e})$ of left $\mathscr{C}^{\e}$-modules.
\end{definition}

Write $\CC_\bullet(\mathscr{C})$ for the cyclic chain complex computing cyclic homology, formed from the Hochschild mixed complex as in \cite[Section~5.3]{Kel06}.
A \emph{strong right $d$-Calabi--Yau structure} is a morphism $\tau\colon \CC_\bullet(\mathscr{C})\to\Bbbk[-d]$ in $\mathsf{D}(\Bbbk)$ whose restriction to Hochschild chains induces a weak right $d$-Calabi--Yau structure by tensor--Hom adjunction \cite[Definition~3.2]{BD19}.
We use the underlying weak structure to construct the Calabi--Yau norm map.

For proper $\mathscr{C}$, the Yoneda embedding $j\colon \mathscr{C}\to\Perf(\mathscr{C})$ in the dg model is a dg Morita equivalence \cite[Section~4.6]{Kel06}. Since $j$ and $j^{\op}$ are Morita equivalences, restriction along $j^{\e}=j\otimes j^{\op}$ induces an equivalence of derived categories of bimodules. The dg Yoneda lemma and objectwise linear duality give
\[
j^{\e*}\Perf(\mathscr{C})_\Delta\simeq\mathscr{C}_\Delta,
\qquad
j^{\e*}\Perf(\mathscr{C})^\vee\simeq\mathscr{C}^\vee.
\]
A weak right Calabi--Yau structure on $\mathscr{C}$ therefore extends to $\Perf(\mathscr{C})$, uniquely up to bimodule homotopy on fixed resolutions.
Morita invariance of the mixed complex transports strong structures \cite[Theorem~5.2(a)]{Kel06}.
Naturality of tensor--Hom adjunction makes this transport compatible with the transport of the underlying weak right Calabi--Yau structures.

\subsection{Opposite categories}\label{sec:opposite-convention}

For a dg category, the opposite composition is $f\circ^{\mathrm{op}}g=(-1)^{|f||g|}g\circ f$.
The reflection isomorphism on Hochschild chains associated with passage to the opposite category $\mathfrak{r}_{\mathscr{C}}\colon\C_\bullet(\mathscr{C})\to\C_\bullet(\mathscr{C}^{\op})$ is given by
\begin{equation}\label{eq:cyclic-bar-reflection}
\mathfrak{r}_{\mathscr{C}}(a_0[a_r|\cdots|a_1])
=(-1)^{r+\sum_{1\le i<j\le r}\|a_i\|\|a_j\|}a_0[a_1|\cdots|a_r].
\end{equation}
The term $r$ comes from reversing the simplicial orientation, and the sum is the Koszul exponent for reversing the suspended inputs. For an $A_\infty$-category, we interpret $\mathfrak{r}_{\mathscr{C}}$ in $\mathsf{D}(\Bbbk)$ using the dg model of Section~\ref{sec:complexes-modules}.
In Section~\ref{sec:trace-representative}, we compare this reflection with Sheridan's sign convention for the opposite category on suspended morphisms.
The pairing \eqref{eq:proper-pairing} uses the reflection once, in the second argument.

\section{The Calabi--Yau norm map}\label{sec:intrinsic-norm}

We construct the Calabi--Yau norm map from the Mukai pairing, tensor--Hom adjunction and a weak right Calabi--Yau structure.
The adjoint of the pairing sends Hochschild chains to their linear dual.
Adjunction and the Calabi--Yau structure then identify that dual with shifted Hochschild cochains.
The composite is a morphism in $\mathsf{D}(\Bbbk)$ independent of the chosen resolutions and representatives.

\subsection{The Mukai pairing}\label{sec:proper-pairing}

For dg categories $\mathscr{A}$ and $\mathscr{B}$, we use the standard Hochschild K"unneth quasi-isomorphism given by the shuffle map
\begin{equation}\label{eq:hochschild-shuffle}
\kappa_{\mathscr{A},\mathscr{B}}\colon  \C_\bullet(\mathscr{A})\otimes \C_\bullet(\mathscr{B})
\xrightarrow{\simeq}\C_\bullet(\mathscr{A}\otimes\mathscr{B}),
\end{equation}
compatible with the tensor unit, symmetry and associativity in $\mathsf{D}(\Bbbk)$; see \cite[Section 5.1, equation (24)]{She20}.
For the signs, write the bar entries from left to right as $\alpha=a_0[u_1|\cdots|u_p]$ and $\gamma=c_0[v_1|\cdots|v_q]$.
Put $w_i=u_i\otimes1$ and $w_{p+j}=1\otimes v_j$, using the identity at the corresponding object in each interleaving.
For a shuffle $\sigma$ of type $(p,q)$, let $\sigma(i)$ be the position of the $i$-th tensor factor after the shuffle. Then
\[
\begin{aligned}
\kappa_{\mathscr{A},\mathscr{B}}(\alpha\otimes\gamma)
&=\sum_{\sigma\in\operatorname{Sh}(p,q)}
(-1)^{\epsilon(\sigma)}(a_0\otimes c_0)
[w_{\sigma^{-1}(1)}|\cdots|w_{\sigma^{-1}(p+q)}],\\
\epsilon(\sigma)
&=|c_0|\sum_{i=1}^{p}\|u_i\|
+\sum_{\substack{1\le i\le p,\;1\le j\le q\\
\sigma(p+j)<\sigma(i)}}\|u_i\|\,\|v_j\|.
\end{aligned}
\]
The first term accounts for moving $c_0$ past the suspended $u_i$; the second records the inversions of the permutation of suspended tensor factors \cite[Section~2.4]{Shk13}, \cite[equation~(28)]{She20}.

The Hochschild mixed complex is dg Morita invariant \cite[Theorem 5.2]{Kel06}.
In particular, the Yoneda embedding $j\colon  \mathscr{C}\to\Perf(\mathscr{C})$ induces a quasi-isomorphism 
\begin{align}\label{align:j}
    \C_\bullet(j)\colon  \C_\bullet(\mathscr{C})\to \C_\bullet(\Perf(\mathscr{C})).
\end{align}

Since $\Perf(\mathscr{C})$ is proper, its diagonal defines the evaluation dg functor
\[
\ev_{\Perf(\mathscr{C})}\colon  \Perf(\mathscr{C})\otimes\Perf(\mathscr{C})^{\mathrm{op}}\longrightarrow\Perf(\Bbbk),
\qquad (X,Y)\longmapsto\Perf(\mathscr{C})(Y,X),
\]
where the chosen dg model of $\Perf(\Bbbk)$ contains these Hom complexes.
For homogeneous morphisms $f\colon X\to X'$ and $g\colon Y'\to Y$, its action is
\[
\ev_{\Perf(\mathscr{C})}(f\otimes g^{\op})(h)
=(-1)^{|g||h|}f\circ h\circ g,
\qquad h\in\Perf(\mathscr{C})(Y,X).
\]
This is the diagonal action fixed in Section~\ref{sec:complexes-modules}.
On Hochschild chains, the induced map evaluates each entry of a bar word.

The map $\eta_{\Bbbk}\colon\Bbbk\to\C_\bullet(\Perf(\Bbbk))$ sending $1$ to the length-zero chain $[\id_\Bbbk]$ is a quasi-isomorphism. Denote its inverse in $\mathsf{D}(\Bbbk)$ by $\int$.
Indeed, $\Bbbk$ split-generates $\Perf(\Bbbk)$, and the normalized Hochschild complex of the one-object category $\Bbbk$ is concentrated in length zero.
Thus
\[
\int\circ\eta_{\Bbbk}=\id_{\Bbbk},
\qquad
\eta_{\Bbbk}\circ\int
=\id_{\C_\bullet(\Perf(\Bbbk))}
\quad\text{in }\mathsf{D}(\Bbbk).
\]
The map induced by $\int$ on Hochschild homology is the Feigin--Losev--Shoikhet trace \cite[equations~(26)--(27)]{She20}.

The Mukai pairing is
\begin{equation}\label{eq:proper-pairing}
\begin{aligned}
&P_{\mathscr{C}} \colon  \C_\bullet(\mathscr{C})\otimes \C_\bullet(\mathscr{C})\longrightarrow\Bbbk, \\
\text{given by }&\int \C_\bullet(\ev_{\Perf(\mathscr{C})})\,
\kappa_{\Perf(\mathscr{C}),\Perf(\mathscr{C})^{\mathrm{op}}}
(\id\otimes\mathfrak{r}_{\Perf(\mathscr{C})})(\C_\bullet(j)\otimes \C_\bullet(j)),
\end{aligned}
\end{equation}
where $\mathfrak{r}$, $\kappa$, and $\C_\bullet(j)$ are given in~\eqref{eq:cyclic-bar-reflection}, \eqref{eq:hochschild-shuffle}, and~\eqref{align:j}, respectively; see \cite[Section~5.1, equations~(24)--(28)]{She20}.
This defines a morphism in $\mathsf{D}(\Bbbk)$ because $\int$ is the inverse of $\eta_{\Bbbk}$ there.
On finite-dimensional complexes, $\int$ is represented by the chain map given by the supertrace in length zero and zero in positive lengths \cite[Lemma 5.2]{She20}.
More explicitly, on the full dg subcategory of bounded finite-dimensional complexes this representative is
\[
T_0[T_1|\cdots|T_r]\longmapsto
\begin{cases}
\displaystyle\sum_i(-1)^i\tr(T_0|_{V^i}),
& r=0,\quad T_0\in\End^0(V),\\[2pt]
0,&\text{otherwise}.
\end{cases}
\]
Graded cyclicity makes this a chain map, and its value on $\id_{\Bbbk}$ is one.
For any perfect complex $V$ and closed degree-zero endomorphism $T$, its value on the class of $T$ is therefore $\sum_i(-1)^i\tr(H^i(T))$.

Since the evaluation functor associated with the diagonal bimodule sends $a\otimes b$ to $x\mapsto(-1)^{|b||x|}axb$, the length-zero pairing for an ordinary finite-dimensional algebra is $\tr_A(L_aR_b)$.
Section~\ref{sec:trace-representative} translates the trace formula of \cite[Proposition 5.22]{She20} into our Hochschild bar convention.

We can also compute the pairing directly in the dg model of $\mathscr{C}$.
Properness gives $\ev_{\mathscr{C}}\colon\mathscr{C}\otimes\mathscr{C}^{\op}\to\Perf(\Bbbk)$, with $(X,Y)\mapsto\mathscr{C}(Y,X)$ and the same signed action on morphisms.
The dg Yoneda lemma identifies $\Perf(\mathscr{C})(jY,jX)$ with $\mathscr{C}(Y,X)$ compatibly with that action, so naturality of the shuffle and reflection gives
\[
P_{\mathscr{C}}(\alpha,\beta)
=\int \C_\bullet(\ev_{\mathscr{C}})
\kappa_{\mathscr{C},\mathscr{C}^{\op}}
\bigl(\alpha\otimes\mathfrak{r}_{\mathscr{C}}(\beta)\bigr)
\]
in $\mathsf{D}(\Bbbk)$.
Thus the reflection occurs once, in the second input, and evaluation has the order $\mathscr{C}(Y,X)$.
For a dg model whose Hom complexes are finite-dimensional as graded spaces, the shuffle of words of lengths $p,q$ has length $p+q$, and evaluation preserves that length.
The supertrace representative consequently vanishes for $p+q>0$; for homogeneous endomorphisms $a$ of $X$ and $b$ of $Y$, its length-zero value is
\[
P_{\mathscr{C}}(a,b)
=\str_{\mathscr{C}(Y,X)}
\bigl(h\longmapsto(-1)^{|b||h|}a\circ h\circ b\bigr).
\]
In particular, for any proper $\mathscr{C}$ the induced pairing on the Hochschild homology classes of identity morphisms is
\[
P_{\mathscr{C}}([\id_X],[\id_Y])
=\sum_i(-1)^i\dim_{\Bbbk}H^i\mathscr{C}(Y,X).
\]
On a finite-dimensional $A_\infty$-model, higher operations can contribute to words of positive length, as in~\eqref{eq:proper-pairing-trace}.

\subsection{The dual of Hochschild chains}\label{sec:tensor-hom-adjunction}

Following \cite[Section~3.1]{BD19}, we write $\Psi_{\mathscr{C}}$ for the quasi-isomorphism induced by tensor--Hom adjunction.

\begin{proposition}\label{prop:dual-chains-adjunction}
For every small dg or strictly unital $A_\infty$-category $\mathscr{C}$ (not necessarily proper), there is a natural quasi-isomorphism
\begin{equation}\label{eq:dual-chains-adjunction}
\Psi_{\mathscr{C}}\colon \C_\bullet(\mathscr{C})^\vee\xrightarrow{\simeq}\C^\bullet(\mathscr{C},\mathscr{C}^\vee).
\end{equation}
\end{proposition}

\begin{proof}
Tensor--Hom adjunction \cite[Section 3.8]{Kel06} gives
\[
\RHom_\Bbbk(\mathscr{C}_\Delta^{\op}\otimes_{\mathscr{C}^{\e}}^{\mathbb L}\mathscr{C}_\Delta,\Bbbk)
\simeq\RHom_{\mathscr{C}^{\e}}(\mathscr{C}_\Delta,\mathscr{C}^\vee).
\]
Here $\mathscr{C}^\vee$ is the objectwise linear dual of $\mathscr{C}_\Delta^{\op}$, as specified above.
On a two-sided bar resolution, this is the termwise tensor--Hom isomorphism, which commutes with composition and module actions.
The linear dual of the direct sum over bar lengths is the product of cochains with coefficients in $\mathscr{C}^\vee$ over all arities.
This argument works without requiring the entire chain complex to be dualizable.
For an $A_\infty$-category, we apply this argument in the dg model of Section~\ref{sec:complexes-modules}; the induced bimodule equivalence identifies the diagonal and its dual.
\end{proof}

The formula in the Hochschild bar model~\eqref{eq:signed-bar-adjunction} moves the distinguished input past the suspended bar inputs.
Proposition~\ref{prop:signed-bar-adjunction} checks its signs against the sign conventions for the Hochschild differentials of Section~\ref{sec:bar-differentials}.

\subsection{Construction of the Calabi--Yau norm map}\label{sec:norm-construction}

Fix a weak right $d$-Calabi--Yau structure $\theta\colon  \mathscr{C}_\Delta[d]\simeq\mathscr{C}^\vee$.
On the chosen bimodule resolutions, we apply $\Psi_{\mathscr{C}}$ and then postcompose with a chain representative of the inverse $\theta^{-1}$ in the derived category of bimodules to obtain
\begin{equation}\label{eq:calabi-yau-cochains}
(\theta^{-1})_*\Psi_{\mathscr{C}}\colon \C_\bullet(\mathscr{C})^\vee\xrightarrow{\simeq}\C^\bullet(\mathscr{C})[d],
\end{equation}
where postcomposition by $\theta^{-1}$ takes values in $\C^\bullet(\mathscr{C},\mathscr{C}_\Delta[d])$, identified canonically with $\C^\bullet(\mathscr{C})[d]$. Write 
\[
P_{\mathscr{C}}^\sharp(\alpha)(\beta)=P_{\mathscr{C}}(\alpha,\beta).
\]

\begin{construction}\label{constr:intrinsic-norm}
Let $\mathscr{C}$ be a small proper dg or strictly unital $A_\infty$-category with weak right $d$-Calabi--Yau structure $\theta$.
Define the \emph{Calabi--Yau norm map} by the composite
\begin{equation}\label{eq:intrinsic-norm}
N_{\mathscr{C},\theta}=(\theta^{-1})_*\Psi_{\mathscr{C}}P_{\mathscr{C}}^\sharp\colon
\C_\bullet(\mathscr{C})\longrightarrow \C^\bullet(\mathscr{C})[d]
\end{equation}
in $\mathsf{D}(\Bbbk)$.
\end{construction}
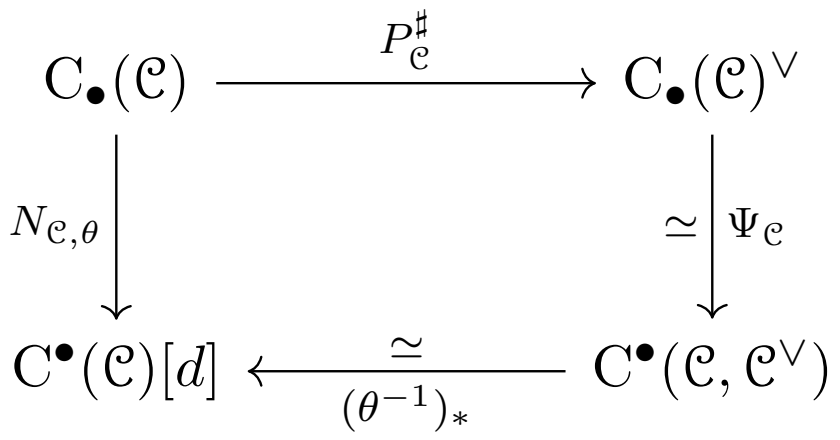
\[
\begin{tikzcd}[column sep=5.5em,row sep=3.2em,
  every arrow/.append style={line width=.45pt}]
\C_\bullet(\mathscr{C})
  \arrow[r,"{P_{\mathscr{C}}^{\sharp}}"]
  \arrow[d,"{N_{\mathscr{C},\theta}}"']
& \C_\bullet(\mathscr{C})^\vee
  \arrow[d,"{\Psi_{\mathscr{C}}}","{\simeq}"'] \\
\C^\bullet(\mathscr{C})[d]
& \C^\bullet(\mathscr{C},\mathscr{C}^\vee)
  \arrow[l,"{(\theta^{-1})_*}","{\simeq}"']
\end{tikzcd}
\]
{\centering\small\itshape The norm factors through the adjoint pairing, tensor--Hom identification, and coefficient isomorphism.\par}

The Mukai pairing is fixed in $\mathsf{D}(\Bbbk)$, adjunction is natural under quasi-isomorphisms between resolutions, and $\theta^{-1}$ is fixed in the derived category of bimodules.
Thus~\eqref{eq:intrinsic-norm} is independent of the chosen resolutions.
On fixed resolutions, changing the closed degree-zero representative of $\theta^{-1}$ in the derived category gives homotopic induced maps on Hochschild cochains and hence the same Calabi--Yau norm map in $\mathsf{D}(\Bbbk)$.

Shifting $N_{\mathscr{C},\theta}$ gives $N_{\mathscr{C},\theta}[-d]\colon \C_\bullet(\mathscr{C})[-d]\to \C^\bullet(\mathscr{C})$.
A chain representative sends $\C_i(\mathscr{C})$ to $\C^{d-i}(\mathscr{C})$.
Its mapping cone
\[
\widehat{\C}{}^{\bullet}(\mathscr{C})=\cone(N_{\mathscr{C},\theta}[-d])
\]
is the \emph{Tate--Hochschild complex} of $(\mathscr{C},\theta)$.
Homotopic representatives of $N_{\mathscr{C},\theta}[-d]$ have isomorphic mapping cones, so this quasi-isomorphism type is independent of the chosen representative.
In Section~\ref{sec:tate-hochschild}, we study this complex and its dependence on $\theta$.
In Section~\ref{sec:morita-invariance}, we prove its invariance under Morita equivalences respecting the Calabi--Yau structures.

In a general $A_\infty$ model, the formula for $(\theta^{-1})_*$ involves all components of the inverse bimodule morphism.
When the chosen representative of $\theta^{-1}$ is a strict closed degree-zero bimodule morphism, one applies $\theta^{-1}$ to the value of each cochain component, as we establish for the finite-dimensional cyclic $A_\infty$-algebras below.

\section{The contraction formula for cyclic \texorpdfstring{$A_\infty$}{A-infinity}-algebras}\label{sec:cyclic-norm}

For a finite-dimensional cyclic $A_\infty$-algebra, we construct the map $\gamma_\omega$ by contracting two operations with the inverse tensor of the cyclic pairing.
The tensor construction determines the degree and signs of the map and shows that it is independent of the chosen basis.
We bound the arities of the higher components and give an example in which they are nonzero.
To identify this map with the categorical norm map, we use the trace formula of Section~\ref{sec:trace-representative} and complete the comparison in Section~\ref{sec:trace-contraction-comparison}.

\subsection{The cyclic pairing}\label{sec:cyclic-form-adjoint}

\begin{definition}\label{def:cyclic-ainfinity}
A \emph{cyclic $A_\infty$-algebra of dimension $d$} is a strictly unital $A_\infty$-algebra $A$ equipped with a nondegenerate $\Bbbk$-valued bilinear pairing $\omega$ of degree $-d$ satisfying the following identities for homogeneous inputs and every $n\ge1$:
\begin{equation}\label{eq:cyclicity}
\omega\bigl(y,\mu^n(x_n,\ldots,x_1)\bigr)
=(-1)^{\|y\|\maltese_{1}^{n}(x)}
\omega\bigl(x_n,\mu^n(x_{n-1},\ldots,x_1,y)\bigr),
\end{equation}
\begin{equation}\label{eq:cyclic-form-symmetry}
\omega(x,y)=(-1)^{1+\|x\|\|y\|}\omega(y,x).
\end{equation}
The integer $d$ specifies the grading of the pairing: $\omega(A^p,A^q)=0$ unless $p+q=d$.
We use Seidel's operations $\mu^n$ of degree $2-n$, with the conventions of Section~\ref{sec:complexes-modules} and the reduced-degree notation of~\eqref{eq:reduced-degree-sums}.
Operations use the input order $\mu^n(x_n,\ldots,x_1)$ of~\eqref{eq:seidel-identities}.
\end{definition}

Following~\cite[Lecture~7, equations~(7.10)--(7.11)]{Sei13}, we place the element $y$ in the first argument of $\omega$ in~\eqref{eq:cyclicity}.
When the operation is placed in the first argument instead, the equivalent cyclicity identity is
\[
\omega\bigl(\mu^n(x_n,\ldots,x_1),y\bigr)
=(-1)^{\|y\|\maltese_{1}^{n}(x)+\|y\|+\|x_1\|}
\omega\bigl(\mu^n(y,x_n,\ldots,x_2),x_1\bigr).
\]

For the rest of this section, fix a cyclic $A_\infty$-algebra $A$ of dimension $d$ that is finite-dimensional as a total graded vector space.
For homogeneous $x,y\in A$, define
\begin{equation}\label{eq:cyclic-form-adjoint}
\theta_\omega\colon A_\Delta[d]\longrightarrow A^\vee,\qquad
\theta_\omega(s^d x)(y)=(-1)^{|y|}\omega(x,y),
\end{equation}
where $s^d\colon  A\to A[d]$ denotes the identity on the underlying graded vector space with the grading shifted, of degree $-d$.
By~\eqref{eq:cyclic-form-symmetry}, the associated pairing $(x,y)\mapsto\theta_\omega(s^d x)(y)$ is graded symmetric with respect to the unsuspended grading.
Proposition~\ref{prop:cyclic-bimodule-isomorphism} proves that $\theta_\omega$ is a closed bimodule map.
For the differential sign, substitute $d_Ax=(-1)^{|x|}\mu^1(x)$ in~\eqref{eq:cyclicity}--\eqref{eq:cyclic-form-symmetry} to obtain
\[
\omega(d_Ax,y)=(-1)^{|x|}\omega(x,d_Ay).
\]
Since $d_Ay$ has degree $|y|+1$, the factor $(-1)^{|y|}$ in~\eqref{eq:cyclic-form-adjoint} gives $d_{A^\vee}\theta_\omega=\theta_\omega d_{A[d]}$.

Choose a homogeneous basis $e_\lambda \in A$ with dual basis $e^\lambda \in A^\vee$, and define its left dual basis $(f_\lambda)$ with respect to $\omega$ by $\omega(f_\lambda,x)=e^\lambda(x)$.
Then
\begin{equation}\label{eq:dual-basis-degrees}
|f_\lambda|=d-|e_\lambda|,\qquad
\|f_\lambda\|=d-\|e_\lambda\|-2,\qquad
\theta_\omega^{-1}(e^\lambda)=(-1)^{|e_\lambda|}s^d f_\lambda.
\end{equation}
The tensor $\sum_\lambda f_\lambda\otimes e_\lambda$, in this order, is independent of the basis and satisfies
\[
\sum_\lambda(-1)^{|e_\lambda|}\theta_\omega^{-1}(e^\lambda)\otimes e_\lambda
=\sum_\lambda s^d f_\lambda\otimes e_\lambda.
\]
The factor $(-1)^{|e_\lambda|}$ is the Koszul sign for flipping the usual coevaluation.

\begin{lemma}\label{lem:inverse-tensor-symmetry}
The inverse tensor of the cyclic pairing $\omega$ satisfies
\begin{equation}\label{eq:inverse-tensor-symmetry}
\sum_\rho f_\rho\otimes e_\rho
=\sum_\lambda(-1)^{1+\|e_\lambda\|\|f_\lambda\|}e_\lambda\otimes f_\lambda.
\end{equation}
For every $v\in A$, we have $v=\sum_\lambda\omega(v,e_\lambda)f_\lambda$.
\end{lemma}

\begin{proof}
Expanding $\omega(v,-)$ in the basis $(e^\lambda)$ of $A^\vee$ gives
\[
\omega(v,-)
=\sum_\lambda \omega(v,e_\lambda)e^\lambda
=\omega\Bigl(\sum_\lambda \omega(v,e_\lambda)f_\lambda,-\Bigr).
\]
By nondegeneracy, we have $v=\sum_\lambda \omega(v,e_\lambda)f_\lambda$.

By \eqref{eq:cyclic-form-symmetry} and $\omega(f_\rho,e_\lambda)=\delta_{\rho\lambda}$, we have
\[
\omega\bigl((-1)^{1+\|e_\lambda\|\|f_\lambda\|}e_\lambda,f_\rho\bigr)
=\delta_{\lambda\rho}.
\]
Thus, in the basis $(f_\lambda)$, the ordered inverse tensor is
\[
\sum_\lambda (-1)^{1+\|e_\lambda\|\|f_\lambda\|}e_\lambda\otimes f_\lambda.
\]
Independence of the inverse tensor from the choice of dual bases gives \eqref{eq:inverse-tensor-symmetry}.
\end{proof}

\subsection{The contraction formula}\label{sec:two-vertex-contraction}

We use the following bar models for the Hochschild chain and cochain complexes
\[
\C_\bullet(A)=\bigoplus_{r\ge0}(A[1])^{\otimes(r+1)}[-1],\qquad
\C^\bullet(A)=\prod_{s\ge0}\Hom_\kk((A[1])^{\otimes s},A[1])[-1].
\]
In the following section we derive their differentials and relate them to Seidel's convention, in which insertion signs count reduced degrees to the right; see Section~\ref{sec:bar-differentials}.
Fix $\alpha=a_0[a_r|\cdots|a_1]$ and $b_s,\ldots,b_1$.
The $a_i$ belong to the input Hochschild chain, and the $b_i$ are the arguments of the resulting cochain.
We use the strings and reduced-degree sums from~\eqref{eq:reduced-degree-sums}; in particular, $|\alpha|=1+\maltese_0^r(a)$.
We decompose each of the sequences $\cev{a}_1^r$ and $\cev{b}_1^s$ into three consecutive, possibly empty blocks.
The pairs of ordered block decompositions are indexed by quadruples $(j,\ell,i,m)$ satisfying
\begin{equation}\label{eq:contraction-cuts}
0\le j\le r,\qquad
0\le\ell\le j,\qquad
0\le i\le s,\qquad
0\le m\le i.
\end{equation}
The corresponding ordered decompositions are
\[
\begin{aligned}
(a_0,\cev{a}_1^r)
&=(a_0,\cev{a}_{j+1}^r,\cev{a}_{j-\ell+1}^j,\cev{a}_1^{j-\ell}),\\
\cev{b}_1^s
&=(\cev{b}_{i+1}^s,\cev{b}_{i-m+1}^i,\cev{b}_1^{i-m}).
\end{aligned}
\]
We construct the contraction map in several steps.
Suspend the inverse tensor using the tensor product of graded maps with the Koszul sign rule:
\begin{equation}\label{eq:suspended-inverse-tensor}
(s\otimes s)\left(\sum_\lambda f_\lambda\otimes e_\lambda\right)
=\sum_\lambda(-1)^{|f_\lambda|}(s f_\lambda)\otimes(s e_\lambda).
\end{equation}
Suppressing the suspension symbols in the input lists, insert the two factors of the inverse tensor before the Hochschild chain entries and cochain arguments in the order $(f_\lambda,e_\lambda,a_0,\cev{a}_1^r,\cev{b}_1^s)$.
Interchanging two adjacent homogeneous factors of degrees $p$ and $q$ in $A[1]$ contributes the Koszul sign $(-1)^{pq}$.
With these signs, permute the tensor factors into the order
\begin{equation}\label{eq:contraction-input-order}
(\cev{b}_{i+1}^s,e_\lambda,\cev{a}_1^j,a_0,\cev{a}_{j+1}^r,f_\lambda,\cev{b}_1^i).
\end{equation}
Apply the inner operation to the consecutive block $(\cev{a}_1^{j-\ell},a_0,\cev{a}_{j+1}^r,f_\lambda,\cev{b}_{i-m+1}^i)$.
In the convention of~\eqref{eq:seidel-identities}, inserting the operation contributes the sign from the suspended inputs $b_1,\ldots,b_{i-m}$ to its right.
On suspended inputs the operation has degree one, so passing $b_h$ contributes $(-1)^{|b_h|-1}$, giving the total sign exponent $\sum_{h=1}^{i-m}(|b_h|-1)=\maltese_1^{i-m}(b)$.
Replace the block by the output of the inner operation and apply the outer operation to the resulting word.
Multiply this composite by $(-1)^{r+s}$ and read its output as an element of $A[d]$.
The factor $(-1)^{r+s}$ comes from the conversion between the sign conventions for the two $A_\infty$-operations in Section~\ref{sec:trace-representative}.
With these conventions, the Calabi--Yau norm map of the ground field $\Bbbk$, regarded as an $A_\infty$-algebra concentrated in degree zero, is the identity.
Finally, sum over all pairs of block decompositions and basis indices $\lambda$ to define $\gamma_\omega$.

For $x,y\in A$, write the composition of the two $A_\infty$-operations before multiplying by the prescribed sign as
\begin{equation}\label{eq:unsigned-contraction}
W_{j,\ell,i,m}(x,y)
=\mu^{s-m+\ell+2}\bigl(
\cev{b}_{i+1}^s,x,\cev{a}_{j-\ell+1}^j,
\mu^{r+m-\ell+2}
(\cev{a}_1^{j-\ell},a_0,\cev{a}_{j+1}^r,y,\cev{b}_{i-m+1}^i),
\cev{b}_1^{i-m}\bigr).
\end{equation}
Empty strings are omitted; they are never replaced by units.
\begin{figure}[!htbp]
\centering
\begin{tikzpicture}[hc dot/.append style={inner sep=1pt},x=1cm,y=1cm,
  wr label/.style={font=\small,inner sep=1pt}]
  \coordinate (wr-outer) at (1.60,0);
  \coordinate (wr-inner) at (1.50,1.25);
  \node[anchor=base east,inner sep=0pt,font=\small] (wr-summand) at (-3.46,3.85)
    {$\displaystyle\sum_{\mathrm{decompositions},\lambda}
      (-1)^{\Theta^\omega_{\lambda;j,\ell,i,m}}s^d$};
  \node[anchor=base east,inner sep=0pt] (wr-map) at ($(wr-summand.base west)+(-.14,0)$)
    {$\longmapsto$};
  \coordinate (wr-source) at ($(wr-map.base west)+(-1.13,.10)$);
  \draw[hc line,postaction={decorate},decoration={markings,
    mark=at position .12 with {\arrow{Latex[length=1.35mm,width=1mm]}}}]
    (wr-source) circle[radius=.90cm];
  \foreach \a in {225,315}
    \draw[hc line] ($(wr-source)+(\a:.85)$) -- ($(wr-source)+(\a:.95)$);
  \node[hc mark,inner sep=1.4pt] at ($(wr-source)+(0,-.90)$) {};
  \node[wr label] at ($(wr-source)+(-.87,-.90)$) {$a_1$};
  \node[wr label] at ($(wr-source)+(.87,-.90)$) {$a_r$};
  \node[wr label,text=hcblue] at ($(wr-source)+(0,-1.19)$) {$a_0$};
  \node[wr label] at ($(wr-source)+(0,.05)$) {$\alpha$};
  \draw[hc bar] (-3.2,4.35)
    .. controls (-3.12095,3.7875) and (-3.15013,3.28575) .. (-3.02411,2.8407)
    .. controls (-2.31,0.31875) and (0.3675,-0.3825) .. (wr-outer);
  \draw[hc bar] (-2.77,4.35)
    .. controls (-2.69727,3.8325) and (-2.76295,3.37125) .. (-2.6625,2.96119)
    .. controls (-2.09325,0.6375) and (0.3675,-0.0425) .. (wr-outer);
  \draw[hc A tree] (wr-outer)
    .. controls (0.3,0.32) and (-2.3,0.8) .. (-2.15,3.1)
    .. controls (-2.05,5.15) and (-0.3,6.15) .. (1.25,6.05)
    .. controls (2.75,5.97) and (2.9,3.9) .. (2.75,2.9)
    .. controls (2.62,2.1) and (2.419,2.169) .. (wr-inner);
  \draw[hc bar] (1.67851,4.33944)
    .. controls (1.05,5.4) and (-1.5,5.2) .. (-1.35,3)
    .. controls (-1.3,1.4) and (0.5,0.68) .. (wr-outer);
  \draw[hc bar] (0.79218,4.49572)
    .. controls (0.55,5) and (-1,4.2) .. (-0.85,3)
    .. controls (-0.82,1.8) and (0.7,0.9) .. (wr-outer);
  \draw[hc bar] (0.32058,4.1)
    .. controls (-0.5,3.6) and (-0.65,2.8) .. (-0.45,2.3)
    .. controls (-0.15,1.6) and (0.85,1.2) .. (wr-outer);
  \draw[hc bar] (0.20342,3.72844)
    .. controls (-0.3,3) and (-0.3,2.3) .. (0.18,1.75)
    .. controls (0.55,1.3) and (1.2,1.25) .. (wr-outer);
  \draw[hc bar] (0.32058,3.2)
    .. controls (0.3,2.7) and (0.435,1.996) .. (wr-inner);
  \draw[hc A] (1.1,2.75)
    .. controls (1.1,2.2) and (1.057,2.2) .. (wr-inner);
  \draw[hc bar] (1.67851,2.96056)
    .. controls (2,2.6) and (1.563,2.448) .. (wr-inner);
  \draw[hc bar] (1.96933,3.88294)
    .. controls (2.55,3.65) and (2.75,3.4) .. (2.2,2.7)
    .. controls (1.98,2.42) and (1.93,2.37) .. (wr-inner);
  \draw[hc bar] (3.35,4.35)
    .. controls (3.2,2.85) and (2.688,1.779) .. (wr-inner);
  \draw[hc bar] (3.78,4.35)
    .. controls (3.75,2.25) and (2.79,1.408) .. (wr-inner);
  \draw[hc bar] (4.3,4.35)
    .. controls (4.27,2.47) and (3.88,.57) .. (wr-outer);
  \draw[hc bar] (4.73,4.35)
    .. controls (4.73,2.34) and (4.23,.46) .. (wr-outer);
  \node[wr label,text=hcblue] at (.55,6.30) {inverse tensor};
  \node[wr label,text=hcblue] at (-1.75,3.10) {$e_\lambda$};
  \node[wr label,text=hcblue] at (2.22,4.87) {$f_\lambda$};
  \node[wr label,above] at (-2.99,4.49) {$B_+$};
  \node[wr label,above] at (3.56,4.49) {$B_0$};
  \node[wr label,above] at (4.52,4.49) {$B_-$};

  \coordinate (wr-circle) at (1.10,3.65);
  \draw[hc line,postaction={decorate},decoration={markings,
    mark=at position .965 with {\arrow{Latex[length=1.4mm,width=1.05mm]}}}]
    (wr-circle) circle[radius=.90cm];
  \foreach \a in {15,50,110,150,175,210,310}
    \draw[hc line] ($(wr-circle)+(\a:.86)$) -- ($(wr-circle)+(\a:.94)$);
  \node[hc mark,inner sep=1.55pt] at (1.10,2.75) {};
  \node[wr label] at (.79,3.99) {$A_0$};
  \node[wr label] at (.81,3.35) {$A_-$};
  \node[wr label] at (1.55,3.74) {$A_+$};
  \node[wr label,text=hcblue] at (.82,2.50) {$a_0$};

  \draw[hc A] (wr-inner) -- (wr-outer);
  \draw[hc A] (wr-outer) -- ++(0,-1.74) coordinate (wr-output);
  \node[hc dot] at (wr-inner) {};
  \node[hc dot] at (wr-outer) {};
  \node[wr label,anchor=west] at (1.61,1.05) {$\mu^{r+m-\ell+2}$};
  \node[wr label,anchor=west] at (1.98,-.38) {$\mu^{s-m+\ell+2}$};
  \node[wr label,text=hcblue] at ($(wr-output)+(0,-.28)$) {$W_{j,\ell,i,m}(e_\lambda,f_\lambda)$};
\end{tikzpicture}
\[
\begin{aligned}
A_+&=\cev{a}_{j+1}^{r},& A_0&=\cev{a}_{j-\ell+1}^{j},& A_-&=\cev{a}_1^{j-\ell},\\
B_+&=\cev{b}_{i+1}^{s},& B_0&=\cev{b}_{i-m+1}^{i},& B_-&=\cev{b}_1^{i-m}.
\end{aligned}
\]
\caption{The contraction formula~\eqref{eq:cyclic-norm} for $(\gamma_\omega(\alpha))_s(b_s,\ldots,b_1)$, with sign exponent~\eqref{eq:cyclic-norm-sign}. Read the blocks of the input Hochschild chain counterclockwise from $a_0$.}
\label{fig:norm-ribbon}
\end{figure}

\begin{proposition}\label{prop:cyclic-contraction}
The contraction formula is
\begin{equation}\label{eq:cyclic-norm}
(\gamma_\omega(\alpha))_s(b_s,\ldots,b_1)
=\sum_{\mathrm{decompositions},\lambda}
(-1)^{\Theta^\omega_{\lambda;j,\ell,i,m}}s^d W_{j,\ell,i,m}(e_\lambda,f_\lambda),
\end{equation}
with exponent
\begin{equation}\label{eq:cyclic-norm-sign}
\begin{aligned}
\Theta^\omega_{\lambda;j,\ell,i,m}\equiv{}&
(d+\|e_\lambda\|)\maltese_{0}^{r}(a)+d\|e_\lambda\|
+(d+\maltese_{0}^{r}(a))\maltese_{i+1}^{s}(b)\\
&+\bigl(\|a_0\|+\maltese_{j+1}^{r}(a)\bigr)\maltese_{1}^{j}(a)
+d+\maltese_{1}^{i-m}(b)+r+s+1
\pmod2.
\end{aligned}
\end{equation}
The map is basis independent and has degree zero from $\C_\bullet(A)$ to $\C^\bullet(A)[d]$.
\end{proposition}

\begin{proof}
Applying $s\otimes s$ to $f_\lambda\otimes e_\lambda$ contributes the sign exponent $\|f_\lambda\|+1$.
The inversions in~\eqref{eq:contraction-input-order} contribute
\[
\begin{aligned}
&\|f_\lambda\|\bigl(\|e_\lambda\|+\maltese_{0}^{r}(a)+\maltese_{i+1}^{s}(b)\bigr)
+\|e_\lambda\|\maltese_{i+1}^{s}(b)\\
&\qquad+\bigl(\|a_0\|+\maltese_{j+1}^{r}(a)\bigr)\bigl(\maltese_{1}^{j}(a)+\maltese_{i+1}^{s}(b)\bigr)
+\maltese_{1}^{j}(a)\maltese_{i+1}^{s}(b)\\
&\equiv
\|f_\lambda\|\bigl(\|e_\lambda\|+\maltese_{0}^{r}(a)\bigr)
+(d+\maltese_{0}^{r}(a))\maltese_{i+1}^{s}(b)
+\bigl(\|a_0\|+\maltese_{j+1}^{r}(a)\bigr)\maltese_{1}^{j}(a)
\pmod2,
\end{aligned}
\]
using $\|f_\lambda\|+\|e_\lambda\|\equiv d$.
Moving the inner operation past $b_1,\ldots,b_{i-m}$ adds $\maltese_{1}^{i-m}(b)$ to the exponent, and the factor $(-1)^{r+s}$ adds $r+s$.
Applying $s^d$ to the output introduces no further sign.
The total exponent is therefore
\begin{equation}\label{eq:contraction-sign-expansion}
\begin{aligned}
&\|f_\lambda\|+1
+\|f_\lambda\|\bigl(\|e_\lambda\|+\maltese_{0}^{r}(a)\bigr)
+(d+\maltese_{0}^{r}(a))\maltese_{i+1}^{s}(b)\\
&\qquad+\bigl(\|a_0\|+\maltese_{j+1}^{r}(a)\bigr)\maltese_{1}^{j}(a)
+\maltese_{1}^{i-m}(b)+r+s.
\end{aligned}
\end{equation}
Using $\|f_\lambda\|\equiv d+\|e_\lambda\|$ and $\|e_\lambda\|^2\equiv\|e_\lambda\|$ gives~\eqref{eq:cyclic-norm-sign}.

The inverse tensor, the permutation and both structure operations are basis independent, so the construction is already basis independent before expanding the signs.
The arities of the two operations are $s-m+\ell+2$ and $r+m-\ell+2$, whose sum is $r+s+4$.
Since $|f_\lambda|+|e_\lambda|=d$, the cohomological degree of the output is
\[
|W_{j,\ell,i,m}(e_\lambda,f_\lambda)|
=\sum_{h=0}^r|a_h|+\sum_{h=1}^s|b_h|+d-r-s
=|\alpha|+\maltese_{1}^{s}(b)+d.
\]
Thus the $A[d]$-valued cochain has degree $|\alpha|$.
\end{proof}

\subsection{Arity bounds}\label{sec:totalizations-arity}

For fixed $(r,s)$, there are finitely many pairs of block decompositions and terms in the expansion of the inverse tensor.
A chain has finitely many nonzero components with respect to bar length $r$, while the product defining $\C^\bullet(A)$ allows cochains with nonzero components in infinitely many arities.

Write $(\gamma_\omega)_{s,r}$ for the arity-$s$ component on chains of length $r$. Both operations have arity at least two, and the sum of their arities is $r+s+4$.
Consequently, if $\mu^n=0$ for $n>R_0$, then
\begin{equation}\label{eq:norm-arity-bound}
(\gamma_\omega)_{s,r}=0
\qquad\text{when }r+s>2R_0-4.
\end{equation}
In the dg case, $\mu^n=0$ for $n\ge3$, so only $(r,s)=(0,0)$ can survive.

Consider first the terms with total input length $r+s=1$.
For $(r,s)=(1,0)$, there are three pairs of block decompositions.
Here $i=m=0$ and $(j,\ell)=(0,0),(1,0),(1,1)$, so~\eqref{eq:cyclic-norm} becomes
\begin{equation}\label{eq:first-higher-norm-component}
\begin{aligned}
\bigl(\gamma_\omega(a_0[a_1])\bigr)_0
={}&\sum_\lambda
(-1)^{(d+\|e_\lambda\|)(\|a_0\|+\|a_1\|)+d\|e_\lambda\|+d}s^d
\Bigl(\mu^2\bigl(e_\lambda,\mu^3(a_0,a_1,f_\lambda)\bigr)\\
&\quad+(-1)^{\|a_0\|\|a_1\|}
\mu^2\bigl(e_\lambda,\mu^3(a_1,a_0,f_\lambda)\bigr)\\
&\quad+(-1)^{\|a_0\|\|a_1\|}
\mu^3\bigl(e_\lambda,a_1,\mu^2(a_0,f_\lambda)\bigr)\Bigr).
\end{aligned}
\end{equation}
In the terms with $r+s=1$, $\mu^3$ occurs at either vertex.
The following example also has a nonzero arity-one component.

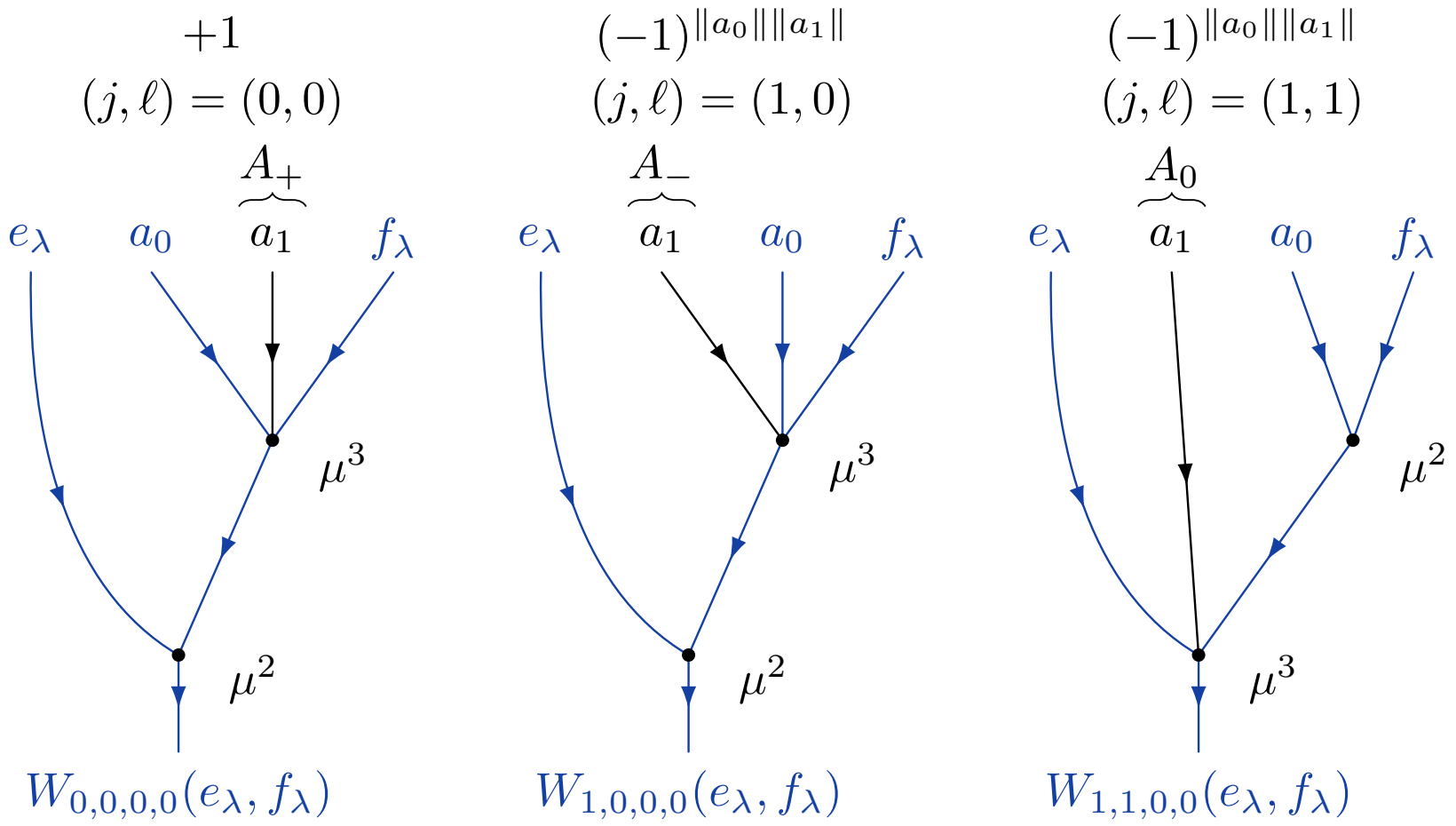
\begin{figure}[!htbp]
\centering
\begin{tikzpicture}[hc dot/.append style={inner sep=1pt},x=1cm,y=1cm,
  cut label/.style={font=\small,inner sep=1pt},
  cut brace/.style={draw=black,line width=.35pt,decorate,
    decoration={brace,amplitude=2.8pt}}]
  \begin{scope}[xshift=-3.8cm]
    \coordinate (cut-00-in) at (0.45,0.7);
    \coordinate (cut-00-out) at (-0.25,-0.9);
    \draw[hc A] (-1.35,1.95)
      .. controls (-1.37,0.75) and (-1.1,-0.4) .. (cut-00-out);
    \draw[hc A] (-0.45,1.95) -- (cut-00-in);
    \draw[hc bar] (0.45,1.95) -- (cut-00-in);
    \draw[hc A] (1.35,1.95) -- (cut-00-in);
    \draw[hc A] (cut-00-in) -- (cut-00-out);
    \draw[hc A] (cut-00-out) -- (-0.25,-1.62);
    \node[cut label,text=hcblue] at (-1.35,2.20) {$e_\lambda$};
    \node[cut label,text=hcblue] at (-0.45,2.20) {$a_0$};
    \node[cut label] at (0.45,2.20) {$a_1$};
    \node[cut label,text=hcblue] at (1.35,2.20) {$f_\lambda$};
    \draw[cut brace] (0.2,2.44) -- (0.7,2.44);
    \node[cut label] at (0.45,2.73) {$A_+$};
    \node[cut label] at (0,3.22) {$(j,\ell)=(0,0)$};
    \node[cut label] at (0,3.72) {$+1$};
    \node[hc dot] at (cut-00-in) {};
    \node[hc dot] at (cut-00-out) {};
    \node[cut label,anchor=west] at (0.75,0.5) {$\mu^3$};
    \node[cut label,anchor=west] at (.08,-1.08) {$\mu^2$};
    \node[cut label,text=hcblue] at (-.25,-1.94) {$W_{0,0,0,0}(e_\lambda,f_\lambda)$};
  \end{scope}
  \begin{scope}[xshift=0cm]
    \coordinate (cut-10-in) at (0.45,0.7);
    \coordinate (cut-10-out) at (-0.25,-0.9);
    \draw[hc A] (-1.35,1.95)
      .. controls (-1.37,0.75) and (-1.1,-0.4) .. (cut-10-out);
    \draw[hc bar] (-0.45,1.95) -- (cut-10-in);
    \draw[hc A] (0.45,1.95) -- (cut-10-in);
    \draw[hc A] (1.35,1.95) -- (cut-10-in);
    \draw[hc A] (cut-10-in) -- (cut-10-out);
    \draw[hc A] (cut-10-out) -- (-0.25,-1.62);
    \node[cut label,text=hcblue] at (-1.35,2.20) {$e_\lambda$};
    \node[cut label] at (-0.45,2.20) {$a_1$};
    \node[cut label,text=hcblue] at (0.45,2.20) {$a_0$};
    \node[cut label,text=hcblue] at (1.35,2.20) {$f_\lambda$};
    \draw[cut brace] (-0.7,2.44) -- (-0.2,2.44);
    \node[cut label] at (-0.45,2.73) {$A_-$};
    \node[cut label] at (0,3.22) {$(j,\ell)=(1,0)$};
    \node[cut label] at (0,3.72) {$(-1)^{\|a_0\|\|a_1\|}$};
    \node[hc dot] at (cut-10-in) {};
    \node[hc dot] at (cut-10-out) {};
    \node[cut label,anchor=west] at (0.75,0.5) {$\mu^3$};
    \node[cut label,anchor=west] at (.08,-1.08) {$\mu^2$};
    \node[cut label,text=hcblue] at (-.25,-1.94) {$W_{1,0,0,0}(e_\lambda,f_\lambda)$};
  \end{scope}
  \begin{scope}[xshift=3.8cm]
    \coordinate (cut-11-in) at (0.9,0.7);
    \coordinate (cut-11-out) at (-0.25,-0.9);
    \draw[hc A] (-1.35,1.95)
      .. controls (-1.37,0.75) and (-1.1,-0.4) .. (cut-11-out);
    \draw[hc bar] (-0.45,1.95) -- (cut-11-out);
    \draw[hc A] (0.45,1.95) -- (cut-11-in);
    \draw[hc A] (1.35,1.95) -- (cut-11-in);
    \draw[hc A] (cut-11-in) -- (cut-11-out);
    \draw[hc A] (cut-11-out) -- (-0.25,-1.62);
    \node[cut label,text=hcblue] at (-1.35,2.20) {$e_\lambda$};
    \node[cut label] at (-0.45,2.20) {$a_1$};
    \node[cut label,text=hcblue] at (0.45,2.20) {$a_0$};
    \node[cut label,text=hcblue] at (1.35,2.20) {$f_\lambda$};
    \draw[cut brace] (-0.7,2.44) -- (-0.2,2.44);
    \node[cut label] at (-0.45,2.73) {$A_0$};
    \node[cut label] at (0,3.22) {$(j,\ell)=(1,1)$};
    \node[cut label] at (0,3.72) {$(-1)^{\|a_0\|\|a_1\|}$};
    \node[hc dot] at (cut-11-in) {};
    \node[hc dot] at (cut-11-out) {};
    \node[cut label,anchor=west] at (1.2,0.5) {$\mu^2$};
    \node[cut label,anchor=west] at (.08,-1.08) {$\mu^3$};
    \node[cut label,text=hcblue] at (-.25,-1.94) {$W_{1,1,0,0}(e_\lambda,f_\lambda)$};
  \end{scope}
\end{tikzpicture}
\caption{The three ordered block decompositions in~\eqref{eq:first-higher-norm-component}, with their relative signs above the trees and the block labels of Figure~\ref{fig:norm-ribbon}. Read inputs left to right at each vertex.}
\label{fig:higher-cuts}
\end{figure}
\begin{example}\label{ex:cyclic-ternary-norm}
Assume $\operatorname{char}\Bbbk\ne2$.
Let $A$ have homogeneous basis
\[
1,x,y,x^*,y^*,t,
\qquad
|1|=|x|=|x^*|=|t|=0,\quad |y|=1,\quad |y^*|=-1.
\]
Give $A$ the unital associative product whose only nonzero products between basis vectors other than $1$ are
\[
xx^*=x^*x=yy^*=t,\qquad y^*y=-t.
\]
Set $\mu^1=0$ and $\mu^2(a,b)=(-1)^{|b|}ab$.
The nonzero values of $\mu^3$ on triples of basis elements are
\begin{equation}\label{eq:cyclic-ternary-example}
\begin{aligned}
\mu^3(x,y,x)&=x,&
\mu^3(y,x,x^*)&=x^*,\\
\mu^3(x,x^*,x)&=-y^*,&
\mu^3(x^*,x,y)&=x^*.
\end{aligned}
\end{equation}
All other higher operations vanish.
Let $\varepsilon\colon A\to\Bbbk$ take the coefficient of $t$, and put $\omega(a,b)=(-1)^{|b|}\varepsilon(ab)$.
Then $A$ is cyclic of dimension zero.
Indeed, $(a,b)\mapsto\varepsilon(ab)$ is nondegenerate and graded symmetric, and associativity gives $\varepsilon((ab)c)=\varepsilon(a(bc))$.
The binary operation $\mu^2$ is therefore cyclic.
The scalar $\omega(a_0,\mu^3(a_3,a_2,a_1))$ equals $1$ on the cyclic rotations of $(x^*,x,y,x)$ and vanishes on every other ordered tuple of basis elements, which verifies~\eqref{eq:cyclicity} for $\mu^3$.
The arity-three $A_\infty$ identity is associativity, and the identities containing $1$ follow from strict unitality.
For basis inputs other than the strict unit $1$, the arity-four identity has nonzero terms only on the cyclic rotations of $(x,y,x,x^*)$, where its two terms are $-t$ and $t$.
In arity five, the only words with a nonzero term containing a composition of two ternary operations are
\[
\begin{gathered}
(x,y,x,y,x),\quad (x,y,x,x^*,x),\quad (x,x^*,x,y,x),\\
(y,x,y,x,x^*),\quad (y,x,x^*,x,y),\quad (x^*,x,y,x,y).
\end{gathered}
\]
Their two nonzero terms are opposite multiples of $x$, $y^*$, $y^*$, $x^*$, $x^*$, and $x^*$, respectively.
In higher arities every term vanishes because $\mu^n=0$ for $n\notin\{2,3\}$.

For this ordered basis, the elements $f_\lambda$ of the left dual basis with respect to $\omega$ are
\[
t,x^*,y^*,x,-y,1.
\]
Substitution into~\eqref{eq:cyclic-norm} gives the following complete list of nonzero values on Hochschild chains formed from basis elements and cochain arguments drawn from the same basis:
\[
\begin{array}{c|ccc}
\alpha
&\bigl(\gamma_\omega(\alpha)\bigr)_0
&\bigl(\gamma_\omega(\alpha)\bigr)_1(x)
&\bigl(\gamma_\omega(\alpha)\bigr)_1(y)\\ \hline
1&2t&-2y^*&-2x^*\\
x[y]\text{ or }y[x]&-2t&2y^*&2x^*
\end{array}
\]
For example, in~\eqref{eq:first-higher-norm-component} with $a_0=x$, $a_1=y$, the first two terms contribute $-t$ each, from $(e_\lambda,f_\lambda)=(x^*,x)$ and $(x,x^*)$, respectively, and the third term vanishes.
Since $\mu^n=0$ for $n>3$, the arity bound leaves only $r+s\le2$; the components with $(r,s)=(2,0)$ or $(0,2)$ vanish by the formulas for the binary and ternary operations.
\end{example}

\section{Proof of the contraction formula}\label{sec:norm-comparison}

We prove that, for a finite-dimensional cyclic $A_\infty$-algebra $A$, the contraction map $\gamma_\omega$ defined by~\eqref{eq:cyclic-norm} represents the Calabi--Yau norm map $N_{A,\theta_\omega}$ of~\eqref{eq:intrinsic-norm}; see Theorem~\ref{thm:cyclic-norm-comparison}.
For the chain-level comparison, we first write the Hochschild differentials and tensor--Hom adjunction in the explicit bar models for a general $A_\infty$-algebra.
For the cyclic algebra of Section~\ref{sec:cyclic-norm}, the cyclic pairing $\omega$ gives a closed bimodule isomorphism.
With this isomorphism, the trace formula for the Mukai pairing gives a representative of the norm map.
We expand the trace and apply cyclicity to recover the contraction formula with its prescribed signs and prove that $\gamma_\omega$ is a chain map.

\subsection{The Hochschild differentials}\label{sec:bar-differentials}

Let $A$ be a strictly unital $A_\infty$-algebra, and let $M$ be an $A$-bimodule as in Section~\ref{sec:complexes-modules}.
Its operations
\[
\mu_M^{m\mid1\mid n}\colon 
(A[1])^{\otimes m}\otimes M\otimes(A[1])^{\otimes n}\longrightarrow M
\]
have degree one, and the bar differential obtained by inserting the algebra and bimodule operations with Koszul insertion signs determined by the reduced degrees of inputs to the right squares to zero.
The distinguished bimodule input has its unsuspended degree, whereas the surrounding algebra inputs have reduced degrees.

We use the following shifted and dual operations:
\begin{equation}\label{eq:shifted-bimodule-operations}
\mu_{M[d]}^{m\mid1\mid n}(\cev{x}_1^m;s^d z;\cev{y}_1^n)
=(-1)^{d\maltese_1^m(x)}
s^d\mu_M^{m\mid1\mid n}(\cev{x}_1^m;z;\cev{y}_1^n),
\end{equation}
\begin{equation}\label{eq:dual-bimodule-operations}
\bigl(\mu_{M^\vee}^{m\mid1\mid n}(\cev{x}_1^m;\lambda;\cev{y}_1^n)\bigr)(a)
=(-1)^{|a|+1}
\lambda\bigl(\mu_M^{n\mid1\mid m}(\cev{y}_1^n;a;\cev{x}_1^m)\bigr).
\end{equation}
The formula for the dual bimodule is~\cite[equation~(2.11)]{Sei17}. In the shifted bimodule, moving $s^d$ past the suspended inputs on its left gives the sign in~\eqref{eq:shifted-bimodule-operations}.
With $d_Mz=(-1)^{|z|+1}\mu_M^{0\mid1\mid0}(z)$, the differentials on the underlying shifted and dual complexes are
\[
d_{M[d]}=(-1)^dd_M,\qquad
d_{M^\vee}\lambda=(-1)^{|\lambda|+1}\lambda d_M.
\]

The degreewise map $s^d z\mapsto(-1)^{d|z|}s^d z$ identifies \eqref{eq:shifted-bimodule-operations} with Seidel's shift convention \cite[equation~(2.10)]{Sei17}.
We use the shift convention of~\eqref{eq:shifted-bimodule-operations} so that shifts agree directly with the standard shifts of cochain complexes.

We next derive the bar differentials in this bar convention.
For homogeneous $x_N,\ldots,x_1$, define an involution on tensor words with every factor suspended by
\[
\iota(s x_N\otimes\cdots\otimes s x_1)
=(-1)^{\binom{\maltese_1^N(x)+1}{2}+N}
s x_N\otimes\cdots\otimes s x_1.
\]
The binomial coefficient is evaluated on the integer $\maltese_1^N(x)$, including when it is negative.
An insertion of $\mu^n$ on $x_{i+n},\ldots,x_{i+1}$ contributes the sign $(-1)^{\maltese_1^i(x)}$ from the $i$ suspended inputs on its right.
The output has total reduced degree $\maltese_1^N(x)+1$ and length $N-n+1$, so conjugation by $\iota$ adds $\maltese_1^N(x)+n$.
The resulting exponent is
\[
\maltese_1^i(x)+\maltese_1^N(x)+n
\equiv\maltese_{i+n+1}^N(x)+\sum_{h=i+1}^{i+n}|x_h|\pmod2.
\]
Thus the exponent for inserting an algebra operation is the sum of the reduced degrees of the inputs to its left and the unsuspended degrees of the inputs to the operation.
Conjugation by $\iota$ leaves the operation $\mu^n$ itself unchanged and preserves the identity that the bar differential squares to zero.

Suspend the distinguished bimodule factor by
\[
\varsigma_M(\cev{x}_1^m;z;\cev{y}_1^n)
=(-1)^{\maltese_1^n(y)}(\cev{x}_1^m;s z;\cev{y}_1^n).
\]
Conjugating the bimodule bar differential in Seidel's convention by $\varsigma_M$ and multiplying by $-1$ gives module component $(-1)^{\maltese_1^n(y)+1}\mu_M^{m\mid1\mid n}$, with every input counted in reduced degree.
Applying $\iota$ gives the exponent
$\maltese_1^m(x)+|z|+m+n+1$ for the bimodule operation, in addition to the exponent from the suspended inputs to its left.
For the diagonal bimodule, the middle suspension cancels the factor in \eqref{eq:diagonal-bimodule-operations}, leaving the algebra operation $\mu^{m+n+1}$.
Because $\iota$ is invariant under permutations, the same calculation applies to cyclic words.

For $\phi\in\C^p(A,M)$, the fully suspended map corresponding to its arity-$s$ component $\phi_s$ has degree $p-1$.
Conjugation on its source and target gives the sign factor for the component
\[
(-1)^{(p-1)\maltese_1^s(b)+\binom p2+s-1}.
\]
Middle suspension sends a homogeneous bimodule premorphism $G\colon M\to N$ to $(-1)^{|G|}\varsigma_N G\varsigma_M^{-1}$.
The resulting map, combined with conjugation by $\iota$, preserves differentials and composition and hence identifies the bar models and the maps induced by bimodule morphisms and functors.
For a functor component of suspended degree zero, the factor is $(-1)^{s-1}$.

On a word $\alpha=a_0[a_r|\cdots|a_1]$, the Hochschild differential $b\colon\C_p(A)\to\C_{p-1}(A)$ with coefficients in the diagonal bimodule $A_\Delta$ is given by
\begin{equation}\label{eq:hochschild-chain-differential}
\begin{aligned}
b(\alpha)
={}&\sum_{0\le i\le j\le r}
(-1)^{\maltese_1^i(a)(|a_0|+\maltese_{i+1}^r(a))+|a_0|+\maltese_{j+1}^r(a)+r-j+i}\mu^{r-j+i+1}(\cev{a}_1^i,a_0,\cev{a}_{j+1}^r)
[a_j|\cdots|a_{i+1}]\\
&+\sum_{0\le i<j\le r}
(-1)^{|a_0|+\maltese_{i+1}^r(a)+j-i+1}
 a_0[a_r|\cdots|a_{j+1}|
\mu^{j-i}(\cev{a}_{i+1}^j)|a_i|\cdots|a_1].
\end{aligned}
\end{equation}
The first sum contains each operation involving the distinguished input exactly once.
Before conjugation by $\iota$, cyclic rotation contributes the exponent
$\maltese_1^i(a)(\|a_0\|+\maltese_{i+1}^r(a))$. The remaining bar inputs contribute $\maltese_{i+1}^j(a)$.
Every consecutive block of suspended algebra inputs appears in the second sum, with sign $(-1)^{\maltese_1^i(a)}$ from the $i$ suspended inputs on its right.
Conjugation by $\iota$ gives the exponents in~\eqref{eq:hochschild-chain-differential}.
The term applying the differential to $a_0$ is $(-1)^{|a_0|}\mu^1(a_0)=d_Aa_0$.
For a dg algebra, the sum of the terms involving $\mu^1$ is the tensor differential on $A\otimes(A[1])^{\otimes r}$.

For $\phi\in\C^p(A,M)$, the arity-$s$ component of its Hochschild differential $\delta_M\phi\in\C^{p+1}(A,M)$ is
\begin{equation}\label{eq:hochschild-cochain-differential}
\begin{aligned}
(\delta_M\phi)_s(\cev{b}_1^s)
={}&\sum_{0\le i\le j\le s}
(-1)^{(p-1)\maltese_{j+1}^s(b)+p+\maltese_{i+1}^s(b)+s-j+i+1}
\mu_M^{s-j\mid1\mid i}
\bigl(\cev{b}_{j+1}^s;\phi_{j-i}(\cev{b}_{i+1}^j);\cev{b}_1^i\bigr)\\
&+\sum_{0\le i<j\le s}
(-1)^{p+\maltese_{i+1}^s(b)+j-i}
\phi_{s-j+i+1}
\bigl(\cev{b}_{j+1}^s,\mu^{j-i}(\cev{b}_{i+1}^j),\cev{b}_1^i\bigr).
\end{aligned}
\end{equation}
In the first sum, the coefficient input has degree $p+\maltese_{i+1}^j(b)$.
Adding the exponent for the bimodule operation to the insertion exponent $(p-1)\maltese_{j+1}^s(b)$ gives the sign exponent in the first sum.
For the second sum we use the sign calculation for insertion of an algebra operation.
The first sum includes the bimodule operations with algebra inputs on both sides of the cochain value; its $i=0,j=s$ term applies $d_M$ to the output.
For $M=A_\Delta$, the factor $\maltese_1^i(b)+1$ from \eqref{eq:diagonal-bimodule-operations} makes the first exponent
\[
(p-1)\maltese_{j+1}^s(b)+p+\maltese_1^s(b)+s-j+i
\]
when the diagonal bimodule operation is written as an algebra operation.
We write $\delta=\delta_{A_\Delta}$ for the differential with coefficients in the diagonal bimodule.
The identities $b^2=0$ and $\delta_M^2=0$ follow from the bar identities by conjugation.
Finally, \eqref{eq:shifted-bimodule-operations} and the change of cochain degree from $p$ to $p-d$ multiply both sums by $(-1)^d$.
Thus the identity on the underlying cochains gives
$\C^\bullet(A,M[d])=\C^\bullet(A,M)[d]$ with the usual cochain shift.

\begin{remark}[Sheridan's sign convention]\label{rem:sheridan-sign-convention}
For the algebra formulas used below, write $\mu_{\mathrm{Sh}}^n$ for the operations of~\cite[Section~3.2]{She20}, with inputs in the same order.
Conjugation by $\iota$ above gives
\[
\mu_{\mathrm{Sh}}^n(x_n,\ldots,x_1)
=(-1)^{\sum_{i=1}^n|x_i|}\mu^n(x_n,\ldots,x_1).
\]
In particular, for a dg algebra,
\[
\mu_{\mathrm{Sh}}^1(x)=d_Ax,
\qquad
\mu_{\mathrm{Sh}}^2(x,y)=(-1)^{|x|}xy,
\]
as in~\cite[Definition~3.4]{She20}.
Thus the conversion at each vertex corresponding to an $A_\infty$-operation contributes the sum of the unsuspended degrees of its inputs.
Sheridan relates the dg and suspended conventions for the opposite category in~\cite[Remarks~3.8 and~3.13]{She20}. In Section~\ref{sec:trace-representative} we use the preceding sign conversion to express his trace formula for the Mukai pairing~\cite[Proposition~5.22]{She20} in our conventions.
\end{remark}

\subsection{From the dual of Hochschild chains to cochains}\label{sec:adjunction-cyclic-pairing}

We now express, with its sign, the map $\Psi_A$ from \eqref{eq:dual-chains-adjunction} in the explicit bar model.

\begin{proposition}\label{prop:signed-bar-adjunction}
For any $A_\infty$-algebra $A$ (not necessarily cyclic), the following map
\begin{equation}\label{eq:signed-bar-adjunction}
(\Psi_A f)_s(\cev{b}_1^s)(b_0)
=(-1)^{|b_0|\maltese_{1}^{s}(b)}
f(b_0[b_s|\cdots|b_1])
\end{equation}
is an isomorphism of complexes $\C_\bullet(A)^\vee\to \C^\bullet(A,A^\vee)$, where $(df)(c)=(-1)^{|f|+1}f(bc)$.
\end{proposition}

\begin{proof}
This is the tensor--Hom adjunction on the bar complexes of Proposition~\ref{prop:dual-chains-adjunction}; moving $b_0$ past the suspended bar inputs contributes $|b_0|\maltese_{1}^{s}(b)$.
Duality sends the direct sum over bar lengths to the product over cochain arities.

For an explicit check with \eqref{eq:hochschild-chain-differential}--\eqref{eq:hochschild-cochain-differential}, an insertion of an $A_\infty$-operation into the block $\cev{b}_{i+1}^{i+k}$ has exponent
\[
|f|+\maltese_{i+1}^{s}(b)+k+|b_0|(\maltese_{1}^{s}(b)+1)
\]
on both sides of the differential identity.
For a term in which the operation contains the distinguished input $b_0$, the left and right blocks of bar inputs are $\cev{b}_{s-m+1}^s$ and $\cev{b}_1^n$, and the block of remaining bar inputs is $\cev{b}_{n+1}^{s-m}$, where $m,n\ge0$ and $m+n\le s$.
Both sides evaluate $f(\mu^{m+n+1}(\cev{b}_1^n,b_0,\cev{b}_{s-m+1}^s)[b_{s-m}|\cdots|b_{n+1}])$ with exponent
\[
|f|+1+\bigl(|b_0|+\maltese_1^n(b)\bigr)\maltese_{n+1}^s(b)
+|b_0|+\maltese_{s-m+1}^s(b)+m+n.
\]
These two families exhaust the differential, including unary terms and operations with bar inputs on both sides of the distinguished input.
\end{proof}

For a strictly unital algebra, the subspace of $\C_\bullet(A)$ spanned by words with a strict unit among the suspended bar inputs is a subcomplex: terms avoiding a chosen unit preserve it, higher operations meeting it vanish, and the two adjacent terms involving $\mu^2$ cancel by the unit identities.
Write $\C_\bullet^{\mathrm n}(A)$ for the quotient by this subcomplex.
Formula~\eqref{eq:signed-bar-adjunction} therefore restricts to an isomorphism between $(\C_\bullet^{\mathrm n}(A))^\vee$ and normalized Hochschild cochains with coefficients in $A^\vee$.

We now return to the finite-dimensional cyclic algebra $A$ of dimension $d$, with the notation of Section~\ref{sec:cyclic-norm}.
We verify the bimodule identities for the map $\theta_\omega$ of~\eqref{eq:cyclic-form-adjoint}.

\begin{proposition}\label{prop:cyclic-bimodule-isomorphism}
The map $\theta_\omega\colon A_\Delta[d]\to A^\vee$ is a strict isomorphism of $A_\infty$-bimodules represented by a closed degree-zero morphism for \eqref{eq:diagonal-bimodule-operations}, \eqref{eq:shifted-bimodule-operations}, and \eqref{eq:dual-bimodule-operations}.
Its inverse $\theta_\omega^{-1}$ is strict and closed.
\end{proposition}

\begin{proof}
Let $x_m,\ldots,x_1,y_n,\ldots,y_1,z,a$ be homogeneous.
Applying the cyclicity identity with the operation in the first argument $n+1$ times contributes
\[
(\maltese_1^m(x)+\|z\|)(\maltese_1^n(y)+\|a\|)+\|a\|+\|z\|.
\]
Interchanging the resulting operation and $z$ by~\eqref{eq:cyclic-form-symmetry} adds
$1+\|z\|(\maltese_1^n(y)+\|a\|+\maltese_1^m(x)+1)$.
Together these signs give
\begin{equation}\label{eq:cyclic-bimodule-identity}
\omega\bigl(\mu^{m+n+1}(\cev{x}_1^m,z,\cev{y}_1^n),a\bigr)
=(-1)^{\maltese_1^m(x)(\maltese_1^n(y)+\|a\|+\|z\|)+|a|}
\omega\bigl(z,\mu^{m+n+1}(\cev{y}_1^n,a,\cev{x}_1^m)\bigr).
\end{equation}

Since $\theta_\omega$ is strict of degree zero, the bimodule morphism equations are
\[
\theta_\omega\bigl(\mu_{A_\Delta[d]}^{m\mid1\mid n}
(\cev{x}_1^m;s^d z;\cev{y}_1^n)\bigr)
=\mu_{A^\vee}^{m\mid1\mid n}
(\cev{x}_1^m;\theta_\omega(s^d z);\cev{y}_1^n)
\]
for $m,n\ge0$.
Evaluating its left- and right-hand sides at $a$ gives, respectively,
\[
\begin{aligned}
&(-1)^{d\maltese_1^m(x)+\maltese_1^n(y)+1+|a|}
\omega\bigl(\mu^{m+n+1}(\cev{x}_1^m,z,\cev{y}_1^n),a\bigr),\\
&(-1)^{\maltese_1^n(y)+1}
\omega\bigl(z,\mu^{m+n+1}(\cev{y}_1^n,a,\cev{x}_1^m)\bigr).
\end{aligned}
\]
On the left, evaluating $\theta_\omega$ at $a$ adds $|a|$ to the shifted diagonal exponent.
On the right, its argument has degree $|a|+\maltese_1^m(x)+\maltese_1^n(y)+1$, which adds to the exponent $|a|+\maltese_1^m(x)$ from the dual and diagonal bimodule operations with the two lists of algebra inputs interchanged.
Substituting~\eqref{eq:cyclic-bimodule-identity}, their exponents differ modulo two by
\[
\maltese_1^m(x)\bigl(d+\maltese_1^n(y)+|a|+|z|\bigr).
\]
Both evaluations vanish unless
\[
|a|+|z|+\maltese_1^m(x)+\maltese_1^n(y)+1=d.
\]
Under this degree condition the difference is congruent to
$\maltese_1^m(x)(\maltese_1^m(x)+1)$, which is even.
Evaluating against every homogeneous $a$ proves the component identity.
Nondegeneracy makes $\theta_\omega$ invertible, and composing the component identities with $\theta_\omega^{-1}$ proves that its strict inverse is closed.
\end{proof}

\subsection{A trace formula for the norm map}\label{sec:trace-representative}

Fix a Hochschild chain $\alpha=a_0[a_r|\cdots|a_1]$ with homogeneous entries and homogeneous inputs $b_s,\ldots,b_1$.
Write $\{e_\zeta\}$ for the homogeneous basis of $A$ chosen in Section~\ref{sec:cyclic-form-adjoint} and $\{e^\zeta\}$ for its dual basis in $A^\vee$.
Recall that $e^\zeta=\omega(f_\zeta,-)$ and that $\theta_\omega^{-1}(e^\zeta)=(-1)^{|e_\zeta|}s^d f_\zeta$ by~\eqref{eq:dual-basis-degrees}.
For each pair of block decompositions $(j,\ell,i,m)$ satisfying~\eqref{eq:contraction-cuts}, fixing the external inputs defines two homogeneous linear endomorphisms of the underlying graded vector space $A$:
\begin{equation}\label{eq:trace-endomorphisms}
\begin{aligned}
\mu_{\mathrm{in}}(x)
&=\mu^{r+m-\ell+2}(\cev{a}_1^{j-\ell},a_0,\cev{a}_{j+1}^r,x,\cev{b}_{i-m+1}^i),\\
\mu_{\mathrm{out},\zeta}(x)
&=\mu^{s-m+\ell+2}(\cev{a}_{j-\ell+1}^j,x,\cev{b}_1^{i-m},e_\zeta,\cev{b}_{i+1}^s).
\end{aligned}
\end{equation}
The consecutive index ranges determine all arguments, so we omit the pair of block decompositions from the notation.
The subscripts refer to the vertices in the contraction formula; their order is reversed in Sheridan's initial trace expression.
The pair of block decompositions contributes the sign exponent
\begin{equation}\label{eq:trace-sign}
\begin{aligned}
\kappa_\zeta={}&|e_\zeta|\maltese_{1}^{s}(b)
+\maltese_{1}^{j-\ell}(a)\bigl(\|a_0\|+\maltese_{j-\ell+1}^{r}(a)\bigr)\\
&+\maltese_{1}^{i-m}(b)\bigl(\|e_\zeta\|+\maltese_{i-m+1}^{s}(b)\bigr)
+\maltese_{i-m+1}^{i}(b)+r+s.
\end{aligned}
\end{equation}
The degree of the homogeneous linear map $\mu_{\mathrm{in}}$ is $|\mu_{\mathrm{in}}|=1+\maltese_{1}^{j-\ell}(a)+\|a_0\|+\maltese_{j+1}^{r}(a)+\maltese_{i-m+1}^{i}(b)$.
For an integer $u$, define $\Pi_u$ on a homogeneous element $x$ by $\Pi_u(x)=(-1)^{u|x|}x$. Thus $\Pi_u$ is the identity for even $u$ and the parity operator for odd $u$.

\begin{lemma}\label{lem:trace-contraction-equality}
For the Hochschild chain $\alpha$ and cochain inputs fixed above, the contraction map satisfies
\begin{equation}\label{eq:first-trace-norm}
\bigl(\gamma_\omega(\alpha)\bigr)_s(b_s,\ldots,b_1)
=\sum_{\mathrm{decompositions},\zeta}
(-1)^{\kappa_\zeta}\tr_A\!\left(\mu_{\mathrm{in}}\mu_{\mathrm{out},\zeta}
\Pi_{|e_\zeta|+\maltese_{1}^{s}(b)}\right)\theta_\omega^{-1}(e^\zeta).
\end{equation}
Here $\tr_A$ is the ordinary trace.
\end{lemma}

We prove Lemma~\ref{lem:trace-contraction-equality} in Section~\ref{sec:trace-contraction-comparison} by expanding the trace and applying cyclicity.
We first identify its right-hand side with the Calabi--Yau norm map using Sheridan's trace formula for the Mukai pairing.

In our notation, Sheridan's formula~\cite[Proposition~5.22, (35)]{She20} reads
\begin{equation}\label{eq:proper-pairing-trace}
P_A(\alpha,e_\zeta[b_s|\cdots|b_1])
=\sum_{\mathrm{decompositions}}(-1)^{\kappa_\zeta-|e_\zeta|\maltese_1^s(b)}\tr_A\!\left(
\mu_{\mathrm{in}}\mu_{\mathrm{out},\zeta}
\Pi_{|e_\zeta|+\maltese_1^s(b)}\right),
\end{equation}
with $\kappa_\zeta$ as in~\eqref{eq:trace-sign}.
We first derive this formula, then use adjunction and the cyclic pairing to compute the composite
\begin{equation}\label{eq:trace-norm-factorization}
(\theta_\omega^{-1})_*\Psi_AP_A^\sharp\colon
\C_\bullet(A)\longrightarrow \C^\bullet(A)[d].
\end{equation}

\begin{figure}[!htbp]
\centering
\begin{tikzpicture}[x=1cm,y=1cm,
  hc dot/.append style={inner sep=1pt},
  wr wire/.style={hc bar},
  wr coefficient/.style={hc A},
  wr cycle/.style={hc A},
  wr parity/.style={hc line,draw=hcblue,postaction={decorate},
    decoration={markings,mark=at position .58 with
      {\arrow{Latex[length=1.55mm,width=1.05mm]}}}},
  wr boundary/.style={hc line,postaction={decorate},
    decoration={markings,mark=at position .18 with
      {\arrow{Latex[length=1.4mm,width=.95mm]}}}},
  wr label/.style={font=\small,inner sep=0pt}]
  \coordinate (wr-word-axis) at (0,2.00);
  \node[anchor=base east,inner sep=0pt,font=\small] (wr-summand)
    at ($(wr-word-axis)+(-2.05,-.10)$)
    {$\displaystyle\sum_{\mathrm{decompositions}}
      (-1)^{\kappa_\zeta-|e_\zeta|\maltese_1^s(b)}$};
  \coordinate (wr-sum-start) at (wr-summand.west |- wr-word-axis);
  \coordinate (wr-free-b) at ($(wr-sum-start)+(-1.76,0)$);
  \coordinate (wr-free-a) at ($(wr-free-b)+(-1.70,0)$);
  \foreach \name/\radius/\word/\coefficient in
      {wr-free-a/.62/\alpha/a_0,wr-free-b/.58/\beta_\zeta/e_\zeta}{
    \draw[wr boundary] (\name) circle[radius=\radius cm];
    \node[wr label] at (\name) {$\word$};
    \node[hc mark] at ($(\name)+(270:\radius)$) {};
    \node[wr label,below=3pt,text=hcblue] at ($(\name)+(270:\radius)$) {$\coefficient$};
  }
  \draw[hc line,-{Latex[length=1.7mm,width=1.15mm]}]
    ($(wr-sum-start)+(-.96,0)$) -- ($(wr-sum-start)+(-.16,0)$)
    node[midway,above=2mm,wr label] {$P_A$};

  \coordinate (wr-in) at (0,.45);
  \coordinate (wr-out) at (.04,-.53);
  \coordinate (wr-alpha) at ($(wr-word-axis)+(-.06,0)$);
  \coordinate (wr-beta) at ($(wr-word-axis)+(4.05,0)$);
  \foreach \name/\ang in {am/117,a/93,ap/62,return/19,bmid/9,bmidb/-9,output/-88}
    \coordinate (wr-in-\name) at (wr-in);
  \foreach \name/\ang in {amid/159,amidb/142,inner/92,bm/22,e/5,bp/-10,output/-86}
    \coordinate (wr-out-\name) at (wr-out);
  \foreach \name/\ang in {am/240,a/270,ap/295,amid/155,amidb/200}
    \coordinate (wr-alpha-\name) at ($(wr-alpha)+(\ang:.72)$);
  \foreach \name/\ang in {bm/235,e/270,bp/295,bmid/175,bmidb/200}
    \coordinate (wr-beta-\name) at ($(wr-beta)+(\ang:.65)$);
  \draw[wr cycle] (wr-out-output)
    .. controls (.077,-1.028) and (.077,-1.816) .. (-.077,-2.046)
    .. controls (-.85,-1.30) and (-1.90,.35) .. (-1.78,1.60)
    .. controls (-1.70,2.48) and (-1.20,3.34) .. (-.55,3.45)
    .. controls (.10,3.75) and (.95,3.55) .. (1.09,3.20)
    .. controls (1.20,2.92) and (1.25,2.65) .. (1.31,2.15)
    .. controls (1.40,1.38) and (1.45,.95) .. (wr-in-return);
  \draw[wr parity] (wr-in-output) -- (wr-out-inner);
  \node[wr label,anchor=west] at (.13,.12) {$\Pi_u$};
  \draw[wr wire] (wr-alpha-am)
    .. controls (-.36,1.17) and (-.18,.80) .. (wr-in-am);
  \draw[wr coefficient] (wr-alpha-a)
    .. controls (-.06,1.02) and (-.02,.84) .. (wr-in-a);
  \draw[wr wire] (wr-alpha-ap)
    .. controls (.26,1.08) and (.20,.82) .. (wr-in-ap);
  \draw[wr wire] (wr-alpha-amid)
    .. controls (-1.30,2.15) and (-1.50,.58) .. (-1.10,0)
    .. controls (-.82,-.40) and (-.49,-.32) .. (wr-out-amid);
  \draw[wr wire] (wr-alpha-amidb)
    .. controls (-.92,1.62) and (-1.05,.55) .. (-.75,.08)
    .. controls (-.57,-.18) and (-.46,-.14) .. (wr-out-amidb);
  \node[wr label] at (-.55,.675) {$A_-$};
  \node[wr label] at (.59,1.13) {$A_+$};
  \node[wr label] at (-.82,2.70) {$A_0$};
  \draw[wr wire] (wr-beta-bmid)
    .. controls (2.90,1.93) and (1.12,.63) .. (wr-in-bmid);
  \draw[wr wire] (wr-beta-bmidb)
    .. controls (2.85,1.62) and (1.15,.27) .. (wr-in-bmidb);
  \draw[wr wire] (wr-beta-bm)
    .. controls (3.15,.88) and (1.25,-.05) .. (wr-out-bm);
  \draw[wr coefficient] (wr-beta-e)
    .. controls (3.90,.68) and (1.42,-.42) .. (wr-out-e);
  \draw[wr wire] (wr-beta-bp)
    .. controls (4.25,.63) and (2.45,-.72) .. (1.15,-.64)
    .. controls (.70,-.62) and (.42,-.60) .. (wr-out-bp);
  \node[wr label,anchor=south] at (2.35,1.70) {$B_0$};
  \node[wr label] at (1.80,.61) {$B_-$};
  \node[wr label,anchor=north] at (2.70,-.85) {$B_+$};
  \foreach \centre/\radius in {wr-alpha/.72,wr-beta/.65}{
    \draw[wr boundary] (\centre) circle[radius=\radius cm];
  }
  \foreach \centre/\angles/\inner/\outer in
      {wr-alpha/{155,200,240,295}/.675/.765,wr-beta/{175,200,235,295}/.605/.695}{
    \foreach \ang in \angles
      \draw[hc line] ($(\centre)+(\ang:\inner)$) -- ($(\centre)+(\ang:\outer)$);
  }
  \node at (wr-alpha) {$\alpha$};
  \node at (wr-beta) {$\beta_\zeta$};
  \node[wr label,text=hcblue] at ($(wr-alpha)+(0,-.42)$) {$a_0$};
  \node[wr label,text=hcblue] at ($(wr-beta)+(0,-.34)$) {$e_\zeta$};
  \node[hc mark] at (wr-alpha-a) {};
  \node[hc mark] at (wr-beta-e) {};

  \node[hc dot] at (wr-in) {};
  \node[hc dot] at (wr-out) {};
  \node[wr label,anchor=north east] at (-.13,.37) {$\mu_{\mathrm{in}}$};
  \node[wr label,anchor=west] at (.15,-.95) {$\mu_{\mathrm{out},\zeta}$};
  \node[wr label] at (3.05,-1.45)
    {$P_A(\alpha,\beta_\zeta)\in\Bbbk$};
\end{tikzpicture}
\par\smallskip
{\small
\[
\alpha=a_0[a_r|\cdots|a_1],\qquad
\beta_\zeta=e_\zeta[b_s|\cdots|b_1],\qquad
u=|e_\zeta|+\maltese_1^s(b).
\]
}
{\footnotesize Black strands denote bar blocks and blue strands carry elements of $A$.
Paired strands represent one block, and empty blocks have no strands.\par}
\caption{Each pair of block decompositions in~\eqref{eq:proper-pairing-trace} contributes the ordinary trace of $\mu_{\mathrm{in}}\mu_{\mathrm{out},\zeta}\Pi_u$, with the sign prescribed there. The two operations are defined in~\eqref{eq:trace-endomorphisms}.
Read each word counterclockwise from its marked coefficient, with the block labels of Figure~\ref{fig:norm-ribbon}.}
\label{fig:trace-ribbon}
\end{figure}
\begin{proposition}\label{prop:trace-norm-representative}
For every Hochschild chain $\alpha=a_0[a_r|\cdots|a_1]$ with homogeneous entries and every list of homogeneous inputs $b_s,\ldots,b_1$, the arity-$s$ value of~\eqref{eq:trace-norm-factorization} is the right-hand side of~\eqref{eq:first-trace-norm}.
\end{proposition}

\begin{proof}
For each pair of block decompositions $(j,\ell,i,m)$ in~\eqref{eq:contraction-cuts}, rotate the $a$- and $b$-words to the right by $j-\ell$ and $i-m$ places, respectively, and take first blocks of lengths $r-\ell+1$ and $s-m+1$.
Conversely, each split with the distinguished entries in their respective first blocks determines a unique pair of block decompositions, since the lengths of the second blocks give $\ell$ and $m$ and adding the respective rotation counts gives $j$ and $i$.
The resulting ordered pairs of blocks are
\[
\begin{aligned}
&\bigl((\cev{a}_1^{j-\ell},a_0,\cev{a}_{j+1}^r),\cev{a}_{j-\ell+1}^j\bigr),\\
&\bigl((\cev{b}_1^{i-m},e_\zeta,\cev{b}_{i+1}^s),\cev{b}_{i-m+1}^i\bigr).
\end{aligned}
\]
For a homogeneous element $x\in A$, Sheridan's inner operation takes the second $a$-block, $x$, and the first $b$-block, in that order.
His outer operation takes the first $a$-block, the inner output, and the second $b$-block.
Thus the composition before multiplying by the prescribed sign is $\mu_{\mathrm{in}}(\mu_{\mathrm{out},\zeta}(x))$.

Before adding the rotation signs, Sheridan's exponent is
\[
1+\maltese_1^{j-\ell}(a)+\|a_0\|+\maltese_{j+1}^r(a)
+|x|\bigl(|e_\zeta|+\maltese_1^s(b)\bigr).
\]
His pairing already includes the reflection of the second Hochschild chain into the opposite category and the overall sign. See Definition~5.19, Remarks~3.8 and~3.13, and Proposition~5.21 of~\cite{She20}.
The conversion from the operations in Sheridan's sign convention to our Seidel operations adds the unsuspended degrees of the inputs at each vertex, as in Section~\ref{sec:bar-differentials}.
Together the two vertices contribute
\[
\begin{aligned}
&\sum_{h=0}^r|a_h|+\sum_{h=1}^s|b_h|+|e_\zeta|+|x|
+|\mu_{\mathrm{out},\zeta}(x)|\\
&\quad\equiv
\maltese_1^{j-\ell}(a)+\|a_0\|+\maltese_{j+1}^r(a)
+\maltese_{i-m+1}^i(b)+r+s+1\pmod2.
\end{aligned}
\]
The operation defining $\mu_{\mathrm{out},\zeta}$ has arity $s-m+\ell+2$, so its output degree is the sum of its input degrees minus $s-m+\ell$.
Adding Sheridan's exponent leaves
$r+s+\maltese_{i-m+1}^i(b)+|x|(|e_\zeta|+\maltese_1^s(b))$.

Moving the last $j-\ell$ entries of the first word and the last $i-m$ entries of the second word to the front contributes the respective Koszul exponents
\[
\begin{aligned}
&\maltese_1^{j-\ell}(a)
\bigl(\|a_0\|+\maltese_{j-\ell+1}^r(a)\bigr),\\
&\maltese_1^{i-m}(b)
\bigl(\|e_\zeta\|+\maltese_{i-m+1}^s(b)\bigr).
\end{aligned}
\]
The exponent independent of $x$ is therefore $\kappa_\zeta-|e_\zeta|\maltese_1^s(b)$.
The remaining factor comes from $\Pi_{|e_\zeta|+\maltese_1^s(b)}$ acting on $x$.
Taking the ordinary matrix trace gives~\eqref{eq:proper-pairing-trace}.
The calculation involves only finite sums and works over any field.

Expand the coefficient functional in the dual basis $(e^\zeta)$ and apply~\eqref{eq:signed-bar-adjunction} to obtain
\[
\begin{aligned}
\bigl[\Psi_AP_A^\sharp(\alpha)\bigr]_s(b_s,\ldots,b_1)
=\sum_\zeta(-1)^{|e_\zeta|\maltese_1^s(b)}
P_A(\alpha,e_\zeta[b_s|\cdots|b_1])\,e^\zeta.
\end{aligned}
\]
Substituting~\eqref{eq:proper-pairing-trace} gives the total exponent $\kappa_\zeta$.
Since $\theta_\omega^{-1}$ is strict and closed, postcomposition sends each coefficient $e^\zeta$ to $\theta_\omega^{-1}(e^\zeta)$.
This is the required trace expression.
\end{proof}
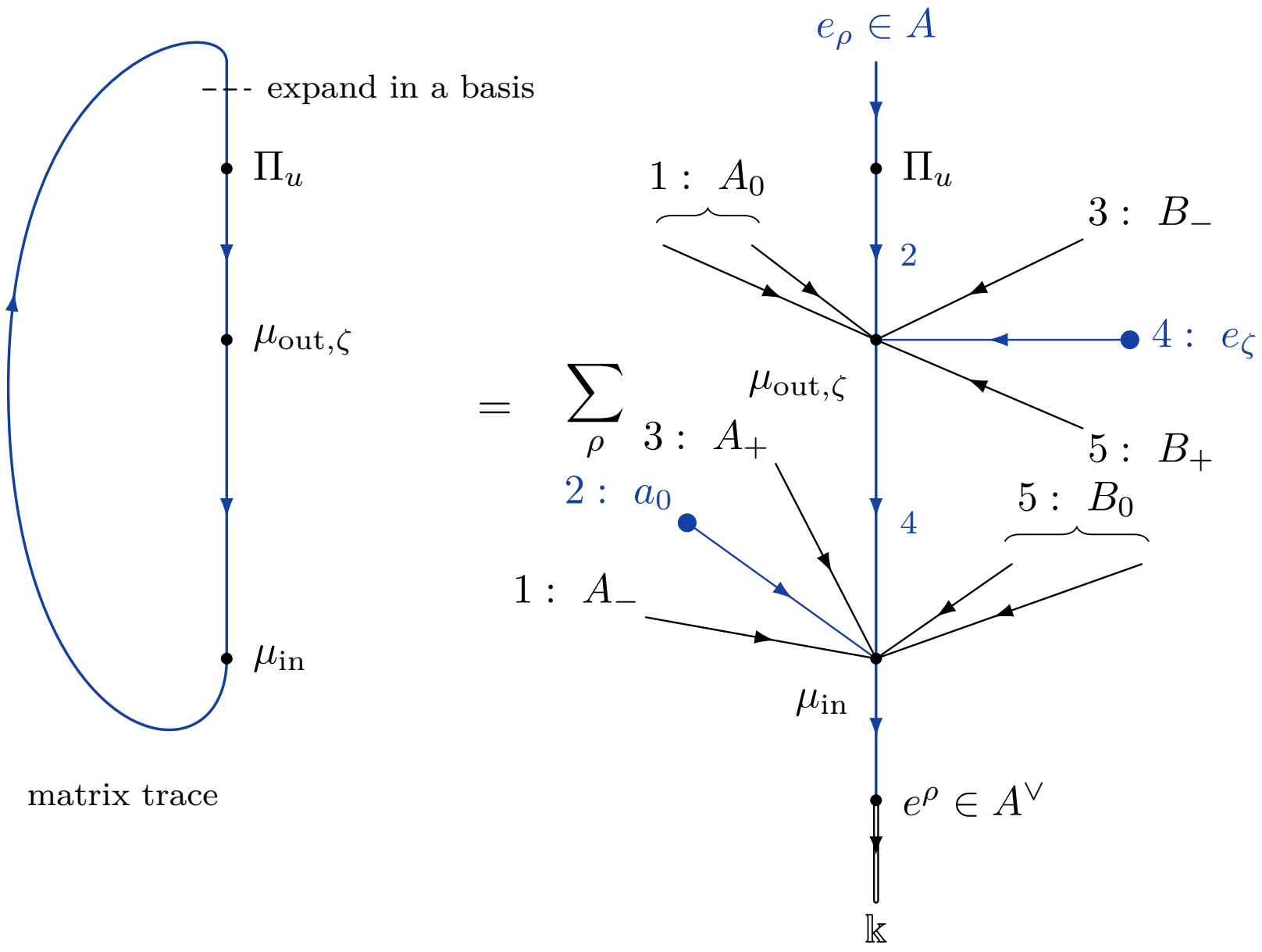
\begin{figure}[!htbp]
\centering
\begin{tikzpicture}[x=1cm,y=1cm,
  hc dot/.append style={inner sep=1pt},
  wt flow/.style={hc A,line width=.65pt},
  wt fixed A/.style={hc A},
  wt bar/.style={hc bar},
  wt brace/.style={draw=black,line width=.35pt,decorate,
    decoration={brace,amplitude=3.5pt}},
  wt text/.style={font=\small,inner sep=1pt},
  wt group/.style={font=\small,inner sep=1pt},
  wt slot/.style={font=\scriptsize,inner sep=1pt}]
  \coordinate (wt-parity) at (-3.00,2.30);
  \coordinate (wt-out) at (-3.00,.85);
  \coordinate (wt-in) at (-3.00,-1.85);
  \draw[wt flow] (wt-parity) -- (wt-out);
  \draw[wt flow] (wt-out) -- (wt-in);
  \draw[wt flow] (wt-in)
    .. controls (-3.00,-3.00) and (-4.85,-2.65) .. (-4.85,.45)
    .. controls (-4.85,3.35) and (-3.00,3.65) .. (-3.00,3.20)
    -- (wt-parity);
  \draw[hc line,densely dashed] (-3.20,2.97) -- (-2.80,2.97);
  \node[wt slot,anchor=west] at (-2.70,2.97) {expand in a basis};
  \node[wt text,anchor=west] at (-2.82,2.30) {$\Pi_u$};
  \node[wt text,anchor=west] at (-2.82,.85) {$\mu_{\mathrm{out},\zeta}$};
  \node[wt text,anchor=west] at (-2.82,-1.85) {$\mu_{\mathrm{in}}$};
  \node[wt slot] at (-3.88,-3.00) {matrix trace};

  \node at (-.73,.25) {$=$};
  \node at (.12,.25) {$\displaystyle\sum_\rho$};
  \coordinate (wt-open-parity) at (2.50,2.30);
  \coordinate (wt-open-out) at (2.50,.85);
  \coordinate (wt-open-in) at (2.50,-1.85);
  \coordinate (wt-eval) at (2.50,-3.05);
  \draw[wt flow] (2.50,3.20) -- (wt-open-parity);
  \node[wt text,text=hcblue,above=2pt] at (2.50,3.20) {$e_\rho\in A$};
  \draw[wt flow] (wt-open-parity) -- (wt-open-out);
  \draw[wt flow] (wt-open-out) -- (wt-open-in);
  \draw[wt flow] (wt-open-in) -- (wt-eval);
  \draw[hc bar,double,double distance=.55pt] (wt-eval) -- (2.50,-3.90);
  \node[wt text,below=2pt] at (2.50,-3.90) {$\Bbbk$};
  \node[wt text,anchor=west] at (2.68,2.30) {$\Pi_u$};
  \node[wt text,anchor=north east] at (2.32,.63) {$\mu_{\mathrm{out},\zeta}$};
  \node[wt text,anchor=north east] at (2.32,-2.07) {$\mu_{\mathrm{in}}$};
  \node[wt text,anchor=west] at (2.68,-3.05) {$e^\rho\in A^\vee$};
  \draw[wt bar] (.70,1.65) -- (wt-open-out);
  \draw[wt bar] (1.45,1.65) -- (wt-open-out);
  \draw[wt brace] (.64,1.84) -- (1.51,1.84);
  \node[wt group] at (1.075,2.22) {$1:\ A_0$};
  \node[wt slot,anchor=west,text=hcblue] at (2.66,1.57) {$2$};
  \draw[wt bar] (4.25,1.70) -- (wt-open-out);
  \node[wt group,above right] at (4.25,1.70) {$3:\ B_-$};
  \draw[wt fixed A] (4.65,.85) -- (wt-open-out);
  \node[hc mark] at (4.65,.85) {};
  \node[wt group,anchor=west,text=hcblue] at (4.79,.85) {$4:\ e_\zeta$};
  \draw[wt bar] (4.25,.10) -- (wt-open-out);
  \node[wt group,below right] at (4.25,.10) {$5:\ B_+$};
  \draw[wt bar] (.55,-1.50) -- (wt-open-in);
  \node[wt group,above left] at (.55,-1.50) {$1:\ A_-$};
  \draw[wt fixed A] (.90,-.70) -- (wt-open-in);
  \node[hc mark] at (.90,-.70) {};
  \node[wt group,above left=2pt,text=hcblue] at (.90,-.70) {$2:\ a_0$};
  \draw[wt bar] (1.65,-.20) -- (wt-open-in);
  \node[wt group,above left] at (1.65,-.20) {$3:\ A_+$};
  \node[wt slot,anchor=west,text=hcblue] at (2.66,-.70) {$4$};
  \draw[wt bar] (3.65,-1.05) -- (wt-open-in);
  \draw[wt bar] (4.75,-1.05) -- (wt-open-in);
  \draw[wt brace] (3.59,-.86) -- (4.81,-.86);
  \node[wt group] at (4.20,-.50) {$5:\ B_0$};

  \foreach \vertex in {wt-parity,wt-out,wt-in,wt-open-parity,wt-open-out,wt-open-in,wt-eval}
    \node[hc dot] at (\vertex) {};
\end{tikzpicture}
\par\smallskip
\begin{align*}
\tr_A(\mu_{\mathrm{in}}\mu_{\mathrm{out},\zeta}\Pi_u)
 &=\sum_\rho e^\rho\!\left(
   \mu_{\mathrm{in}}\mu_{\mathrm{out},\zeta}\Pi_u(e_\rho)\right)\\
 &=\sum_\rho(-1)^{u|e_\rho|}\,
   e^\rho\!\left(\mu_{\mathrm{in}}\mu_{\mathrm{out},\zeta}(e_\rho)\right).
\end{align*}
{\small
\[
u=|e_\zeta|+\maltese_1^s(b),\qquad e^\rho(e_\sigma)=\delta_{\rho\sigma}.
\]
}
{\footnotesize Blue strands carry elements of $A$, blue marks distinguish fixed coefficients, and double lines carry scalars.
Black groups of strands represent blocks of bar inputs, with no strands for empty blocks.\par}
\caption{The trace in~\eqref{eq:first-trace-norm} is the sum of the diagonal matrix coefficients in the basis $\{e_\rho\}$.
Numbered groups follow the clockwise input order of~\eqref{eq:trace-endomorphisms}, with the block labels of Figure~\ref{fig:norm-ribbon}.}
\label{fig:weighted-trace}
\end{figure}

\subsection{Recovering the contraction formula}\label{sec:trace-contraction-comparison}

For homogeneous linear endomorphisms $f,g$ of $A$, cyclicity of the ordinary trace and $\Pi_u f=(-1)^{u|f|}f\Pi_u$ give
\begin{equation}\label{eq:weighted-trace-cyclicity}
\tr_A(fg\Pi_u)
=\tr_A(g\Pi_u f)
=(-1)^{u|f|}\tr_A(gf\Pi_u).
\end{equation}
Taking $f=\mu_{\mathrm{in}}$, $g=\mu_{\mathrm{out},\zeta}$, and $u=|e_\zeta|+\maltese_1^s(b)$ places $\mu_{\mathrm{out},\zeta}$ on the outside of the composition in~\eqref{eq:first-trace-norm}, with the factor $(-1)^{(|e_\zeta|+\maltese_1^s(b))|\mu_{\mathrm{in}}|}$.
For fixed $\zeta$, use $\rho$ as an independent index for the same homogeneous basis, with dual functionals $e^\rho$. Expanding the trace with the sign operator $\Pi_u$ inserted gives
\[
\tr_A\!\left(\mu_{\mathrm{out},\zeta}\mu_{\mathrm{in}}
  \Pi_{|e_\zeta|+\maltese_1^s(b)}\right)
=\sum_\rho(-1)^{(|e_\zeta|+\maltese_1^s(b))|e_\rho|}
  e^\rho\bigl(\mu_{\mathrm{out},\zeta}\mu_{\mathrm{in}}(e_\rho)\bigr).
\]
The following iterated cyclicity identity lets us apply cyclicity to the matrix coefficients.

\begin{lemma}\label{lem:cyclic-rotation}
For homogeneous $x_n,\ldots,x_1,y$ and $1\le k\le n$, one has
\[
\omega\bigl(\mu^n(\cev{x}_1^n),y\bigr)
=(-1)^{(\|y\|+\maltese_1^{k-1}(x))\maltese_k^n(x)+\|y\|+\|x_k\|}
\omega\bigl(\mu^n(\cev{x}_1^{k-1},y,\cev{x}_{k+1}^n),x_k\bigr).
\]
\end{lemma}
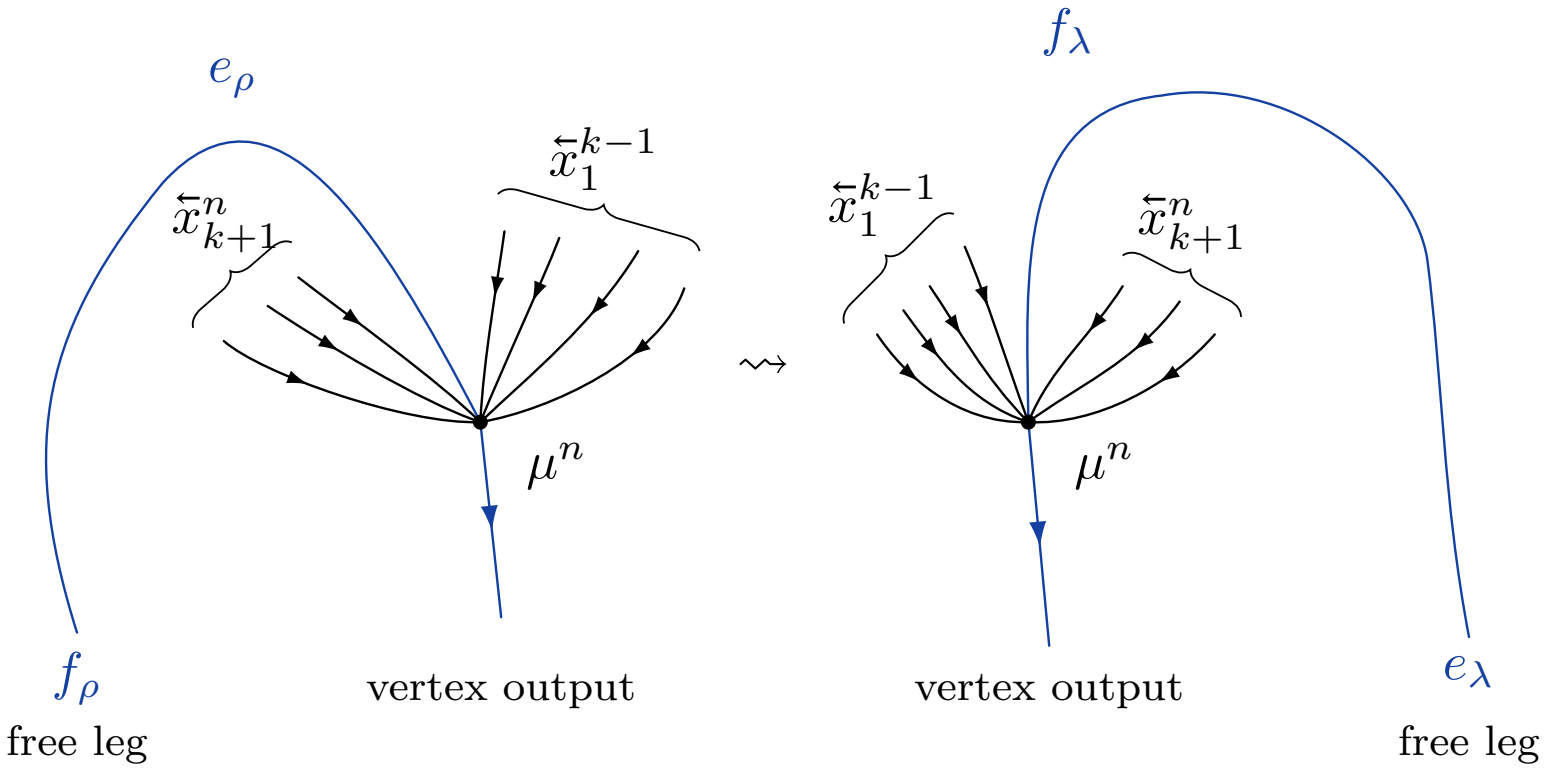
\begin{figure}[!htbp]
\centering
\begin{tikzpicture}[font=\small,hc label/.append style={font=\small},
  hc dot/.append style={inner sep=1pt},x=1.45cm,y=1.45cm,
  wr fan/.style={hc line,postaction={decorate},decoration={markings,
    mark=at position .35 with {\arrow{Latex[length=1.4mm,width=.90mm]}}}},
  wr brace/.style={draw=black,line width=.35pt,decorate,
    decoration={brace,amplitude=3.5pt}}]
  \begin{scope}[shift={(-1.25,0)}]
    \coordinate (wr-left-v) at (0,0);
    \draw[wr fan] (-1.17,.37)
      .. controls (-1.00,.22) and (-.34,-.012) .. (wr-left-v);
    \draw[wr fan] (-.97,.53)
      .. controls (-.73,.37) and (-.28,.095) .. (wr-left-v);
    \draw[wr fan] (-.83,.66)
      .. controls (-.61,.49) and (-.19,.19) .. (wr-left-v);
    \draw[wr fan] (.11,.87)
      .. controls (.08,.65) and (.015,.30) .. (wr-left-v);
    \draw[wr fan] (.36,.84)
      .. controls (.27,.61) and (.11,.27) .. (wr-left-v);
    \draw[wr fan] (.72,.78)
      .. controls (.52,.45) and (.22,.21) .. (wr-left-v);
    \draw[wr fan] (.93,.61)
      .. controls (.82,.29) and (.32,.055) .. (wr-left-v);
    \draw[hc A tree]
      (-1.84,-.96)
      .. controls (-2.12,-.07) and (-1.98,.44) .. (-1.45,1.09)
      .. controls (-.95,1.64) and (-.47,.91) .. (wr-left-v);
    \draw[hc A] (wr-left-v) -- (.095,-.89);
    \draw[wr brace] (-1.31,.43) -- (-.86,.82)
      node[midway,hc label,above=5pt,xshift=-3pt] {$\cev{x}_{k+1}^n$};
    \draw[wr brace] (.08,1.04) -- (1.00,.78)
      node[midway,hc label,above=5pt,xshift=1pt] {$\cev{x}_1^{k-1}$};
    \node[hc dot] at (wr-left-v) {};
    \node[hc label,anchor=west] at (.18,-.20) {$\mu^n$};
    \node[hc label,text=hcblue] at (-1.13,1.57) {$e_\rho$};
    \node[hc label,below,text=hcblue] at (-1.84,-1.02) {$f_\rho$};
    \node[hc small,below] at (.095,-1.12) {vertex output};
    \node[hc small] at (-1.84,-1.47) {free leg};
  \end{scope}
  \node at (.04,.25) {$\rightsquigarrow$};
  \begin{scope}[shift={(1.25,0)}]
    \coordinate (wr-right-v) at (0,0);
    \draw[wr fan] (-.69,.40)
      .. controls (-.57,.22) and (-.33,-.01) .. (wr-right-v);
    \draw[wr fan] (-.57,.51)
      .. controls (-.43,.32) and (-.28,.09) .. (wr-right-v);
    \draw[wr fan] (-.45,.62)
      .. controls (-.32,.43) and (-.20,.20) .. (wr-right-v);
    \draw[wr fan] (-.29,.80)
      .. controls (-.18,.54) and (-.11,.30) .. (wr-right-v);
    \draw[wr fan] (.43,.62)
      .. controls (.30,.41) and (.10,.25) .. (wr-right-v);
    \draw[wr fan] (.69,.55)
      .. controls (.49,.27) and (.21,.16) .. (wr-right-v);
    \draw[wr fan] (.85,.40)
      .. controls (.65,.17) and (.31,-.015) .. (wr-right-v);
    \draw[hc A tree]
      (wr-right-v)
      .. controls (-.01,.68) and (-.06,1.42) .. (.61,1.49)
      .. controls (1.17,1.59) and (1.76,1.15) .. (1.82,.74)
      .. controls (1.89,.20) and (1.89,-.35) .. (2.01,-.98);
    \draw[hc A] (wr-right-v) -- (.095,-1.02);
    \draw[wr brace] (-.84,.45) -- (-.34,.95)
      node[midway,hc label,above=5pt,xshift=-3pt] {$\cev{x}_1^{k-1}$};
    \draw[wr brace] (.43,.76) -- (.97,.48)
      node[midway,hc label,above=5pt,xshift=2pt] {$\cev{x}_{k+1}^n$};
    \node[hc dot] at (wr-right-v) {};
    \node[hc label,anchor=west] at (.18,-.20) {$\mu^n$};
    \node[hc label,text=hcblue] at (.18,1.78) {$f_\lambda$};
    \node[hc small,below] at (.095,-1.12) {vertex output};
    \node[hc label,below,text=hcblue] at (2.01,-1.04) {$e_\lambda$};
    \node[hc small] at (2.01,-1.47) {free leg};
  \end{scope}
\end{tikzpicture}
\[
\sum_\rho f_\rho\otimes e_\rho
=\sum_\lambda(-1)^{1+\|e_\lambda\|\|f_\lambda\|}e_\lambda\otimes f_\lambda.
\]
{\footnotesize Black fans denote blocks of suspended inputs and blue curves carry the factors of the inverse tensor and the output of the operation.
Empty blocks have no rays.\par}
\caption{Cyclicity and~\eqref{eq:inverse-tensor-symmetry} exchange the two factors of the inverse tensor after summation.
The factor entering $\mu^n$ changes from $e_\rho$ to $f_\lambda$.}
\label{fig:casimir-rotation-ribbon}
\end{figure}

\begin{proof}
Use \eqref{eq:cyclic-form-symmetry} to put $y$ in the first argument.
In the resulting cyclic list $(y,\cev{x}_1^n)$, use \eqref{eq:cyclicity}
to move $(y,\cev{x}_{k+1}^n)$ past $\cev{x}_1^k$. This brings $x_k$ into
the first argument. Apply \eqref{eq:cyclic-form-symmetry} once more to put
the operation in the first argument. The three sign exponents add up to
\[
\begin{aligned}
&1+\|y\|\bigl(\maltese_1^n(x)+1\bigr)
+\bigl(\|y\|+\maltese_{k+1}^n(x)\bigr)\maltese_1^k(x)\\
&\quad+1+\|x_k\|
 \bigl(\maltese_1^{k-1}(x)+\|y\|+\maltese_{k+1}^n(x)+1\bigr)\\
&\equiv
 \bigl(\|y\|+\maltese_1^{k-1}(x)\bigr)\maltese_k^n(x)
 +\|y\|+\|x_k\|\pmod 2.
\end{aligned}\qedhere
\]
\end{proof}
\begin{figure}[!htbp]
\centering
\begin{tikzpicture}[font=\small,hc label/.append style={font=\small},
  hc dot/.append style={inner sep=1pt},x=1cm,y=1cm,
  wr brace/.style={draw=black,line width=.35pt,decorate,
    decoration={brace,amplitude=3.5pt}}]
  \begin{scope}[xshift=-26mm]
    \coordinate (wr-left-mu) at (0,.45);
    \coordinate (wr-left-pair) at (.25,-1.30);
    \foreach \xx in {-1.85,-1.40,-.95}
      \draw[hc A] (\xx,2.00) -- (wr-left-mu);
    \draw[wr brace] (-1.91,2.16) -- (-.89,2.16);
    \node[hc label] at (-1.40,2.60) {$\cev{x}_{k+1}^n$};
    \draw[hc A] (0,2.00) node[hc label,above,text=hcblue] {$x_k$} -- (wr-left-mu);
    \foreach \xx in {.75,1.20,1.65,2.10}
      \draw[hc A] (\xx,2.00) -- (wr-left-mu);
    \draw[wr brace] (.69,2.16) -- (2.16,2.16);
    \node[hc label] at (1.425,2.60) {$\cev{x}_1^{k-1}$};
    \draw[hc A] (wr-left-mu)
      -- node[hc small,left=2pt,pos=.70] {$1$} (wr-left-pair);
    \draw[hc A] (2.15,.25)
      -- node[hc small,below right=3pt,pos=.67] {$2$} (wr-left-pair);
    \node[hc mark] at (2.15,.25) {};
    \node[hc label,above=2pt,text=hcblue] at (2.15,.25) {$y$};
    \draw[hc bar,double,double distance=.55pt] (wr-left-pair) -- (.25,-2.05)
      node[hc label,below] {$\Bbbk$};
    \node[hc dot] at (wr-left-mu) {};
    \node[hc dot] at (wr-left-pair) {};
    \node[hc label,anchor=west] at (.17,.35) {$\mu^n$};
    \node[hc label,anchor=west] at (.43,-1.40) {$\omega$};
  \end{scope}
  \node at (0,-.55) {$=\;(-1)^\epsilon$};
  \begin{scope}[xshift=26mm]
    \coordinate (wr-right-mu) at (0,.45);
    \coordinate (wr-right-pair) at (.25,-1.30);
    \foreach \xx in {-2.10,-1.65,-1.20,-.75}
      \draw[hc A] (\xx,2.00) -- (wr-right-mu);
    \draw[wr brace] (-2.16,2.16) -- (-.69,2.16);
    \node[hc label] at (-1.425,2.60) {$\cev{x}_1^{k-1}$};
    \draw[hc A] (0,2.00) -- (wr-right-mu);
    \node[hc mark] at (0,2.00) {};
    \node[hc label,above=2pt,text=hcblue] at (0,2.00) {$y$};
    \foreach \xx in {.95,1.40,1.85}
      \draw[hc A] (\xx,2.00) -- (wr-right-mu);
    \draw[wr brace] (.89,2.16) -- (1.91,2.16);
    \node[hc label] at (1.40,2.60) {$\cev{x}_{k+1}^n$};
    \draw[hc A] (wr-right-mu)
      -- node[hc small,left=2pt,pos=.70] {$1$} (wr-right-pair);
    \draw[hc A] (2.15,.25) node[hc label,above,text=hcblue] {$x_k$}
      -- node[hc small,below right=3pt,pos=.67] {$2$} (wr-right-pair);
    \draw[hc bar,double,double distance=.55pt] (wr-right-pair) -- (.25,-2.05)
      node[hc label,below] {$\Bbbk$};
    \node[hc dot] at (wr-right-mu) {};
    \node[hc dot] at (wr-right-pair) {};
    \node[hc label,anchor=west] at (.17,.35) {$\mu^n$};
    \node[hc label,anchor=west] at (.43,-1.40) {$\omega$};
  \end{scope}
\end{tikzpicture}
\[
  \epsilon\equiv
  \bigl(\|y\|+\maltese_1^{k-1}(x)\bigr)\maltese_k^n(x)
  +\|y\|+\|x_k\|\pmod 2 .
\]
{\footnotesize Labels $1,2$ order the arguments of $\omega$.
Blue strands carry elements of $A$, double black strands carry scalars, and empty blocks have no rays.\par}
\caption{The cyclic rotation in Lemma~\ref{lem:cyclic-rotation} moves $y$ into $\mu^n$ and $x_k$ into the second argument of $\omega$.}
\label{fig:cyclic-rotation}
\end{figure}

\begin{proof}[Proof of Lemma~\ref{lem:trace-contraction-equality}]
Fix a pair of block decompositions $(j,\ell,i,m)$ and compare the trace expansion above with the corresponding summand of the contraction formula~\eqref{eq:cyclic-norm}.
The endomorphism appearing under the trace has degree
\begin{equation}\label{eq:trace-endomorphism-degree}
|\mu_{\mathrm{out},\zeta}\mu_{\mathrm{in}}|
=|\alpha|+\maltese_1^s(b)+|e_\zeta|.
\end{equation}
A diagonal matrix coefficient vanishes unless this degree is zero.
Thus we restrict to $|e_\zeta|=-|\alpha|-\maltese_1^s(b)$ before using the parity identity
$\|e_\zeta\|\equiv\maltese_0^r(a)+\maltese_1^s(b)\pmod2$.

For each matrix coefficient indexed by $\rho$, the exponent in the expanded trace sum, before writing $\theta_\omega^{-1}(e^\zeta)=(-1)^{|e_\zeta|}s^d f_\zeta$, is
\begin{equation}\label{eq:trace-expansion-sign}
\kappa_\zeta+
\bigl(|e_\zeta|+\maltese_1^s(b)\bigr)
\bigl(|\mu_{\mathrm{in}}|+|e_\rho|\bigr).
\end{equation}
By~\eqref{eq:unsigned-contraction},
\begin{equation}\label{eq:rotated-contraction}
\begin{aligned}
W_{j,\ell,i,m}(f_\rho,e_\rho)
=\mu^{s-m+\ell+2}\bigl(
\cev{b}_{i+1}^s,f_\rho,\cev{a}_{j-\ell+1}^j,
\mu_{\mathrm{in}}(e_\rho),\cev{b}_1^{i-m}\bigr).
\end{aligned}
\end{equation}

Since the endomorphism appearing under the trace has degree zero, symmetry interchanges $f_\rho$ and $\mu_{\mathrm{out},\zeta}\mu_{\mathrm{in}}(e_\rho)$ with exponent $1+(d+\|e_\rho\|)\|e_\rho\|$.
Apply Lemma~\ref{lem:cyclic-rotation} to $\mu_{\mathrm{out},\zeta}$ at the input $e_\zeta$.
The reduced-degree sum of the inputs to its right, plus $\|f_\rho\|$, is congruent to $d+\|e_\rho\|+\maltese_{i+1}^s(b)$.
The sum of the reduced degrees from the left up to and including $e_\zeta$ satisfies
\[
\maltese_{j-\ell+1}^j(a)+\|e_\rho\|+|\mu_{\mathrm{in}}|
+\maltese_1^{i-m}(b)+\|e_\zeta\|
\equiv1+\|e_\rho\|+\maltese_{i+1}^s(b)\pmod2,
\]
because $|\mu_{\mathrm{out},\zeta}|+|\mu_{\mathrm{in}}|=0$.
The rotation also contributes $\|f_\rho\|+\|e_\zeta\|\equiv d+\|e_\rho\|+\|e_\zeta\|\pmod2$.
Together, symmetry and rotation give
\begin{equation}\label{eq:cyclic-rotation-sign-reduction}
\begin{aligned}
&1+(d+\|e_\rho\|)\|e_\rho\|
+(d+\|e_\rho\|+\maltese_{i+1}^s(b))(1+\|e_\rho\|+\maltese_{i+1}^s(b))\\
&\qquad+d+\|e_\rho\|+\|e_\zeta\|
\equiv1+d\maltese_{i+1}^s(b)+\|e_\zeta\|\pmod2.
\end{aligned}
\end{equation}
The rotated operation is~\eqref{eq:rotated-contraction}, so
\begin{equation}\label{eq:trace-coefficient-rotation}
\begin{aligned}
e^\rho\bigl(\mu_{\mathrm{out},\zeta}\mu_{\mathrm{in}}(e_\rho)\bigr)
&=\omega\bigl(f_\rho,\mu_{\mathrm{out},\zeta}\mu_{\mathrm{in}}(e_\rho)\bigr)\\
&=(-1)^{1+d\maltese_{i+1}^s(b)+\|e_\zeta\|}
\omega\bigl(W_{j,\ell,i,m}(f_\rho,e_\rho),e_\zeta\bigr).
\end{aligned}
\end{equation}

The sign from $\theta_\omega^{-1}(e^\zeta)$, namely $(-1)^{|e_\zeta|}$, cancels $(-1)^{1+\|e_\zeta\|}$ in~\eqref{eq:trace-coefficient-rotation}, leaving $(-1)^{d\maltese_{i+1}^s(b)}$ in addition to the sign in~\eqref{eq:trace-expansion-sign}.
For fixed $\rho$, the remaining sign is the same for every $e_\zeta$ of the allowed degree.
Expanding the output in the basis $(f_\zeta)$ as in Lemma~\ref{lem:inverse-tensor-symmetry} gives
\[
\sum_\zeta\omega\bigl(W_{j,\ell,i,m}(f_\rho,e_\rho),e_\zeta\bigr)s^d f_\zeta
=s^d W_{j,\ell,i,m}(f_\rho,e_\rho).
\]
Indeed, $W_{j,\ell,i,m}(f_\rho,e_\rho)$ has degree $d+|\alpha|+\maltese_1^s(b)$, so these pairings vanish outside the allowed degree of $e_\zeta$.

Apply~\eqref{eq:inverse-tensor-symmetry} on each homogeneous bidegree component of $A\otimes A$.
This changes $(f_\rho,e_\rho)$ to $(e_\lambda,f_\lambda)$ after summation, with exponent $1+\|e_\lambda\|(d+\|e_\lambda\|)$.
The second tensor factor $f_\lambda$ has reduced degree $d-\|e_\lambda\|-2$, so $|e_\rho|$ in~\eqref{eq:trace-expansion-sign} is replaced modulo two by $d+\|e_\lambda\|+1$.
The sign exponent for interchanging the factors of the inverse tensor together with $d\maltese_{i+1}^s(b)$ is congruent to
\[
d\bigl(\|e_\lambda\|+\maltese_{i+1}^s(b)\bigr)+\|e_\lambda\|+1.
\]

For the degree-zero endomorphisms contributing to the trace, $|e_\zeta|+\maltese_1^s(b)\equiv\maltese_0^r(a)+1$.
In~\eqref{eq:trace-sign}, the terms involving $e_\zeta$ satisfy
\[
\begin{aligned}
|e_\zeta|\maltese_1^s(b)
&\equiv\maltese_0^r(a)\maltese_1^s(b),\\
\maltese_1^{i-m}(b)\bigl(\|e_\zeta\|+\maltese_{i-m+1}^s(b)\bigr)
&\equiv\maltese_1^{i-m}(b)\bigl(\maltese_0^r(a)+1\bigr)\pmod2.
\end{aligned}
\]
Substituting the degree of $\mu_{\mathrm{in}}$ from Section~\ref{sec:trace-representative}, the full exponent of $s^d W_{j,\ell,i,m}(e_\lambda,f_\lambda)$ is
\begin{equation}\label{eq:total-contraction-sign}
\begin{aligned}
&\maltese_0^r(a)\maltese_1^s(b)
+\maltese_1^{j-\ell}(a)\bigl(\|a_0\|+\maltese_{j-\ell+1}^r(a)\bigr)\\
&\quad+\maltese_1^{i-m}(b)\bigl(\maltese_0^r(a)+1\bigr)
+\maltese_{i-m+1}^i(b)+r+s\\
&\quad+(\maltese_0^r(a)+1)
\bigl(1+\maltese_1^{j-\ell}(a)+\|a_0\|+\maltese_{j+1}^r(a)+\maltese_{i-m+1}^i(b)\bigr)\\
&\quad+(d+\|e_\lambda\|+1)(\maltese_0^r(a)+1)
+d\bigl(\|e_\lambda\|+\maltese_{i+1}^s(b)\bigr)+\|e_\lambda\|+1.
\end{aligned}
\end{equation}
Decomposing the reduced-degree sums of the $b$-inputs into consecutive blocks gives
\[
\begin{aligned}
&\maltese_0^r(a)\maltese_1^s(b)
+\maltese_1^{i-m}(b)(\maltese_0^r(a)+1)\\
&\qquad+\maltese_{i-m+1}^i(b)
+(\maltese_0^r(a)+1)\maltese_{i-m+1}^i(b)\\
&\quad\equiv\maltese_0^r(a)\maltese_{i+1}^s(b)+\maltese_1^{i-m}(b)\pmod2.
\end{aligned}
\]
Similarly, decomposing the reduced-degree sums of the $a$-inputs into consecutive blocks and reducing squares modulo two gives
\[
\begin{aligned}
&\maltese_1^{j-\ell}(a)\bigl(\|a_0\|+\maltese_{j-\ell+1}^r(a)\bigr)\\
&\qquad+(\maltese_0^r(a)+1)
\bigl(\maltese_1^{j-\ell}(a)+\|a_0\|+\maltese_{j+1}^r(a)\bigr)\\
&\quad\equiv\bigl(\|a_0\|+\maltese_{j+1}^r(a)\bigr)\maltese_1^j(a)\pmod2.
\end{aligned}
\]
These identities reduce~\eqref{eq:total-contraction-sign} to~\eqref{eq:cyclic-norm-sign}.
Thus the trace sum on the right-hand side of~\eqref{eq:first-trace-norm} agrees with the corresponding summand of the contraction formula for each pair of block decompositions, and summing proves the asserted equality in $A[d]$.
\end{proof}

\begin{theorem}\label{thm:cyclic-norm-comparison}
Let $A$ be a finite-dimensional cyclic $A_\infty$-algebra of dimension $d$ with cyclic pairing $\omega$ and induced bimodule isomorphism $\theta_\omega$ as in~\eqref{eq:cyclic-form-adjoint}.
The contraction map associated to $\omega$
\[
\gamma_\omega\colon\C_\bullet(A)\to\C^\bullet(A)[d] 
\]
defined by~\eqref{eq:cyclic-norm} represents the Calabi--Yau norm map $N_{A,\theta_\omega}$ in $\mathsf{D}(\Bbbk)$.
\end{theorem}

\begin{proof}
Applying the tensor--Hom adjunction~\eqref{eq:signed-bar-adjunction} to the trace formula~\eqref{eq:proper-pairing-trace} and postcomposing with $\theta_\omega^{-1}$ gives the trace sum~\eqref{eq:first-trace-norm} by Proposition~\ref{prop:trace-norm-representative}.
Lemma~\ref{lem:trace-contraction-equality} identifies the same sum with the contraction map. Hence on these bar models
\[
\gamma_\omega=(\theta_\omega^{-1})_*\Psi_AP_A^\sharp.
\]
By Construction~\ref{constr:intrinsic-norm}, this composite represents $N_{A,\theta_\omega}$ in $\mathsf{D}(\Bbbk)$.
The map $\Psi_A$ is a chain isomorphism by Proposition~\ref{prop:signed-bar-adjunction}, and $\theta_\omega^{-1}$ is closed by Proposition~\ref{prop:cyclic-bimodule-isomorphism}.
Since $P_A^\sharp$ is a chain map, so is $\gamma_\omega$. With $d_{\C^\bullet(A)[d]}=(-1)^d\delta$, this gives
\[
d_{\C^\bullet(A)[d]}\gamma_\omega=\gamma_\omega b,
\qquad
\delta \gamma_\omega=(-1)^d \gamma_\omega b.
\]
\end{proof}

\section{The Tate--Hochschild complex}\label{sec:tate-hochschild}

The Tate--Hochschild complex fits into an exact triangle relating Hochschild chains and cochains through the shifted Calabi--Yau norm map.
We first check independence of the auxiliary choices.
We then identify the complex with a shifted cone of the adjoint of the Mukai pairing, so its quasi-isomorphism type is independent of the weak right Calabi--Yau structure for fixed Calabi--Yau dimension $d$.
If the category is Morita equivalent to a connective dg or $A_\infty$-category, the associated long exact sequence describes Tate--Hochschild cohomology in each degree and yields the smoothness obstruction in negative Calabi--Yau dimension.

\subsection{The cone construction}\label{sec:cone-comparisons}

Fix a proper category $\mathscr{C}$ with weak right $d$-Calabi--Yau structure $\theta$ and a chain representative $N_\theta\colon \C_\bullet(\mathscr{C})\to \C^\bullet(\mathscr{C})[d]$ of its Calabi--Yau norm map.
Write $b$ and $\delta$ for the chain and cochain differentials, respectively.
The shifted map $N_\theta[-d]\colon \C_\bullet(\mathscr{C})[-d]\to \C^\bullet(\mathscr{C})$ defines
\begin{equation}\label{eq:tate-hochschild-complex}
\widehat{\C}{}^\bullet(\mathscr{C})=\cone(N_\theta[-d]),\qquad
\widehat{\HH}{}^n(\mathscr{C})=H^n\widehat{\C}{}^\bullet(\mathscr{C}).
\end{equation}
With the cochain summand written first, the underlying graded vector space and differential are
\begin{equation}\label{eq:tate-differential}
\begin{aligned}
\widehat{\C}{}^{\,n}&=\C^n(\mathscr{C})\oplus \C_{d-n-1}(\mathscr{C}),\\
(y,x)&\longmapsto\bigl(\delta y+N_\theta x,(-1)^{d+1}bx\bigr).
\end{aligned}
\end{equation}
The cone retains the direct-sum totalization of chains and the product totalization of cochains.
The distinguished triangle associated with the mapping cone in $\mathsf{D}(\Bbbk)$, with cochain inclusion $y\mapsto(y,0)$, is
\begin{equation}\label{eq:tate-hochschild-triangle}
\C_\bullet(\mathscr{C})[-d]\xrightarrow{N_\theta[-d]}\C^\bullet(\mathscr{C})\longrightarrow
\widehat{\C}{}^\bullet(\mathscr{C})\longrightarrow \C_\bullet(\mathscr{C})[1-d].
\end{equation}
With $\HH_i(\mathscr{C})=H^{-i}\C_\bullet(\mathscr{C})$ and $\HH^n(\mathscr{C})=H^n\C^\bullet(\mathscr{C})$, the triangle gives the long exact sequence
\begin{equation}\label{eq:tate-long-exact-sequence}
\begin{aligned}
\cdots\longrightarrow\HH_{d-n}(\mathscr{C})\xrightarrow{H^n(N_\theta[-d])}\HH^n(\mathscr{C})
\longrightarrow\widehat{\HH}{}^n(\mathscr{C})\\
\longrightarrow\HH_{d-n-1}(\mathscr{C})\longrightarrow\HH^{n+1}(\mathscr{C})
\longrightarrow\cdots.
\end{aligned}
\end{equation}
For another chain representative $N'_\theta$ of the same Calabi--Yau norm map on these complexes, Section~\ref{sec:complexes-modules} allows us to choose a degree $-1$ chain homotopy $H\colon \C_\bullet(\mathscr{C})[-d]\to \C^\bullet(\mathscr{C})$ satisfying
\[
N_\theta[-d]-N'_\theta[-d]
=\delta H+H d_{\C_\bullet(\mathscr{C})[-d]}.
\]
This chain homotopy induces the chain isomorphism
\[
\cone(N_\theta[-d])\longrightarrow\cone(N'_\theta[-d]),
\qquad (y,x)\longmapsto(y+Hx,x),
\]
with inverse $(y,x)\mapsto(y-Hx,x)$. The homotopy identity ensures that the map commutes with the cone differentials.

When we change resolutions, Construction~\ref{constr:intrinsic-norm} identifies in $\mathsf{D}(\Bbbk)$ the composites obtained by applying the shifted Calabi--Yau norm map before the comparison quasi-isomorphism on Hochschild cochains or after the comparison quasi-isomorphism on shifted Hochschild chains.
By Section~\ref{sec:complexes-modules}, their difference is nullhomotopic.
Write $u$ for the comparison quasi-isomorphism on shifted Hochschild chains and $v$ for the comparison quasi-isomorphism on Hochschild cochains.
For a chosen nullhomotopy $H$ of this difference, the same identity gives the induced map between mapping cones $(y,x)\mapsto(vy+Hx,ux)$.
It restricts to $v$ on the cochain subcomplex and induces $u[1]$ on the quotient.
Both are quasi-isomorphisms, so the long exact cohomology sequences and the five lemma show that the induced map is a quasi-isomorphism of Tate--Hochschild complexes.

\subsection{Changing the Calabi--Yau structure}\label{sec:pairing-cone}

Choose a chain representative of the adjoint of the Mukai pairing and form its mapping cone $\cone(P_{\mathscr{C}}^\sharp\colon \C_\bullet(\mathscr{C})\to \C_\bullet(\mathscr{C})^\vee)$.

\begin{proposition}\label{prop:pairing-cone}
For any weak right $d$-Calabi--Yau structure $\theta$ on $\mathscr{C}$, the Tate--Hochschild complex $\widehat{\C}{}^\bullet_{\theta}(\mathscr{C})$ is quasi-isomorphic to $\cone(P_{\mathscr{C}}^\sharp)[-d]$.
Thus its quasi-isomorphism type is independent of $\theta$ for fixed $d$.
\end{proposition}

\begin{proof}
For the representative $N_\theta=(\theta^{-1})_*\Psi_{\mathscr{C}}P_{\mathscr{C}}^\sharp$, the quasi-isomorphism $\bigl((\theta^{-1})_*\Psi_{\mathscr{C}}\bigr)[-d]$ and the identity on chains induce a quasi-isomorphism
\[
\cone(P_{\mathscr{C}}^\sharp[-d])\xrightarrow{\simeq}\widehat{\C}{}^\bullet(\mathscr{C})
\]
by Section~\ref{sec:cone-comparisons}.
Composing with the shift isomorphism
\[
\cone(P_{\mathscr{C}}^\sharp)[-d]\xrightarrow{\cong}
\cone(P_{\mathscr{C}}^\sharp[-d]),
\qquad (y,x)\longmapsto(y,(-1)^d x),
\]
gives the required quasi-isomorphism
\begin{equation}\label{eq:pairing-cone-map}
(y,x)\longmapsto\bigl(\bigl((\theta^{-1})_*\Psi_{\mathscr{C}}\bigr)[-d]y,(-1)^d x\bigr).
\end{equation}
A homotopy to any other representative of $N_\theta$ gives the corresponding quasi-isomorphism between mapping cones by Section~\ref{sec:cone-comparisons}.

For two weak right Calabi--Yau structures $\theta,\theta'$ of dimension $d$, the identity $(\theta')^{-1}\theta\theta^{-1}=(\theta')^{-1}$ in $\mathsf{D}(\mathscr{C}^{\e})$ gives
\[
N_{\theta'}[-d]=\bigl(((\theta')^{-1}\theta)[-d]\bigr)_*N_\theta[-d]
\quad\text{in }\mathsf{D}(\Bbbk).
\]
Choose chain representatives and a degree $-1$ homotopy $H\colon \C_\bullet(\mathscr{C})[-d]\to \C^\bullet(\mathscr{C})$ satisfying
\[
\bigl(((\theta')^{-1}\theta)[-d]\bigr)_*N_\theta[-d]-N_{\theta'}[-d]
=\delta H+H d_{\C_\bullet(\mathscr{C})[-d]}.
\]
The induced map of cones is
\[
\widehat{\C}{}^\bullet_{\theta}(\mathscr{C})\longrightarrow\widehat{\C}{}^\bullet_{\theta'}(\mathscr{C}),
\qquad
(y,x)\longmapsto\bigl(\bigl(((\theta')^{-1}\theta)[-d]\bigr)_*y+Hx,x\bigr).
\]
It is a quasi-isomorphism by Section~\ref{sec:cone-comparisons}, since it restricts to the quasi-isomorphism $\bigl(((\theta')^{-1}\theta)[-d]\bigr)_*$ on cochains and induces the identity on the quotient by the Hochschild cochain subcomplex.
\end{proof}

For fixed $d$, the quasi-isomorphism type therefore depends only on the underlying proper category; the weak right Calabi--Yau structure identifies $\C_\bullet(\mathscr{C})^\vee[-d]$ with $\C^\bullet(\mathscr{C})$ in this cone.
The comparison of the exact triangles uses the change of Calabi--Yau structure on the cochain term, as in the map above.
For $\lambda\in\Bbbk^\times$, choose $\lambda^{-1}N_\theta$ as the chain representative of $N_{\lambda\theta}$. This gives the cone isomorphism
\[
\widehat{\C}{}^\bullet_{\theta}(\mathscr{C})\xrightarrow{\cong}\widehat{\C}{}^\bullet_{\lambda\theta}(\mathscr{C}),
\qquad (y,x)\mapsto(\lambda^{-1}y,x).
\]

To illustrate the difference between direct-sum and product totalizations, consider the $\Bbbk$-linearization of the discrete category on an infinite set $I$. Its morphism complexes are concentrated in degree zero, with $\mathscr{C}(i,i)=\Bbbk$ and $\mathscr{C}(i,j)=0$ for $i\ne j$.
For the weak right $0$-Calabi--Yau structure defined by the identity at each object, the normalized models give
\[
\C_\bullet(\mathscr{C})\simeq\bigoplus_I\Bbbk,\qquad \C^\bullet(\mathscr{C})\simeq\prod_I\Bbbk,
\qquad N_\theta\colon \bigoplus_I\Bbbk\hookrightarrow\prod_I\Bbbk.
\]
Hence its Tate--Hochschild cohomology is $(\prod_I\Bbbk)/(\bigoplus_I\Bbbk)$ in degree zero and vanishes otherwise.

\subsection{The smoothness obstruction}\label{sec:smoothness-connective-presentations}

\begin{proposition}\label{prop:smooth-proper-vanishing}
For a smooth and proper category with a weak right $d$-Calabi--Yau structure, the Calabi--Yau norm map is a quasi-isomorphism and the Tate--Hochschild complex is acyclic.
For a proper category with a weak right $d$-Calabi--Yau structure, if the identity class of the diagonal bimodule in $\HH^0(\mathscr{C})$ is outside the image of $\HH_d(\mathscr{C})\to\HH^0(\mathscr{C})$, then $\widehat{\HH}{}^0(\mathscr{C})\ne0$ and $\mathscr{C}$ is not smooth.
\end{proposition}

\begin{proof}
Since $\mathscr{C}$ is smooth and proper, its Hochschild homology is finite-dimensional and the Mukai pairing on homology is perfect. Its adjoint $P_{\mathscr{C}}^\sharp$ is therefore a quasi-isomorphism \cite[Theorem 6.2]{Shk13}, \cite[Proposition 5.24]{She20}.
Thus $N_\theta=(\theta^{-1})_*\Psi_{\mathscr{C}}P_{\mathscr{C}}^\sharp$ is a quasi-isomorphism.
The second assertion follows from exactness of~\eqref{eq:tate-long-exact-sequence} at $\HH^0(\mathscr{C})$.
\end{proof}

\begin{lemma}\label{lem:connective-hochschild-chains}
If a small dg or strictly unital $A_\infty$-category $\mathscr{C}$ is Morita equivalent to a connective dg or strictly unital $A_\infty$-category, then $\C_\bullet(\mathscr{C})\in \mathsf{D}^{\le0}(\Bbbk)$.
\end{lemma}

\begin{proof}
Choose a connective dg or strictly unital $A_\infty$-category Morita equivalent to $\mathscr{C}$.
In the $A_\infty$ case, pass to the full dg category of its representable modules.
Call the resulting dg category $\mathscr{B}$.
The standard cohomological truncations $\tau_{\le0}\mathscr{B}(X,Y)$ form a dg category $\mathscr{B}_{\le0}$: degree-zero elements are cycles, so composition and units restrict.
Since $H^{>0}\mathscr{B}(X,Y)=0$, its inclusion into $\mathscr{B}$ is a quasi-equivalence.
The Hochschild bar complex formed using direct sums \cite[Section 5.3]{Kel06} has Hochschild chains of cohomological degrees
\[
|a_0[a_r|\cdots|a_1]|=|a_0|+\sum_{i=1}^r(|a_i|-1)\le-r\le0.
\]
Thus $\C_j(\mathscr{B}_{\le0})=0$ for $j<0$. Morita invariance \cite[Theorem 5.2]{Kel06} transfers the resulting cohomology bound to $\C_\bullet(\mathscr{C})$.
\end{proof}

\begin{proposition}\label{prop:connective-degree-splice}
Let $\mathscr{C}$ be a proper category with a weak right $d$-Calabi--Yau structure $\theta$, Morita equivalent to a connective dg or strictly unital $A_\infty$-category.
The map $N_\theta$ induces $H^0(N_\theta)\colon\HH_0(\mathscr{C})\to\HH^d(\mathscr{C})$, and
\[
\widehat{\HH}{}^n(\mathscr{C})\cong
\begin{cases}
\HH_{d-n-1}(\mathscr{C}),&n<d-1,\\
\ker H^0(N_\theta),&n=d-1,\\
\coker H^0(N_\theta),&n=d,\\
\HH^n(\mathscr{C}),&n>d.
\end{cases}
\]
For $n>d$, the inverse of this isomorphism is induced by the inclusion of ordinary cochains, which therefore gives a quasi-isomorphism on the standard truncations $\tau_{>d}$.
\end{proposition}

\begin{proof}
Lemma~\ref{lem:connective-hochschild-chains} gives $\C_\bullet(\mathscr{C})[-d]\in \mathsf{D}^{\le d}(\Bbbk)$.
The quasi-isomorphism $\C_\bullet(\mathscr{C})^\vee\simeq \C^\bullet(\mathscr{C})[d]$ gives $\C^\bullet(\mathscr{C})\in \mathsf{D}^{\ge d}(\Bbbk)$.
Thus the source and target of $N_\theta[-d]$ can both have nonzero cohomology in the same degree only in degree $d$.
The long exact sequence~\eqref{eq:tate-long-exact-sequence} gives the four cases, and for $n>d$ the comparison is induced by cochain inclusion.
\end{proof}

\begin{lemma}\label{lem:diagonal-unit}
If $H^0\Perf(\mathscr{C})\ne0$, then $[\id_{\mathscr{C}_\Delta}]\ne0$ in $\HH^0(\mathscr{C})$.
\end{lemma}

\begin{proof}
An acyclic diagonal would make every representable module acyclic and hence $H^0\Perf(\mathscr{C})=0$.
Thus the diagonal is nonzero in the derived category of bimodules, where its identity represents the unit of $\HH^0(\mathscr{C})$.
\end{proof}

\begin{theorem}\label{thm:connective-obstruction}
Let $\mathscr{C}$ be a nonzero small proper dg or strictly unital $A_\infty$-category with a weak right $d$-Calabi--Yau structure $\theta$.
If $d<0$ and $\mathscr{C}$ is Morita equivalent to a connective dg or strictly unital $A_\infty$-category, the class of $\id_{\mathscr{C}_\Delta}$ has nonzero image in $\widehat{\HH}{}^0(\mathscr{C})$ and $\mathscr{C}$ is not smooth.
\end{theorem}

\begin{proof}
For $d<0$, Proposition~\ref{prop:connective-degree-splice} identifies $\HH^0(\mathscr{C})$ with $\widehat{\HH}{}^0(\mathscr{C})$.
This class is nonzero by Lemma~\ref{lem:diagonal-unit}, contradicting Proposition~\ref{prop:smooth-proper-vanishing} if $\mathscr{C}$ were smooth.
\end{proof}

We use the existence of a Morita-equivalent connective category only for the vanishing of Hochschild homology in negative homological degrees, keeping the weak right Calabi--Yau structure on $\mathscr{C}$.

\section{Morita invariance}\label{sec:morita-invariance}

We prove invariance under passage between Morita-equivalent categories by showing that dg Morita equivalences compatible with the weak right Calabi--Yau structures intertwine the Calabi--Yau norm maps.
Under the equivalence we compare the Mukai pairings, the tensor--Hom adjunctions and the weak right Calabi--Yau structures.
A chain homotopy then gives the comparison of cones.
Consequently the exact triangle defining the Tate--Hochschild complex is invariant.
We may compute it from the derived endomorphism dg algebra of a split-generator and then from a finite-dimensional minimal $A_\infty$-model.
When a cyclic pairing induces the transported Calabi--Yau structure, the explicit contraction formula computes the norm map on this model.

\subsection{Transport under Morita equivalence}\label{sec:morita-norm-factors}

Choose a zigzag of dg quasi-equivalences between dg categories of perfect modules representing the given dg Morita equivalence \cite[Theorem~3.11 and Section~4.6]{Kel06}.
We first verify the required identities for one arrow $F\colon \Perf(\mathscr{C})\to\Perf(\mathscr{D})$, using these symbols for its source and target models.
For an arrow pointing in the reverse direction in the zigzag we invert the identifications in the derived categories.
Composing along the zigzag gives the identities for the given Morita equivalence.
For strictly unital $A_\infty$-categories we use their dg models given by representable modules.
The Yoneda embeddings identify the Hochschild complexes of $\mathscr{C}$ and $\mathscr{D}$ with those of their respective categories of perfect modules in $\mathsf{D}(\Bbbk)$.
All identities between morphisms of complexes below are understood in $\mathsf{D}(\Bbbk)$, and bimodule maps are computed after homotopically projective replacement.

Restriction along $F^{\e}=F\otimes F^{\mathrm{op}}$ is an equivalence of derived categories of bimodules \cite[Section 3.8]{Kel06}.
The quasi-isomorphisms
\begin{equation}\label{eq:morita-diagonal-maps}
\begin{aligned}
u_F&\colon \Perf(\mathscr{C})_\Delta\longrightarrow F^{\e*}\Perf(\mathscr{D})_\Delta,\\
u_F^\vee&\colon F^{\e*}\Perf(\mathscr{D})^\vee\longrightarrow\Perf(\mathscr{C})^\vee
\end{aligned}
\end{equation}
are induced by $F$ on the morphism complexes and by its dual on those complexes with the two objects interchanged, respectively. Here we use the identification $(F^{\e*}\Perf(\mathscr{D})_\Delta)^\vee\simeq F^{\e*}\Perf(\mathscr{D})^\vee$.
Let $g_F\colon \C_\bullet(\mathscr{C})\to \C_\bullet(\mathscr{D})$ be the induced chain quasi-isomorphism \cite[Theorem 5.2]{Kel06}.
Define $h_F\colon \C^\bullet(\mathscr{C})\to \C^\bullet(\mathscr{D})$ by specifying its inverse in $\mathsf{D}(\Bbbk)$, and define $j_F$ on Hochschild cochains with coefficients in the duals of the diagonal bimodules by restriction and the diagonal identifications:
\begin{align}
h_F^{-1}\colon \C^\bullet(\mathscr{D})\longrightarrow \C^\bullet(\mathscr{C}),&\qquad h_F^{-1}(z)=u_F^{-1}F^{\e*}(z)u_F,\label{eq:morita-cochain-transport}\\
j_F\colon \C^\bullet(\mathscr{D},\mathscr{D}^\vee)\longrightarrow \C^\bullet(\mathscr{C},\mathscr{C}^\vee),&\qquad
j_F(z)=u_F^\vee F^{\e*}(z)u_F.\label{eq:morita-coefficient-transport}
\end{align}
Here $u_F^{-1}$, $h_F^{-1}$ and, below, $g_F^{-1}$ denote inverses in the corresponding derived categories, represented by maps on resolutions. After restriction, take a resolution over $\Perf(\mathscr{C})^{\e}$ before the indicated maps between derived Hom complexes are formed.
These maps are quasi-isomorphisms because restriction induces an equivalence of derived categories of bimodules.
For Hochschild cochains with coefficients in the diagonal bimodule, $h_F$ is the isomorphism in $\mathsf{D}(\Bbbk)$ induced by the Morita equivalence~\cite[Section 5.4]{Kel06}.

Morita invariance of the Mukai pairing \cite[Proposition 5.20]{She20} gives
\begin{equation}\label{eq:morita-pairing-naturality}
P_{\mathscr{D}}(g_F\otimes g_F)=P_{\mathscr{C}}.
\end{equation}
By K\"unneth and the splitting of complexes over a field, the cited homology identity gives this equality in $\mathsf{D}(\Bbbk)$.
Taking the adjoint in the second variable via tensor--Hom adjunction yields
\begin{equation}\label{eq:morita-adjoint-pairing}
P_{\mathscr{D}}^\sharp g_F=(g_F^{-1})^\vee P_{\mathscr{C}}^\sharp.
\end{equation}

\begin{lemma}\label{lem:adjunction-naturality}
The tensor--Hom adjunction on the bar complexes satisfies
\begin{equation}\label{eq:adjunction-naturality}
j_F\Psi_{\mathscr{D}}=\Psi_{\mathscr{C}}g_F^\vee.
\end{equation}
\end{lemma}

\begin{proof}
It suffices to compute on the bar complexes of $\Perf(\mathscr{C})$ and $\Perf(\mathscr{D})$; these identifications then give the stated identity for $\mathscr{C}$ and $\mathscr{D}$.
Take a homogeneous functional $f\in\C_\bullet(\Perf(\mathscr{D}))^\vee$ and a homogeneous word $a_0[a_s|\cdots|a_1]$ in $\C_\bullet(\Perf(\mathscr{C}))$.
By~\eqref{eq:signed-bar-adjunction}, applying either composite to $f$ and evaluating on $a_s,\ldots,a_1$ and then on $a_0$ gives
\[
(-1)^{|a_0|\maltese_{1}^{s}(a)}f\bigl(F(a_0)[F(a_s)|\cdots|F(a_1)]\bigr).
\]
On the distinguished Hochschild chain entry, $u_F$ sends $a_0$ to $F(a_0)$, and $u_F^\vee$ acts on functionals by precomposition. The functor $F$ has degree zero.
The identity expresses naturality of tensor--Hom adjunction on the bar resolutions.
\end{proof}

Transport the weak right Calabi--Yau structures to $\Perf(\mathscr{C}),\Perf(\mathscr{D})$ along the Yoneda embeddings.
Compatibility with $F$ means
\begin{equation}\label{eq:calabi-yau-compatibility}
\theta_{\Perf(\mathscr{C})}=u_F^\vee F^{\e*}(\theta_{\Perf(\mathscr{D})})u_F[d]
\quad\text{in }\mathsf{D}(\Perf(\mathscr{C})^{\e}).
\end{equation}
For a zigzag, impose this condition on the transported structures. If the equivalence preserves the strong right Calabi--Yau structures, restriction to Hochschild chains gives this compatibility for the underlying weak right Calabi--Yau structures.
Taking inverses of the bimodule isomorphisms in~\eqref{eq:calabi-yau-compatibility} in the derived category gives
\begin{equation}\label{eq:inverse-calabi-yau-compatibility}
\theta_{\Perf(\mathscr{C})}^{-1}u_F^\vee=u_F^{-1}[d]F^{\e*}(\theta_{\Perf(\mathscr{D})}^{-1}).
\end{equation}
Postcomposing~\eqref{eq:adjunction-naturality} with this identity yields
\begin{align}
h_F^{-1}[d](\theta_{\mathscr{D}}^{-1})_*\Psi_{\mathscr{D}}&=(\theta_{\mathscr{C}}^{-1})_*\Psi_{\mathscr{C}}g_F^\vee,\label{eq:morita-adjunction-restriction}\\
h_F[d](\theta_{\mathscr{C}}^{-1})_*\Psi_{\mathscr{C}}&=(\theta_{\mathscr{D}}^{-1})_*\Psi_{\mathscr{D}}(g_F^{-1})^\vee.\label{eq:morita-adjunction-transport}
\end{align}
For a second quasi-equivalence $G$, restriction gives
\begin{equation}\label{eq:morita-diagonal-composition}
u_{GF}=F^{\e*}(u_G)u_F,\qquad u_{GF}^\vee=u_F^\vee F^{\e*}(u_G^\vee).
\end{equation}
Consequently $h_{GF}^{-1}=h_F^{-1}h_G^{-1}$, $h_{GF}=h_Gh_F$, and $g_{GF}=g_Gg_F$; the same formulas apply along zigzags.

\subsection{The invariance theorem}\label{sec:morita-norm-cone}

\begin{theorem}\label{thm:morita-invariance}
Let $F$ be a dg Morita equivalence between proper dg or strictly unital $A_\infty$-categories $\mathscr{C}$ and $\mathscr{D}$, compatible with their weak right $d$-Calabi--Yau structures $\theta_{\mathscr{C}}$ and $\theta_{\mathscr{D}}$.
There is a quasi-isomorphism of Tate--Hochschild complexes
\[
\Phi_F\colon \widehat{\C}{}^\bullet_{\theta_{\mathscr{C}}}(\mathscr{C})
\xrightarrow{\simeq}
\widehat{\C}{}^\bullet_{\theta_{\mathscr{D}}}(\mathscr{D})
\]
identifying their exact triangles~\eqref{eq:tate-hochschild-triangle} in $\mathsf{D}(\Bbbk)$.
\end{theorem}

\begin{proof}
Applying~\eqref{eq:morita-adjoint-pairing} and~\eqref{eq:morita-adjunction-transport} to the factors of the Calabi--Yau norm map~\eqref{eq:intrinsic-norm} and shifting by $[-d]$ gives the following commutative square in $\mathsf{D}(\Bbbk)$.
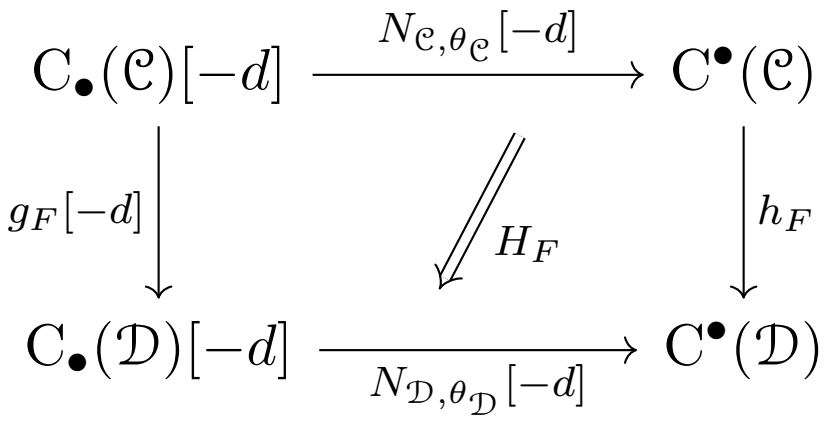
\[
\begin{tikzcd}[column sep=5.5em,row sep=3em]
\C_\bullet(\mathscr{C})[-d]
  \arrow[r,"{N_{\mathscr{C},\theta_{\mathscr{C}}}[-d]}",""{name=upper,below,pos=.70}]
  \arrow[d,"{g_F[-d]}"']
& \C^\bullet(\mathscr{C}) \arrow[d,"{h_F}"] \\
\C_\bullet(\mathscr{D})[-d]
  \arrow[r,"{N_{\mathscr{D},\theta_{\mathscr{D}}}[-d]}"',""{name=lower,above,pos=.30}]
& \C^\bullet(\mathscr{D})
  \arrow[Rightarrow,from=upper,to=lower,shorten <=.65em,shorten >=.65em,"{H_F}"]
\end{tikzcd}
\]

Here $H_F$ denotes a chosen degree $-1$ chain homotopy between the two composite chain maps, satisfying
\begin{equation}\label{eq:morita-norm-homotopy}
h_F N_{\mathscr{C},\theta_{\mathscr{C}}}[-d]-
N_{\mathscr{D},\theta_{\mathscr{D}}}[-d]g_F[-d]
=d_{\C^\bullet(\mathscr{D})}H_F+H_Fd_{\C_\bullet(\mathscr{C})[-d]}.
\end{equation}
The induced chain map between mapping cones
\begin{equation}\label{eq:morita-cone-map}
\Phi_F(y,x)=\bigl(h_Fy+H_Fx,\,g_F[-d]x\bigr)
\end{equation}
restricts to $h_F$ on cochains and induces $g_F[1-d]$ on the quotient. Both are quasi-isomorphisms, so the claim follows by the mapping-cone argument in Section~\ref{sec:cone-comparisons}.
\end{proof}

\begin{remark}\label{rem:morita-cone-composition}
Let $\mathscr{C}\xrightarrow{F}\mathscr{D}\xrightarrow{G}\mathscr{E}$ be compatible dg Morita equivalences, with homotopies $H_F,H_G$ as in~\eqref{eq:morita-norm-homotopy}.
For $GF$, take
\begin{equation}\label{eq:morita-composite-homotopy}
g_{GF}=g_Gg_F,\qquad h_{GF}=h_Gh_F,\qquad H_{GF}=h_GH_F+H_Gg_F[-d].
\end{equation}
Then~\eqref{eq:morita-cone-map} gives
\[
(\Phi_G\circ\Phi_F)(y,x)
=\bigl(h_Gh_Fy+(h_GH_F+H_Gg_F[-d])x,\,(g_Gg_F)[-d]x\bigr)
=\Phi_{GF}(y,x).
\]
For the identity functor, viewed as a Morita equivalence, $g_{\id}=h_{\id}=\id$ and $H_{\id}=0$ give $\Phi_{\id}=\id$.
\end{remark}

By Morita invariance of the Mukai pairing, the quasi-isomorphism type of $\cone(P_{\mathscr{C}}^\sharp)$ is a Morita invariant of proper categories.
If the weak right Calabi--Yau structures are compatible, the comparison~\eqref{eq:morita-cone-map} between the Tate--Hochschild complexes restricts to $h_F$ on Hochschild cochains.

\subsection{Consequences for generators}\label{sec:generators-cyclic-models}

\begin{corollary}\label{cor:generators-cyclic-models}
The exact triangle~\eqref{eq:tate-hochschild-triangle} is invariant up to isomorphism in $\mathsf{D}(\Bbbk)$ under quasi-equivalence, passage to the pretriangulated hull and idempotent completion, with transported Calabi--Yau structures.
If $G$ split-generates $\Perf(\mathscr{C})$ and $A=\RHom(G,G)$, the corresponding exact triangles for $A$ and $\mathscr{C}$ are isomorphic.
If a finite-dimensional $A_\infty$-model of $A$ carries a cyclic pairing inducing the transported Calabi--Yau structure, the explicit contraction formula~\eqref{eq:cyclic-norm} for the Calabi--Yau norm map computes this exact triangle.
\end{corollary}

\begin{proof}
Quasi-equivalences and the inclusions into the pretriangulated hull and the dg idempotent completion are dg Morita equivalences. Since $G$ split-generates, its derived endomorphism dg algebra is dg Morita equivalent to $\mathscr{C}$ \cite[Lemma 3.10 and Section 4.6]{Kel06}.
Apply Theorem~\ref{thm:morita-invariance}; the assertion for a model with a cyclic pairing also uses Theorem~\ref{thm:cyclic-norm-comparison}.
\end{proof}

\begin{corollary}\label{cor:connective-generator-obstruction}
A nonzero smooth proper category with a weak right $d$-Calabi--Yau structure and $d<0$ has no split-generator $G$ satisfying $H^{>0}\RHom(G,G)=0$.
\end{corollary}

\begin{proof}
Otherwise $A=\RHom(G,G)$ is a connective dg algebra Morita equivalent to $\mathscr{C}$, contradicting Theorem~\ref{thm:connective-obstruction}.
\end{proof}

\bibliographystyle{alpha}
\bibliography{references}

@article{BD19,
  author = {Brav, Christopher and Dyckerhoff, Tobias},
  title = {Relative {Calabi--Yau} structures},
  journal = {Compositio Mathematica},
  volume = {155},
  number = {2},
  pages = {372--412},
  year = {2019}
}

@article{BJ13,
  author = {Bergh, Petter Andreas and Jorgensen, David A.},
  title = {{Tate--Hochschild} homology and cohomology of {Frobenius} algebras},
  journal = {Journal of Noncommutative Geometry},
  volume = {7},
  number = {4},
  pages = {907--937},
  year = {2013}
}

@book{Buc21,
  author = {Buchweitz, Ragnar-Olaf},
  title = {Maximal {Cohen--Macaulay} Modules and {Tate} Cohomology},
  series = {Mathematical Surveys and Monographs},
  volume = {262},
  publisher = {American Mathematical Society},
  address = {Providence, RI},
  year = {2021}
}

@article{Cos07,
  author = {Costello, Kevin},
  title = {Topological conformal field theories and {Calabi--Yau} categories},
  journal = {Advances in Mathematics},
  volume = {210},
  number = {1},
  pages = {165--214},
  year = {2007}
}

@article{CW10,
  author = {C{\u a}ld{\u a}raru, Andrei and Willerton, Simon},
  title = {The {Mukai} pairing. {I}. {A} categorical approach},
  journal = {New York Journal of Mathematics},
  volume = {16},
  pages = {61--98},
  year = {2010}
}

@article{ES08,
  author = {Eu, Ching-Hwa and Schedler, Travis},
  title = {{Calabi--Yau} {Frobenius} algebras},
  journal = {Journal of Algebra},
  volume = {321},
  number = {3},
  pages = {774--815},
  year = {2009},
  doi = {10.1016/j.jalgebra.2008.11.003}
}

@misc{Gan13,
  author = {Ganatra, Sheel},
  title = {Symplectic cohomology and duality for the wrapped {Fukaya} category},
  year = {2013},
  howpublished = {arXiv:1304.7312},
  url = {https://arxiv.org/abs/1304.7312}
}

@article{Gan23,
  author = {Ganatra, Sheel},
  title = {Cyclic homology, {$S^1$}-equivariant {Floer} cohomology and {Calabi--Yau} structures},
  journal = {Geometry \& Topology},
  volume = {27},
  number = {9},
  pages = {3461--3584},
  year = {2023}
}

@incollection{Kel06,
  author = {Keller, Bernhard},
  title = {On differential graded categories},
  booktitle = {International Congress of Mathematicians, Vol. II},
  publisher = {European Mathematical Society},
  address = {Z{\"u}rich},
  pages = {151--190},
  year = {2006}
}

@article{Kel18,
  author = {Keller, Bernhard},
  title = {Singular {Hochschild} cohomology via the singularity category},
  journal = {Comptes Rendus. Math{\'e}matique},
  volume = {356},
  number = {11--12},
  pages = {1106--1111},
  year = {2018},
  note = {See also the corrections cited separately and the revised hypotheses in arXiv:1809.05121v10 (2020)}
}

@article{Kel19,
  author = {Keller, Bernhard},
  title = {Corrections to ``{Singular Hochschild cohomology via the singularity category}'' [{C}. {R}. {Acad}. {Sci}. {Paris}, {Ser}. {I} 356 (2018) 1106--1111]},
  journal = {Comptes Rendus. Math{\'e}matique},
  volume = {357},
  number = {6},
  pages = {533--536},
  year = {2019}
}

@misc{RTW24,
  author = {Rivera, Manuel and Takeda, Alex and Wang, Zhengfang},
  title = {Algebraic string topology from the neighborhood of infinity},
  year = {2024},
  howpublished = {arXiv:2308.09684v3},
  note = {Version 3, 21 October 2024},
  url = {https://arxiv.org/abs/2308.09684v3}
}

@article{RW19,
  author = {Rivera, Manuel and Wang, Zhengfang},
  title = {Singular {Hochschild} cohomology and algebraic string operations},
  journal = {Journal of Noncommutative Geometry},
  volume = {13},
  number = {1},
  pages = {297--361},
  year = {2019},
  note = {Numbered references use arXiv:1703.03899v2, 13 July 2018}
}

@article{RW22,
  author = {Rivera, Manuel and Wang, Zhengfang},
  title = {Invariance of the {Goresky--Hingston} algebra on reduced {Hochschild} homology},
  journal = {Proceedings of the London Mathematical Society},
  volume = {125},
  number = {2},
  pages = {219--257},
  year = {2022},
  note = {Numbered preprint references use arXiv:1912.13267v5, 5 January 2022}
}

@article{She20,
  author = {Sheridan, Nick},
  title = {Formulae in noncommutative {Hodge} theory},
  journal = {Journal of Homotopy and Related Structures},
  volume = {15},
  number = {1},
  pages = {249--299},
  year = {2020},
  note = {Numbered formula references use arXiv:1510.03795v3, 9 December 2019}
}

@article{Shk13,
  author = {Shklyarov, D.},
  title = {{Hirzebruch--Riemann--Roch}-type formula for {DG} algebras},
  journal = {Proceedings of the London Mathematical Society},
  volume = {106},
  number = {1},
  pages = {1--32},
  year = {2013},
  note = {Nondegeneracy locator: Theorem 6.2 of arXiv:0710.1937v3, 11 May 2008}
}

@article{Wan21a,
  author = {Wang, Zhengfang},
  title = {{Gerstenhaber} algebra and {Deligne}'s conjecture on the {Tate--Hochschild} cohomology},
  journal = {Transactions of the American Mathematical Society},
  volume = {374},
  number = {7},
  pages = {4537--4577},
  year = {2021}
}

@article{Wan21b,
  author = {Wang, Zhengfang},
  title = {Invariance of the {Gerstenhaber} algebra structure on {Tate--Hochschild} cohomology},
  journal = {Journal of the Institute of Mathematics of Jussieu},
  volume = {20},
  number = {3},
  pages = {893--928},
  year = {2021}
}

@book{Sei08,
  author = {Seidel, Paul},
  title = {Fukaya Categories and {Picard--Lefschetz} Theory},
  series = {Zurich Lectures in Advanced Mathematics},
  publisher = {European Mathematical Society},
  address = {Zurich},
  year = {2008},
  doi = {10.4171/063}
}

@misc{Sei13,
  author = {Seidel, Paul},
  title = {Lectures on Categorical Dynamics and Symplectic Topology},
  year = {2013},
  note = {Lecture notes, version 0.2},
  url = {https://math.mit.edu/~seidel/texts/937-lecture-notes.pdf}
}

@incollection{Sei17,
  author = {Seidel, Paul},
  title = {Fukaya {$A_\infty$}-structures Associated to {Lefschetz} Fibrations. {II}},
  booktitle = {Algebra, Geometry, and Physics in the 21st Century},
  editor = {Auroux, Denis and Katzarkov, Ludmil and Pantev, Tony and Soibelman, Yan and Tschinkel, Yuri},
  series = {Progress in Mathematics},
  volume = {324},
  pages = {295--364},
  publisher = {Birkh\"auser},
  address = {Cham},
  year = {2017},
  doi = {10.1007/978-3-319-59939-7_8}
}

@incollection{Lor11,
  author = {Lorenz, Martin},
  title = {Some applications of {Frobenius} algebras to {Hopf} algebras},
  booktitle = {Groups, algebras and applications},
  editor = {Milies, C. P.},
  series = {Contemporary Mathematics},
  volume = {537},
  pages = {269--289},
  publisher = {American Mathematical Society},
  year = {2011},
  doi = {10.1090/conm/537/10581}
}
\end{document}